\pdfoutput=1
\documentclass[11pt, reqno]{amsart}

\usepackage[utf8]{inputenc}
\usepackage[T1]{fontenc}
\usepackage{amsmath, amssymb, amsthm, mathrsfs}
\usepackage{mathtools}
\usepackage{enumerate}
\usepackage{hyperref}
\usepackage[capitalize,nameinlink]{cleveref}
\usepackage{graphicx}
\usepackage{xcolor}
\usepackage{booktabs}

\newcommand{\ptitle}[1]{\smallskip\paragraph{\itshape #1}}
\usepackage{preamble}
\usepackage{algorithm}
\usepackage{algpseudocode}

\hypersetup{
  colorlinks=true,
  linkcolor=blue!70!black,
  citecolor=green!50!black,
  urlcolor=blue!70!black,
}

\theoremstyle{plain}
\newtheorem{theorem}{Theorem}[section]
\newtheorem{proposition}[theorem]{Proposition}
\newtheorem{lemma}[theorem]{Lemma}
\newtheorem{corollary}[theorem]{Corollary}

\theoremstyle{definition}
\newtheorem{definition}[theorem]{Definition}
\newtheorem{example}[theorem]{Example}

\theoremstyle{remark}
\newtheorem{remark}[theorem]{Remark}

\newcommand{\dRGval}[1]{d^{#1}_{\mathrm{RG}}}
\newcommand{\dRGinh}{d^{\alpha,\lambda}_{\mathrm{RG}}}
\newcommand{\dRGtree}{d^{\alpha}_{\mathrm{RG,tree}}}

\newcommand{\Feta}{F_{\eta}}

\newcommand{\secdiff}[1]{\delta^{(2)}_{#1}}

\newcommand{\sd}[1]{\Delta^2_{#1}}

\newcommand{\Sv}[1]{\mathsf{S}_{#1}}
\newcommand{\fd}[1]{\Delta^{1}_{#1}}
\newcommand{\Geta}{G_\eta}
\newcommand{\Dj}{\mathcal{D}_j}
\newcommand{\E}{\mathbb{E}}

\newcommand{\BesovI}[3]{B^{#1}_{#2,#3}}

\newcommand{\Wtwo}{W_2}

\newcommand{\Lp}[1]{L^{#1}}
\newcommand{\BV}{\mathrm{BV}}

\newcommand{\Prob}[1]{\mathcal{P}_{#1}}

\newcommand{\Sphere}{\mathbb{S}}

\newcommand{\R}{\mathbb{R}}
\newcommand{\N}{\mathbb{N}}
\newcommand{\Z}{\mathbb{Z}}

\newcommand{\dsigma}{\,d\sigma}
\newcommand{\ind}{\mathbf{1}}

\title[A multiscale metric for probability measures]{An explicit multiscale metric\texorpdfstring{\protect\\}{ }for probability measures}

\author[H.~Aimar]{Hugo Aimar}
\address{Instituto de Matem\'atica Aplicada del Litoral (IMAL),
  UNL--CONICET, Santa Fe, Argentina}
\email{haimar@santafe-conicet.gov.ar}

\author[L.~Nowak]{Luis Nowak}
\address{CONICET and Universidad Nacional del Comahue, Neuqu\'en, Argentina}
\email{luis.nowak@faea.uncoma.edu.ar}
\thanks{H.~Aimar and L.~Nowak were supported by CONICET, Argentina, grant
  PIP 2025--2027 GI 11220250100564CO}

\author[D.~Tomassi]{Diego Tomassi}
\address{Biofortis SAS, Saint-Herblain, France}
\email{diego.tomassi@biofortis.fr}

\date{December 16, 2026}

\subjclass[2020]{Primary 42B35; Secondary 60B10, 46E35}

\keywords{Besov spaces, probability metrics, Wasserstein distance,
  cumulative potential, Riesz potential, multiscale analysis, sliced distances}

\begin{document}

\begin{abstract}
Transport distances can rank as nearly identical two probability measures that differ in fine-scale
oscillation. We introduce a one-parameter family of metrics $\dRG$, $\alpha\in(0,1)$, between
probability measures, that reads the discrepancy $\eta=\mu-\nu$ scale by scale and is given by an
explicit integral formula, requiring no optimization over couplings or over test functions. On $\R$
it is equivalent to the Besov $\Besov{1-\alpha}{1}{1}$ seminorm of the cumulative potential $\Feta$, the
primitive of $\eta$ vanishing at $-\infty$, and to the Zolotarev metric $\zeta_\alpha$; our
contribution is the representation through the potential and what it makes computable. Small
$\alpha$ emphasizes oscillations, while as $\alpha\to1$ transport dominates. The H\"older upper
bound $\dRG\lesssim \Wone^{\alpha}$ holds for every pair of probability measures, with sharp
exponent and with its constant attained on pairs of Dirac masses; the linear lower bound
$\Wone\lesssim \dRG$ needs support in a set of diameter $D$, and its constant decays as $D$ grows. A
dyadic discretization of the scale integral is equivalent to the continuous functional and yields a
negative definite tree metric, hence positive definite kernels. In $\R^d$ the metric is defined
through the Riesz potential of $\mu-\nu$ and equals the average over all affine lines of the
one-dimensional scale integral of that potential. Slicing therefore yields the metric itself,
whereas for Wasserstein distances it yields only a surrogate. For compactly supported measures the
metric is equivalent to the $\Besov{1-\alpha}{1}{1}$ seminorm of the potential. Numerical experiments
illustrate that $\dRG$ reorders families that $\Wone$ ranks as nearly identical when they differ in
oscillatory texture, and that the reordering persists when the transport cost is held exactly fixed.
\end{abstract}

\maketitle

\section{Introduction}\label{sec:intro}

The Wasserstein-$1$ distance (earth mover's distance) is a central tool for
comparing probability measures, with a wide range of applications in
statistics and machine learning
\cite{AmbrosioGigliSavare2008,PeyreBook2019,Santambrogio2015,Villani2003,Villani2009}.
In one dimension, the Kantorovich--Rubinstein representation takes the
form
\begin{equation}\label{eq:W1-1d}
  \Wone(\mu,\nu)
  = \sup_{\|\varphi\|_{\mathrm{Lip}}\le 1}\int \varphi\,d(\mu-\nu)
  = \int_{\R}\abs{F_\mu(x)-F_\nu(x)}\,dx,
\end{equation}
where $F_\mu,F_\nu$ denote cumulative distribution functions.
Equation~\eqref{eq:W1-1d} reveals that $\Wone$ measures the $\Lp{1}$-size
of the \emph{cumulative potential} $\Feta:=F_\mu-F_\nu$ of the discrepancy
$\eta:=\mu-\nu$, but it is blind
to how that size is distributed across spatial scales.
Thus two measures $\nu_1$ and $\nu_2$ may lie at the same distance from a common
reference, $\Wone(\mu,\nu_1)=\Wone(\mu,\nu_2)$, while departing from it in qualitatively
different ways: $\nu_1$ by a smooth, slowly varying shift, $\nu_2$ by a rapidly oscillating
perturbation whose potential has the same $\Lp{1}$ norm. Because $\Wone$ integrates only the
magnitude $\abs{\Feta}$, it cannot tell the two departures apart, and so it cannot rank
$\nu_1$ and $\nu_2$ as approximations of~$\mu$.

This distinction matters in practice. Consider the problem of judging a fitted
simulator. Such a model produces a new observation by drawing $z$ from a reference
measure~$\gamma$ and returning $T_\theta(z)$. The model is therefore the pushforward
$\mu_\theta=(T_\theta)_{\#}\gamma$. Many generative models have this form, possibly after enlarging the reference
space to carry the sampling noise: normalizing
flows \cite{RezendeMohamed2015,PapamakariosEtAl2021}, decoder-based latent variable
models \cite{KingmaWelling2014}, diffusion models \cite{HoEtAl2020,SongEtAl2021} and
adversarial networks \cite{GoodfellowEtAl2014}. For some of them, a dual estimate of
$\Wone$ is the training objective \cite{ArjovskyEtAl2017}; see also
\cite{ArjovskyBottou2017}.
A simulator of this kind can fail in two ways. It can fail coarsely, by missing a mode
or by placing mass where there is none. Transport distances detect this kind of failure.
It can also fail finely: location, scale and modes are correct, but the fine-scale structure of the distribution has been
smoothed away. In this case the coarse geometry barely changes, and the discrepancy is
concentrated at small scales. Which failure should count as larger is a modelling
choice, but whether a criterion can express that choice is a mathematical question. Under
$\Wone$ alone, it cannot.

This paper answers the population-level part of the question.
We present a one-parameter family of metrics $\dRG$
($\alpha\in(0,1)$) that \emph{refines} $\Wone$ (\Cref{thm:W1-control}, for pairs
supported in a bounded interval) by measuring not just the
size of~$\Feta$ but its regularity across scales, via the
homogeneous Besov seminorm
\begin{equation}\label{eq:identification-intro}
  \dRG(\mu,\nu)
  \;\asymp\;
  \|\Feta\|_{\Besov{1-\alpha}{1}{1}(\R)}.
\end{equation}
The Besov seminorm $\|\cdot\|_{\Besov{1-\alpha}{1}{1}}$ aggregates second differences
of~$\Feta$ across all scales, with a power-law weight $t^{\alpha-2}$. The parameter
$\alpha$ controls how much emphasis this weight places on fine scales.
As $\alpha\downarrow0$, the weight approaches $t^{-2}$ and fine scales dominate. 
This endpoint is a total-variation-type regime, even stronger than total variation.
This explains why we exclude $\alpha=0$: the functional is infinite on Dirac pairs, since
$\Feta$ is then a step function (\S\ref{sec:metric-properties});  and, like total
variation, the limiting metric does not metrize weak convergence
(see the paragraph following \Cref{cor:sandwich}).
As $\alpha\to1$, the weight approaches $t^{-1}$. No scale is then emphasized over
another, and the metric approaches a transport-dominated regime.
These statements concern the weight, not the metric itself. In particular, $\dRG$ is
not monotone in~$\alpha$: the individual ratios $\dRG/\Wone$ can increase or decrease
with~$\alpha$ (\Cref{rem:alpha-nonmonotone}).

The weight $t^{\alpha-2}$ is the one dual to the H\"older class: on the line $\dRG$ is
comparable to the integral probability metric of the unit ball of $\Cdot{\alpha}$, identified as the
Zolotarev metric $\zeta_\alpha$ (\Cref{sec:dual}). As $\alpha\to1$ the test class
approaches $\mathrm{Lip}$, so that end is transport-dominated.
The dual object is a supremum over test functions or, equivalently on the line, a
transport cost for the ground metric $|x-y|^{\alpha}$. Neither description comes with a closed
formula: evaluating it means solving an optimization problem. By contrast, $\dRG$ is defined by an
explicit integral.

\bigskip

The metrics $\dRG$ defined in \Cref{sec:def-metric} are complementary to existing distances between
measures. They capture oscillatory (texture or roughness) discrepancies that optimal transport distances
may miss.
$\Wone$ and each $\dRG$ are metrics, so neither separates a pair that the other identifies;
what changes is the ordering of a family of candidate discrepancies,
and by how much (\Cref{sec:ranking}).
Compared to the Maximum Mean Discrepancy (MMD)
\cite{GrettonEtAl2012} and energy
distances \cite{SzekelyRizzo2013}, which correspond to specific RKHS norms in negative Sobolev
spaces \cite{SriperumbudurEtAl2010}, the metrics $\dRG$ are based on an $\Lp{1}$ (rather than $\Lp{2}$) Besov
norm, so that scales are aggregated in $\ell^1$ rather than in $\ell^2$.
Although this replacement is often linked with robustness, our results do not address it and no
claim about it is made here.
Finally, compared to diffusion distances
\cite{CoifmanLafon2006}, which fix a diffusion time~$t$ and
measure pointwise differences, the metrics $\dRG$ \emph{integrate} over all
scales with a power-law weight, yielding for each~$\alpha$ a single distance that
encodes multiscale information.

We note also that Niles-Weed and Berthet \cite{NilesWeedBerthet2022}
used Besov regularity as a tool to establish minimax rates for density
estimation under Wasserstein loss; our perspective is complementary,
using Besov norms directly as discrepancy measures.

The analytic properties of Besov seminorms on which this paper relies (the
lifting property, the characterization by finite differences, the Haar/Faber
discretization, and the directional characterization) are classical
\cite{Triebel1983,Peetre1976,Triebel2010}.
What the paper provides is their
\emph{specialization} to the cumulative potential $\Feta$ of a signed measure
$\eta=\mu-\nu$ of zero total mass. The main contributions are four
consequences of that specialization:
\begin{enumerate}[\quad 1.]
  \item \emph{Identification.} On the real line, two hypotheses act, and at different steps: the
    zero-mass condition $\eta(\R)=0$ is what makes $\Feta$ \emph{decay} at both
    ends, and the finite first moment is what makes it \emph{integrable}, through
    the Vallender identity (\Cref{prop:zero-mass-bridge}); the defining scale
    integral of $\dRG$ is then the diagonal ($p=q=1$) case of a homogeneous
    Besov seminorm of the cumulative potential,
    \eqref{eq:identification-intro}. This is not
    a new inequality but an \emph{identification} that turns
    function-space machinery into a metric between measures.
  \item \emph{Comparison with $\Wone$.} On the real line the Vallender
    identity $\|\Feta\|_{\Lp1}=\Wone(\mu,\nu)$ ties the $L^1$ end of the Besov scale to optimal
    transport. For every pair of probability measures,
    $\dRG\lesssim\Wone^\alpha\,\|\mu-\nu\|_{\TV}^{1-\alpha}$, with exponent and constant
    attained on Dirac pairs (\Cref{thm:W2-control}, \Cref{rem:upper-sharpness}). In the
    other direction, $\Wone\lesssim D^{1-\alpha}\dRG$ for measures supported in an
    interval of diameter~$D$ (\Cref{thm:W1-control}), a bound that weakens as $D$ grows.
    The inhomogeneous variant $\dRGinh$ of \Cref{def:dRG-inhomogeneous}, anchored
    by~$\Wone$ at coarse scales, removes that restriction: on all of $\Prob1(\R)$ it lies
    between $\lambda\Wone$ and a multiple of $\Wone^\alpha+\lambda\Wone$
    (\Cref{cor:sandwich}).
    The comparison leaves room for a large
    \emph{ratio} $\dRG/\Wone$ on families where $\Wone$ is uninformatively small (\Cref{ex:oscillatory}).%
  \item \emph{Dyadic discretization and positive definite kernels.} For compactly supported discrepancies, and on a grid
    anchored to the data, the one-dimensional seminorm is bilaterally
    equivalent to a weighted $\ell^1$-sum of \emph{tent moments}
    $\int\Psi_J\,d\eta$ on a dyadic tree, together with a single root term
    that cannot be dropped (\Cref{cor:haar-anchored}), and with
    $\alpha$-dependent constants that degenerate at both endpoints. The
    resulting tree metric is negative definite, and by Schoenberg's theorem
    \mbox{\cite{Schoenberg1938}} it yields a one-parameter family
    of positive definite kernels
    $k_t(\mu,\nu)=\exp(-t\cdot \dRGtree{})$ (\Cref{cor:pd-kernel}). These kernels can be used in
    kernel-based statistical methods provided a single dataset-level grid is
    shared across all pairs (\Cref{rem:kernels}).
\item \emph{The metric in $\R^d$.} In $\R^d$ the metric
    is the directional average of second differences of the Riesz potential of $\mu-\nu$.
    By Fubini it equals the average over all affine lines of the one-dimensional scale
    integral of the potential (\Cref{prop:radon-slicing}), so slicing
    yields the metric itself and not a surrogate. This is unlike the analogous procedure
    for Wasserstein distances \cite{BonnelEtAl2015,KolouriEtAl2019}, where the sliced and
    ambient distances metrize the same convergence on compact sets \cite{NadjahiEtAl2020} but are
    comparable only through H\"older bounds whose exponent degrades with the dimension
    \cite{CarlierEtAl2025}. In practice
    the directions are sampled: averaging over $n_v$ random directions gives an unbiased
    estimator with a Hoeffding-type $O(n_v^{-1/2})$ deviation bound
    (\Cref{prop:MC-concentration}). For compactly supported measures the metric is equivalent to the
    homogeneous Besov seminorm of the potential \cite[\S5.2.3]{Triebel1983}, with constants
    depending only on $(d,\alpha)$. It is negative definite (\Cref{cor:negdef-Rd}) and
    obeys both bounds of the line: the H\"older bound by $\Wone^{\alpha}$
    (\Cref{prop:holder-Rd}) and, for measures supported in a set of diameter~$D$, the
    linear bound $\Wone\lesssim D^{1-\alpha}\dRG$ (\Cref{prop:lower-Rd}).
\end{enumerate}
Each of the four is a statement about measures rather than about Besov spaces
\emph{per se}.

\section{Definition and metric properties}\label{sec:definition}

\subsection{Cumulative potential and second differences}\label{sec:def-potential}

Let $\mu,\nu\in\Prob{1}(\R)$ be Borel probability measures with finite
first moment, and set $\eta:=\mu-\nu$, so that $\eta(\R)=0$. Define the
\emph{cumulative potential}
\begin{equation}\label{eq:cumulative-potential}
  \Feta(x) := \eta\bigl((-\infty,x]\bigr) = F_\mu(x) - F_\nu(x),
  \qquad x\in\R,
\end{equation}
where $F_\mu(x):=\mu\bigl((-\infty,x]\bigr)$ and $F_\nu(x):=\nu\bigl((-\infty,x]\bigr)$
are the cumulative distribution functions of $\mu$ and~$\nu$.
Since $\mu,\nu$ are finite measures,
$\Feta\in\BV(\R)\cap\Lp\infty(\R)$, and its distributional derivative
is~$\eta$; its behaviour at $\pm\infty$ is the subject of
\Cref{prop:zero-mass-bridge} below. Here and throughout, $\BV(\R)$ denotes
the space of locally integrable functions whose distributional derivative is
a finite signed measure; $\TV(f):=|Df|(\R)$ is the total variation of that
derivative, and $\|\eta\|_{\TV}:=|\eta|(\R)$ the total variation norm of a
measure, so that $\TV(\Feta)=\|\eta\|_{\TV}$. The two share a symbol but are
different objects; one is the variation of a \emph{function}, the other the
mass of a \emph{measure}. The identity relating them is one-dimensional:
it does not survive in $\R^d$, where only
$\|\eta\|_{\TV}$ is used.

For $t>0$ and $y\in\R$, define the \emph{second (centered)
difference}
\begin{equation}\label{eq:second-difference}
  \secdiff{t}\Feta(y) :=
  \Feta(y+t) - 2\Feta(y) + \Feta(y-t).
\end{equation}
This quantity measures the ``curvature'' of the cumulative potential at
location~$y$ and scale~$t$.%
\footnote{The second difference is \emph{centered} throughout the body of the paper;
the appendices use the \emph{forward} operators $\fd{t},\sd{t}$, which
\Cref{rem:fwd-centred} reconciles with it: the $\Lp1$ norms agree, which is all the
scale integral sees.}
Equivalently, it captures the signed mass
imbalance of~$\eta$ between the right interval $(y,y+t]$ and the left one
$(y-t,y]$, in that order:
\begin{equation}\label{eq:mass-imbalance}
  \secdiff{t}\Feta(y) = \eta\bigl((y,y+t]\bigr) - \eta\bigl((y-t,y]\bigr).
\end{equation}

\begin{proposition}[{Integrability of the potential}]\label{prop:zero-mass-bridge}
Let $\eta=\mu-\nu$ with $\mu,\nu\in\Prob{1}(\R)$. Then $\Feta(x)\to0$ as
$x\to\pm\infty$, $\Feta\in\Lp1(\R)$, and
$\|\Feta\|_{\Lp1}=\Wone(\mu,\nu)$.
\end{proposition}

\begin{proof}
The condition $\eta(\R)=0$ forces $\Feta(\pm\infty)=0$; integrability is the Vallender
identity \cite{DallAglio1956,Vallender1974}, $\int_\R\abs{\Feta}=\Wone(\mu,\nu)$, whose
right-hand side is finite on $\Prob{1}(\R)$.
\end{proof}

\noindent The zero-mass condition $\eta(\R)=0$ is what makes the Besov description
of~$\eta$ well posed on~$\R$: it forces $\Feta$ to vanish at both ends, and the finite
first moment then gives integrability. The first-moment hypothesis is sufficient but not necessary: two translates of
a Cauchy law have $\Feta=O(|x|^{-2})$, which is integrable, although neither has a first
moment.

\subsection{Definition of the metric}\label{sec:def-metric}

The second differences introduced above are the building blocks of
Besov regularity theory. Recall that, for a smoothness index
$s\in(0,2)$, the homogeneous Besov seminorm $\|f\|_{\Besov{s}{1}{1}(\R)}$
is defined by integrating
$t^{-s}\,\|\secdiff{t}f\|_{\Lp{1}}$ against $t^{-1}\,dt$ over all
scales~$t>0$
(see~\cite{Triebel1983,Triebel2006} for the general theory).
The metric $\dRG$ is comparable to this Besov seminorm applied to the
cumulative potential~$\Feta$ at the smoothness index $s=1-\alpha$
(\Cref{thm:besov-identification}).
We adopt the second-difference integral as the working
definition, since it is directly computable, lends itself to
dyadic discretization (\Cref{sec:dyadic}), and makes the proofs of
metric properties transparent.

\begin{definition}[Homogeneous $\dRG$ distance]\label{def:dRG-homogeneous}
For $\alpha\in(0,1)$, the \emph{homogeneous $\dRG$ distance} between
probability measures $\mu,\nu$ on~$\R$ is
\begin{equation}\label{eq:dRG-def}
\begin{aligned}
  \dRG(\mu,\nu)
  &:= \int_0^\infty \int_{\R}
     \frac{\bigl|\secdiff{t}\Feta(y)\bigr|}{t^{2-\alpha}}\,dy\,dt\\
  &\mathrel{{=}}
     {\int_0^\infty t^{\alpha-1}\,
     \bigl\|\secdiff{t}\Feta\bigr\|_{\Lp1(\R)}\,\frac{dt}{t}}
  \;\in\;[0,\infty],
\end{aligned}
\end{equation}
where $\eta=\mu-\nu$ and $\Feta=F_\mu-F_\nu$ is its cumulative
potential~\eqref{eq:cumulative-potential}; the integrand is
nonnegative, so the integral is always defined; it could be $+\infty$.
\end{definition}

The integral in~\eqref{eq:dRG-def} aggregates the $\Lp{1}$-norm of
the second differences of~$\Feta$ across all scales~$t>0$, with the
power-law weight $t^{\alpha-2}$. As $\alpha\to0$ the weight approaches $t^{-2}$ and
fine-scale oscillations are penalized more heavily; as $\alpha\to1$ it approaches the
scale-invariant weight $t^{-1}$.

At coarse scales, however, the integral sees nothing that $\Wone$ does not: $\|\secdiff{t}\Feta\|_{\Lp1}\le4\|\Feta\|_{\Lp1}
=4\,\Wone(\mu,\nu)$ for every~$t$. Replacing the scales $t>1$ by a multiple of~$\Wone$
gives an anchored (inhomogeneous) variant, bounded below by $\lambda\Wone$ on all
of~$\Prob1(\R)$ with no restriction on the support (compare \Cref{thm:W1-control}),
and whose truncation removes the $(1-\alpha)^{-1}$ divergence as $\alpha\to1$.

\begin{definition}[Inhomogeneous $\dRGinh$ distance]\label{def:dRG-inhomogeneous}
For $\alpha\in(0,1)$ and a fixed constant $\lambda>0$, the \emph{inhomogeneous
$\dRGinh$ distance} is
\begin{equation}\label{eq:dRG-inh-def}
  \dRGinh(\mu,\nu)
  := \lambda\,\Wone(\mu,\nu)
     + \int_0^1 \int_{\R}
       \frac{\bigl|\secdiff{t}\Feta(y)\bigr|}{t^{2-\alpha}}\,dy\,dt.
\end{equation}
\end{definition}

The additive $\Wone$ term anchors coarse scales; for $\alpha\in(0,1)$,
the combined functional is finite on all of~$\Prob{1}(\R)$
(\Cref{prop:metric-inhomogeneous}). Calibration of $\lambda$ is discussed in
\Cref{rem:calibration-lambda}. In one dimension,
$\Wone(\mu,\nu)=\|\Feta\|_{\Lp{1}}$, and the inhomogeneous version is comparable
to the full \emph{inhomogeneous} Besov norm,
\begin{equation}\label{eq:inh-besov}
  \dRGinh(\mu,\nu)\;\asymp\;\|\Feta\|_{\BesovI{1-\alpha}{1}{1}(\R)},
  \qquad\alpha\in(0,1),\ \lambda>0,
\end{equation}
with constants depending on $\alpha$ and $\lambda$. Here $\BesovI{s}{p}{q}$
denotes the inhomogeneous Besov space, whose norm adds the $\Lp{p}$ norm of the
function to the homogeneous seminorm. The comparison is elementary: the truncated
integral in~\eqref{eq:dRG-inh-def} is at most the untruncated one, while the
discarded tail obeys
$\int_1^\infty t^{\alpha-2}\|\secdiff{t}\Feta\|_{\Lp1}dt\le4\|\Feta\|_{\Lp1}/(1-\alpha)$,
so it is absorbed by the anchor. Hence
$\dRGinh\asymp\|\Feta\|_{\Lp1}+|\Feta|_{\Besov{1-\alpha}{1}{1}}$, and the latter
is the inhomogeneous norm by
$\BesovI{s}{p}{q}(\R)=\Lp{p}(\R)\cap\Besov{s}{p}{q}(\R)$ for $s>0$ and
$1\le p,q\le\infty$ \cite[Remark~3, p.~242]{Triebel1983}.

For notational convenience we also write $d^{\alpha,0}_{\mathrm{RG}}:=\dRG$: the
value $\lambda=0$ labels the homogeneous metric~\eqref{eq:dRG-def}, not the truncated
integral that~\eqref{eq:dRG-inh-def} would give there, and
formula~\eqref{eq:dRG-inh-def} is used only for $\lambda>0$.
The parameter~$\alpha$ modulates the smoothness index $s=1-\alpha$. Since
$\Feta$ is one distributional primitive of~$\eta$, its regularity is
shifted by one order relative to~$\eta$. This explains the power
$t^{-(2-\alpha)}$ in~\eqref{eq:dRG-def} and the Besov index $1-\alpha$
in the identification below. Equivalently, $t^{\alpha-2}\,\secdiff{t}\Feta$
is a scale-normalized second difference.

\par\vskip 0pt plus 5\baselineskip\penalty-250\vskip 0pt plus -5\baselineskip
\subsection{Metric properties}\label{sec:metric-properties}

We first prove the boundedness of the second differences uniformly in the scale, and then prove finiteness
and the metric axioms.

\begin{lemma}[Uniform $\Lp{1}$ bound]\label{lem:uniform-L1}
Let $\mu,\nu\in\Prob{1}(\R)$, $\eta=\mu-\nu$, and $\Feta=F_\mu-F_\nu$.
Then for every $t>0$,
\[
  \bigl\|\secdiff{t}\Feta\bigr\|_{\Lp{1}(\R)} \le 2t\,\|\eta\|_{\TV}
  \le 4t.
\]
\end{lemma}

\begin{proof}
Observe that $\secdiff{t}\Feta(y)=\int_{\R}K_t(y-x)\,d\eta(x)$ where
$K_t(u)=\mathbf{1}_{[-t,0)}(u)-\mathbf{1}_{[0,t)}(u)$, so
$|K_t(u)|=\mathbf{1}_{[-t,t)}(u)$ and $\int_\R\abs{K_t}=2t$.
By Fubini's theorem,
\[
  \int_{\R}\bigl|\secdiff{t}\Feta(y)\bigr|\,dy
  \le \int_{\R}\int_{\R}\mathbf{1}_{\{|y-x|<t\}}\,dy\,d|\eta|(x)
  = 2t\,\|\eta\|_{\TV}.
\]
Since $\eta=\mu-\nu$ with $\mu,\nu$ probability measures,
$\|\eta\|_{\TV}\le 2$.
\end{proof}

\begin{proposition}[Finiteness on $\Prob1(\R)$]
\label{prop:finiteness}
Let $\alpha\in(0,1)$ and $\mu,\nu\in\Prob{1}(\R)$. Then
\begin{equation}\label{eq:finiteness-bound}
  \dRG(\mu,\nu)\;\le\;\frac{4}{\alpha(1-\alpha)}\,\Wone(\mu,\nu)^{\alpha}\;<\;\infty .
\end{equation}
In particular $\dRG$ is finite on all of $\Prob{1}(\R)$, with no support and no
regularity restriction.
\end{proposition}

\begin{proof}
Assume $\mu\ne\nu$, the other case being trivial, and write $\Wone=\Wone(\mu,\nu)$.
The integrand of~\eqref{eq:dRG-def} admits two elementary bounds: by the triangle
inequality in $\Lp1$ and translation invariance,
$\|\secdiff{t}\Feta\|_{\Lp{1}}\le4\|\Feta\|_{\Lp{1}}=4\Wone$, the identity being
Vallender's (\Cref{prop:zero-mass-bridge}); and
$\|\secdiff{t}\Feta\|_{\Lp{1}}\le2t\,\|\mu-\nu\|_{\TV}\le4t$ by \Cref{lem:uniform-L1}.
The two coincide at $t=\Wone$, and splitting the integral there,
\[
  \dRG(\mu,\nu)\;\le\;4\int_0^{\Wone}t^{\alpha-1}\,dt+4\Wone\int_{\Wone}^\infty t^{\alpha-2}\,dt
  =\frac{4\,\Wone^{\alpha}}{\alpha}+\frac{4\,\Wone^{\alpha}}{1-\alpha}
  =\frac{4\,\Wone^{\alpha}}{\alpha(1-\alpha)},
\]
which is finite because $\Wone(\mu,\nu)<\infty$ on $\Prob1(\R)$.
\end{proof}

\Cref{def:dRG-homogeneous} is stated for $\alpha\in(0,1)$, and excluding the left endpoint
is not a convention. At $\alpha=0$ the integral~\eqref{eq:dRG-def} is the
$\Besov{1}{1}{1}$ seminorm of~$\Feta$, which is infinite as soon as $\eta$ has a point
mass, $\eta(\{x\})\ne0$ for some~$x$: $\Feta$ then jumps at~$x$, and a jump is not
in~$\Besov{1}{1}{1}$. In particular it is $+\infty$ on every Dirac pair, whose value
$4r^{\alpha}/(\alpha(1-\alpha))$ for $\alpha\in(0,1)$ (\Cref{ex:diracs}) diverges as
$\alpha\downarrow0$, although $\Wone(\delta_0,\delta_r)=r$. Neither condition that
$\Prob1(\R)$ guarantees prevents this: $\Feta\in\BV(\R)$ gives only
$\|\secdiff{t}\Feta\|_{\Lp{1}}\le2t\|\eta\|_{\TV}$ (\Cref{lem:uniform-L1}), which leaves a
logarithmically divergent integral, and $\Feta\in\Lp1(\R)$ controls only the coarse
scales. The inhomogeneous form keeps the fine scales and diverges in the same way.%

\begin{lemma}[Affine characterization via second differences]
\label{lem:affine-char}
Let $f$ belong to $\Lp{1}(\R)+\Lp{\infty}(\R)$. If
$\secdiff{t}f(x)=0$ for almost every $(x,t)\in\R\times(0,\infty)$,
then $f$ is equal a.e.\ to an affine function.
\end{lemma}

\begin{proof}
The hypothesis places $f$ in $\Lp1(\R)+\Lp\infty(\R)$, hence in the space
$\mathcal S'(\R)$ of tempered distributions, so
the Fourier computation below is legitimate; the case used later,
$\Feta\in\Lp1\cap\Lp\infty$, is covered by \S\ref{sec:def-potential} and
\Cref{prop:zero-mass-bridge}.
Mollify $f_\varepsilon:=f*\chi_\varepsilon$ with a standard mollifier~$\chi$
; since $\secdiff{t}$ commutes with convolution, $\secdiff{t}f_\varepsilon\equiv0$ for almost every $t$. Taking Fourier transforms\footnote{The Fourier transform is normalized throughout as
	$\widehat f(\xi)=\int f(x)\,e^{-2\pi i x\cdot\xi}\,dx$.}, $-4\sin^2(\pi\xi t)\,\widehat{f_\varepsilon}(\xi)=0$ for a.e.\ $t$. For a \emph{fixed} such $t$ this confines $\operatorname{supp}\widehat{f_\varepsilon}$ to the lattice $t^{-1}\Z$, which is not yet the conclusion; but the admissible $t$ form a set of full measure, hence contain two incommensurable values $t_1,t_2$, and $t_1^{-1}\Z\cap t_2^{-1}\Z=\{0\}$. So $\operatorname{supp}\widehat{f_\varepsilon}\subset\{0\}$; hence $f_\varepsilon$ is a polynomial; since it also satisfies $\secdiff{t}f_\varepsilon\equiv0$ and $\secdiff{t}(x^2)=2t^2\neq0$, a polynomial with vanishing second difference has degree $\le1$, i.e.\ $f_\varepsilon$ is affine. Since $f_\varepsilon\to f$ in $\Lp{1}_{\mathrm{loc}}$, the limit~$f$ is affine a.e.%

\end{proof}

\begin{proposition}[Metricity of the homogeneous form]
\label{prop:metric-homogeneous}
For each $\alpha\in(0,1)$ the functional $\dRG$ satisfies, on $\Prob{1}(\R)$:
\begin{enumerate}[\quad\rm(i)]
  \item \emph{Nonnegativity and symmetry:}
    $\dRG(\mu,\nu)\ge 0$ and $\dRG(\mu,\nu)=\dRG(\nu,\mu)$.
  \item \emph{Identity of indiscernibles:}
    $\dRG(\mu,\nu)=0$ implies $\mu=\nu$.
  \item \emph{Triangle inequality:}
    $\dRG(\mu,\rho)\le\dRG(\mu,\nu)+\dRG(\nu,\rho)$ for all
    $\mu,\nu,\rho\in\Prob{1}(\R)$, as an inequality in $[0,\infty]$ and with no
    finiteness hypothesis.
\end{enumerate}
Consequently $\dRG$ is a metric on $\Prob{1}(\R)$, by \Cref{prop:finiteness}.
\end{proposition}

\begin{proof}
Nonnegativity and symmetry are immediate from~\eqref{eq:dRG-def}
(replacing $\eta$ by $-\eta$ does not change the absolute value).

\emph{Identity of indiscernibles.} If $\dRG(\mu,\nu)=0$, then
$\secdiff{t}\Feta(y)=0$ for a.e.\ $(y,t)\in\R\times(0,\infty)$.
By \Cref{lem:affine-char}, $\Feta$ agrees a.e.\ with an affine function
$y\mapsto a y+b$. Since $\Feta$ is bounded (\S\ref{sec:def-potential}),
$a=0$; since $\Feta(\pm\infty)=0$, also $b=0$. Hence $\Feta=0$ a.e.
Finally $\Feta=F_\mu-F_\nu$ is
right-continuous, being a difference of CDFs, and a right-continuous function
that vanishes a.e.\ vanishes everywhere; hence $F_\mu=F_\nu$ and $\mu=\nu$.

\emph{Triangle inequality.} Write $\eta_{\mu,\rho}=\mu-\rho
=(\mu-\nu)+(\nu-\rho)=\eta_{\mu,\nu}+\eta_{\nu,\rho}$.
Since $\Feta$ is linear in $\eta$ and $\secdiff{t}$ is a linear operator,
\[
  \bigl\|\secdiff{t}F_{\eta_{\mu,\rho}}\bigr\|_{\Lp{1}}
  \le \bigl\|\secdiff{t}F_{\eta_{\mu,\nu}}\bigr\|_{\Lp{1}}
     +\bigl\|\secdiff{t}F_{\eta_{\nu,\rho}}\bigr\|_{\Lp{1}}
  \qquad\text{for every }t>0 .
\]
This is a pointwise inequality between nonnegative measurable functions of~$t$,
so integrating against $t^{\alpha-2}\,dt$ on $(0,\infty)$ preserves it as an
inequality in $[0,\infty]$; no finiteness of any of the three terms is
needed. In particular the set of pairs at finite distance from a given measure is
closed under the triangle inequality, which is what \Cref{prop:L1-embedding}
uses.
\end{proof}

\begin{proposition}[Metricity of the inhomogeneous form]
\label{prop:metric-inhomogeneous}
For $\alpha\in(0,1)$ and $\lambda>0$, the functional $\dRGinh$ is finite
on all of~$\Prob{1}(\R)$ and defines a metric there.
\end{proposition}

\begin{proof}
Finiteness follows from \Cref{lem:uniform-L1}:
\[
  \int_0^1\int_{\R}
  \frac{|\secdiff{t}\Feta(y)|}{t^{2-\alpha}}\,dy\,dt
  \le 4\int_0^1 t^{\alpha-1}\,dt
  = \frac{4}{\alpha}
  < \infty
  \qquad\text{for }\alpha\in(0,1).
\]
The metric properties follow from those of $\Wone$ (which is a metric on
$\Prob{1}(\R)$) and the linearity argument used in
\Cref{prop:metric-homogeneous}. For the identity of indiscernibles,
$\dRGinh(\mu,\nu)=0$ implies $\Wone(\mu,\nu)=0$, hence $\mu=\nu$.
\end{proof}

\subsection{Besov identification}\label{sec:besov-identification}

The identification below rests on standard Besov theory
\cite{Triebel1983,Peetre1976}; we state it in self-contained form because the
specialization to cumulative potentials, and the constants it produces, are
what the comparison with $\Wone$ (\Cref{sec:comparison}) relies on.

Recall that for $s\in(0,2)$ and $p,q\in[1,\infty)$, the homogeneous
Besov seminorm of a function $f:\R\to\R$ is defined by
\begin{equation}\label{eq:besov-seminorm}
  \|f\|_{\Besov{s}{p}{q}(\R)}
  := \biggl(\int_0^\infty
     \Bigl(t^{-s}\,\omega_2(f,t)_p\Bigr)^q\,\frac{dt}{t}
     \biggr)^{1/q},
\end{equation}
where $\omega_2(f,t)_p:=\sup_{|h|\le t}\|\secdiff{h}f\|_{\Lp{p}(\R)}$ is
the second-order modulus of smoothness. For the \emph{diagonal} case
$q=p$, an equivalent characterization uses the direct integral
\begin{equation}\label{eq:besov-diagonal}
  \|f\|_{\Besov{s}{p}{p}(\R)}^p
  \asymp \int_0^\infty
     \frac{\|\secdiff{t}f\|_{\Lp{p}(\R)}^p}{t^{1+sp}}\,dt,
\end{equation}
with constants depending only on $s$ and $p$
(see \cite[\S5.2.3, Thm.~2]{Triebel1983}).
That theorem is stated modulo polynomials
\cite[\S5.2.3, Rem.~1--2]{Triebel1983}; for $f\in\Lp{p}(\R)$, $p<\infty$,
\eqref{eq:besov-diagonal} holds for $f$ itself, since a polynomial whose second differences
lie in~$\Lp{p}$ is affine.

\begin{theorem}[Besov identification]\label{thm:besov-identification}
For $\alpha\in(0,1)$ and $\mu,\nu\in\Prob{1}(\R)$ with
$\eta=\mu-\nu$, $\Feta=F_\mu-F_\nu$,
\begin{equation}\label{eq:besov-id}
  \dRG(\mu,\nu)
  \;\asymp\;
  \|\Feta\|_{\Besov{1-\alpha}{1}{1}(\R)},
\end{equation}
with constants depending only on~$\alpha$. Equivalently,
$\dRG$ is equivalent to the $\Lp{1}$ Besov seminorm of the cumulative potential at
smoothness index $s=1-\alpha$.
\end{theorem}

\begin{proof}
By definition,
\[
  \dRG(\mu,\nu)
  = \int_0^\infty t^{\alpha-2}\,\|\secdiff{t}\Feta\|_{\Lp{1}(\R)}\,dt.
\]
For $p=q=1$ and $s=1-\alpha\in(0,1)$, the diagonal Besov
characterization~\eqref{eq:besov-diagonal} gives
\[
  \|\Feta\|_{\Besov{1-\alpha}{1}{1}(\R)}
  \asymp \int_0^\infty
    \frac{\|\secdiff{t}\Feta\|_{\Lp{1}(\R)}}{t^{1+(1-\alpha)}}\,dt
  = \int_0^\infty t^{\alpha-2}\,\|\secdiff{t}\Feta\|_{\Lp{1}(\R)}\,dt.
\]
The right-hand side is exactly $\dRG(\mu,\nu)$.
\end{proof}

The identification~\eqref{eq:besov-id} is stated at the level of the
\emph{potential} $\Feta$. Differentiating one order recasts it at the level of
the \emph{measure} $\eta=\Feta'$ (equivalently the density difference
$g=f_\mu-f_\nu$ when $\mu,\nu\ll\mathcal L$), where the smoothness index drops
by one, and this is the level at which the duality of \Cref{sec:dual} is available.

\begin{corollary}[Density-level identification]\label{cor:besov-density}
For $\alpha\in(0,1)$ and $\mu,\nu\in\Prob{1}(\R)$ with $\eta=\mu-\nu$,
\begin{equation}\label{eq:besov-density}
  \dRG(\mu,\nu)\;\asymp\;\|\eta\|_{\Besov{-\alpha}{1}{1}(\R)},
\end{equation}
with constants depending only on~$\alpha$; when $\eta$ has a density
$g=f_\mu-f_\nu$, the right-hand side is $\|g\|_{\Besov{-\alpha}{1}{1}}$.
\end{corollary}

\begin{proof}
The derivative $D=\tfrac{d}{dx}$ is an isomorphism
$\Besov{s}{1}{1}(\R)\to\Besov{s-1}{1}{1}(\R)$ with
$\|Df\|_{\Besov{s-1}{1}{1}}\asymp\|f\|_{\Besov{s}{1}{1}}$ for every $s\in\R$.
Two ingredients enter: the lifting property of homogeneous Besov spaces for the
lift $\dot I_\sigma$ (symbol $|\xi|^{\sigma}$),
\cite[\S5.2.3, Thm.~1]{Triebel1983}, and the fact that in $d=1$ the derivative
differs from $\dot I_{1}$ by the multiplier $2\pi i\,\operatorname{sgn}\xi$ (a
constant multiple of the Hilbert transform~$H$, whose symbol is $-i\,\operatorname{sgn}\xi$), which is bounded on every $\Besov{s}{1}{1}(\R)$ with a
constant that does not depend on~$s$. That last point is elementary, and we include the
argument. In this proof the seminorms are taken in their Littlewood--Paley form, which for
$\Feta\in\Lp1(\R)$ is equivalent to \eqref{eq:besov-seminorm}
\mbox{\cite[\S5.2.3, Thm.~2 and Rem.~1--2]{Triebel1983}}.
Here and below $(\Delta_j)_{j\in\Z}$ denotes a homogeneous Littlewood--Paley
family: $\Delta_jf=\check\psi_j*f$, where $\widehat{\check\psi_j}(\xi)=\psi(2^{-j}\xi)$
for a smooth $\psi$ supported in the annulus $\{1/2\le|\xi|\le2\}$ with
$\sum_{j\in\Z}\psi(2^{-j}\xi)=1$ for $\xi\neq0$; we call $\Delta_jf$ the \emph{blocks}
of~$f$.
On each Littlewood--Paley block, $\Delta_j(Hf)=h_j*\Delta_jf$, where
$\widehat{h_j}(\xi)=-i\,\operatorname{sgn}(\xi)\,\widetilde\psi(2^{-j}\xi)$
and $\widetilde\psi$ equals $1$ on the annulus of $\Delta_j$; the symbol is
smooth and supported away from the origin, so $h_j(x)=2^{j}h(2^{j}x)$ with
$h$ Schwartz and $\|h_j\|_{\Lp1}=\|h\|_{\Lp1}$. Hence
$\|\Delta_j(Hf)\|_{\Lp1}\le\|h\|_{\Lp1}\|\Delta_jf\|_{\Lp1}$ for every~$j$, the block
sums compare term by term for every~$s$, and $H^{2}=-I$ gives the reverse bound.
The same ingredient is used in \Cref{rem:riesz-regularity}.
Applying the isomorphism with $s=1-\alpha$ to $\Feta$, and using $\Feta'=\eta$, gives
$\|\Feta\|_{\Besov{1-\alpha}{1}{1}}\asymp\|\eta\|_{\Besov{-\alpha}{1}{1}}$;
combine with~\eqref{eq:besov-id}.
\end{proof}

\begin{remark}[Interpolation reading]\label{rem:interpolation}
\Cref{thm:besov-identification} can also be read as a real interpolation statement. Let
$\BV(\R)$ carry the seminorm $|f|_{\BV}=\TV(f)$ and, for $f\in\Lp1(\R)$, put
\[
  K(t,f):=\inf_{f=g+h}\bigl(\|g\|_{\Lp1}+t\,|h|_{\BV}\bigr),
  \qquad
  \|f\|_{(\Lp1,\BV)_{\theta,1}}:=\int_0^\infty t^{-\theta}K(t,f)\,\frac{dt}{t}.
\]
Then $K(t,f)\asymp\omega_1(f,t)_1$ and
$(\Lp1(\R),\BV(\R))_{\theta,1}=\Besov{\theta}{1}{1}(\R)$ for $\theta\in(0,1)$, on the
homogeneous scale: both are classical for the pair $(\Lp1,\dot W^{1,1})$
\cite[Thm.~2.4, p.~177, and \S7, Ex.~3, p.~196]{DeVoreLorentz1993}, and mollifying the
$\BV$ component of a decomposition shows that the two pairs have the same $K$-functional.
With $\theta=1-\alpha$,
\[
  \dRG(\mu,\nu)\;\asymp\;\|\Feta\|_{(\Lp1,\BV)_{1-\alpha,1}} .
\]
On the line the two endpoint functionals of the potential are
$\|\Feta\|_{\Lp1}=\Wone(\mu,\nu)$ and $|\Feta|_{\BV}=\|\eta\|_{\TV}$, so $\alpha$ is an
interpolation parameter between total variation ($\alpha\to0$) and $\Wone$
($\alpha\to1$). Both endpoint identities are one-dimensional. The upper bound of
\Cref{thm:W2-control} is the corresponding interpolation inequality: since
$K(t,f)\le\min\{\|f\|_{\Lp1},\,t\,|f|_{\BV}\}$, splitting the integral at
$t_*=\|f\|_{\Lp1}/|f|_{\BV}$ gives
\[
  \|f\|_{(\Lp1,\BV)_{\theta,1}}\;\le\;\frac{1}{\theta(1-\theta)}\,
  \|f\|_{\Lp1}^{1-\theta}\,|f|_{\BV}^{\theta},
\]
with equality for the indicators $f=\ind_{[0,r)}=F_{\delta_0-\delta_r}$, for which
$K(t,f)=\min\{r,2t\}$.
\end{remark}

\subsection{Dual formulation}\label{sec:dual}
The Kan\-to\-ro\-vich--Rubinstein duality identifies $\Wone$ as the integral
probability metric (IPM, \cite{Muller1997}) generated by the unit ball of $\mathrm{Lip}_1$.
By an analogous duality, $\dRG$ is comparable, on the line, to the IPM generated
by the unit ball of the homogeneous H\"older space $\Cdot{\alpha}$:
\[
  \dRG(\mu,\nu)
  \;\asymp\;\|\eta\|_{\Besov{-\alpha}{1}{1}}
  \;\asymp\;
  \sup\Bigl\{\Bigl|\int_\R g\,d\eta\Bigr| : |g|_{\Cdot{\alpha}}\le1\Bigr\}.
\]
For $\alpha\in(0,1)$, $\Cdot{\alpha}$ is the space of $\alpha$-H\"older functions, with
seminorm $|g|_{\Cdot{\alpha}}=\sup_{x\neq y}|g(x)-g(y)|/|x-y|^{\alpha}$; it coincides, with
equivalent seminorms, with the homogeneous Besov space $\Besov{\alpha}{\infty}{\infty}$.
The first equivalence in the display is \Cref{cor:besov-density}. The second, proved next
(\Cref{lem:norming-measures}), is the duality between
$\Besov{-\alpha}{1}{1}$ and $\Besov{\alpha}{\infty}{\infty}$
\cite{Peetre1974,Peetre1976}, stated here for measures and with the H\"older seminorm.

The pair $(\Besov{-\alpha}{1}{1},\Cdot{\alpha})$ sits on both endpoints of the Banach
duality of \cite[Prop.~7.1, p.~317]{Herz1968}, so we state the norming equivalence at the
level of the measure and prove both directions (\Cref{app:dual-proofs}).

\begin{lemma}[Norming duality against the H\"older ball]\label{lem:norming-measures}
Let $\alpha\in(0,1)$ and let $\eta$ be a finite signed measure on~$\R$ with
$\eta(\R)=0$ and $\int_\R|x|\,d|\eta|(x)<\infty$. Then
\begin{equation}\label{eq:norming}
  \sup\Bigl\{\Bigl|\int_\R g\,d\eta\Bigr| : |g|_{\Cdot{\alpha}}\le1\Bigr\}
  \;\asymp\;\|\eta\|_{\Besov{-\alpha}{1}{1}},
\end{equation}
with constants depending only on~$\alpha$; under these hypotheses both sides are finite.
\end{lemma}

\noindent The supremum in \eqref{eq:norming} runs over \emph{all} $g$ with
$|g|_{\Cdot{\alpha}}\le1$, and not only over those in the closure of the Schwartz class
in~$\Cdot{\alpha}$.

\noindent Zero mass lets the test function be normalized by $g(0)=0$, so that
$|g(x)|\le|g|_{\Cdot\alpha}|x|^{\alpha}$, and H\"older's inequality gives
\begin{equation}\label{eq:alpha-moment}
  \int_\R|x|^{\alpha}\,d|\eta|(x)
  \;\le\;\Bigl(\int_\R|x|\,d|\eta|\Bigr)^{\alpha}\,\|\eta\|_{\TV}^{1-\alpha}\;<\;\infty ,
\end{equation}
so every pairing is absolutely convergent. The hypotheses bear on~$\eta$, not on $\mu$
and $\nu$ separately.

\ptitle{\texorpdfstring{Relation to the Zolotarev metric.}{Relation to the Zolotarev metric.}}
The supremum in \eqref{eq:norming}, taken at $\eta=\mu-\nu$, is the \emph{Zolotarev metric}
of order~$\alpha$ \cite{Zolotarev1977,Zolotarev1983,Rachev1991},
\[
  \zeta_\alpha(\mu,\nu)\;:=\;
  \sup\Bigl\{\Bigl|\int_\R g\,d(\mu-\nu)\Bigr| : |g|_{\Cdot{\alpha}}\le1\Bigr\}.
\]
Zolotarev~\cite{Zolotarev1983} defines $\zeta_\alpha$ by this supremum and studies it as an
ideal metric, for use in limit theorems. By \Cref{lem:norming-measures},
$\zeta_\alpha(\mu,\nu)\asymp\|\mu-\nu\|_{\Besov{-\alpha}{1}{1}}$, a comparison with a
function-space norm that we are not aware of in the literature on ideal metrics. With
\Cref{cor:besov-density}:

\begin{corollary}[Primal--dual equivalence]\label{cor:primal-dual}
For $\alpha\in(0,1)$ and $\mu,\nu\in\Prob1(\R)$,
\[
  \dRG(\mu,\nu)\;\asymp\;\zeta_\alpha(\mu,\nu),
\]
with constants depending only on~$\alpha$.
\end{corollary}

\begin{proof}
The discrepancy $\eta=\mu-\nu$ satisfies the hypotheses of \Cref{lem:norming-measures},
whose left-hand side is $\zeta_\alpha(\mu,\nu)$; combine~\eqref{eq:norming}
with~\eqref{eq:besov-density}.
\end{proof}

\noindent The functional $\zeta_\alpha$ is therefore not new. In the terminology of
\cite{UppalEtAl2019} this dual object is a Besov IPM. What this paper adds is the other
side of \Cref{cor:primal-dual}: an explicit integral formula, in terms of the
potential~$\Feta$, together with what that formula makes possible.

\ptitle{\texorpdfstring{Snowflake reading.}{Snowflake reading.}}
There is a second, more concrete reading of $\zeta_\alpha$ that costs only a change
of ground metric. For $\alpha\in(0,1)$ the map $t\mapsto t^{\alpha}$ is concave and vanishes at
the origin, so $\abs{\cdot}^{\alpha}$ is again a metric on~$\R$ --- the $\alpha$-\emph{snowflake} of $\abs{\cdot}$
--- and $\Cdot{\alpha}(\R)=\mathrm{Lip}(\R,\abs{\cdot}^{\alpha})$ with equality of seminorms. The
two unit balls therefore coincide, and Kantorovich--Rubinstein duality applied to the snowflaked
line gives
\[
  \zeta_\alpha(\mu,\nu)\;=\;\Wone^{(\R,\,\abs{\cdot}^{\alpha})}(\mu,\nu),
\]
an identity and not only a comparison. Combined with the equivalence above, $\dRG$ is comparable to the
transport cost of the $\alpha$-snowflaked line.
Nothing here is ours: the snowflake identification
is standard in the theory of Lipschitz spaces and their preduals \cite{Weaver2018,Kalton2004}, and
the duality is available on a separable metric space with an arbitrary continuous symmetric cost
\cite[\S4.3]{Rachev1991}, of which $\abs{x-y}^{\alpha}$ is one.

\ptitle{Integral against supremum.}
The primal form is an \emph{integral} of absolute values of linear functionals of~$\eta$,
whereas the dual form is a \emph{supremum} of them. Two results below turn on this: the
negative definiteness of the dyadic form (\Cref{prop:neg-def}), and the Radon-sliced
equivalence, where the ambient seminorm splits into slices by Fubini
(\Cref{lem:slice-fubini}); a supremum over test functions does not split this way.

\ptitle{Constants.}
Put $\kappa_\alpha:=\alpha^{-1}+(1-\alpha)^{-1}=1/(\alpha(1-\alpha))$, the constant that
governs this scale and degenerates at both endpoints. On Dirac pairs
$\dRG(\delta_0,\delta_r)=4\kappa_\alpha r^{\alpha}$ (\Cref{ex:diracs}) and
$\zeta_\alpha(\delta_0,\delta_r)=r^{\alpha}$, so the comparison $\dRG\asymp\zeta_\alpha$
is not uniform in~$\alpha$. The dual object obeys the upper bound of
\Cref{thm:W2-control} with constant~$1$ and no total-variation factor: for $\pi$ optimal
for $\Wone$ and $|g|_{\Cdot\alpha}\le1$,
\[
  \Bigl|\int g\,d\eta\Bigr|
  =\Bigl|\int[g(x)-g(y)]\,d\pi\Bigr|
  \le\int|x-y|^{\alpha}\,d\pi
  \le\Bigl(\int|x-y|\,d\pi\Bigr)^{\alpha}
  =\Wone^{\alpha},
\]
where the last inequality is Jensen's. The resulting bound $\zeta_\alpha\le\Wone^{\alpha}$ is an equality on Dirac pairs. Likewise
$\Wone\le D^{1-\alpha}\zeta_\alpha$ for measures supported in a set of diameter~$D$,
since a $1$-Lipschitz function there has $|f|_{\Cdot\alpha}\le D^{1-\alpha}$; this is
an equality on $(\delta_0,\delta_D)$, where the constant of \Cref{thm:W1-control} is
slack by the factor $1/\alpha$.

\subsection{Geometric and analytic properties}\label{sec:geometric}%

We record several properties inherited from the Besov structure. Translation invariance is
used without further comment: writing $\tau_a\mu$ for the translation of~$\mu$ by $a\in\R$,
one has $F_{\tau_a\eta}(y)=\Feta(y-a)$ and $\secdiff{t}$ commutes with translations, so
$\dRG(\tau_a\mu,\tau_a\nu)=\dRG(\mu,\nu)$. Scaling is the one that carries information, and
the same law holds in $\R^d$ (\Cref{rem:scaling-Rd}).

\begin{proposition}[Scaling on $\R$]\label{prop:scaling}
For $s>0$, let $S_s\mu$ denote the pushforward of~$\mu$
under $x\mapsto s\,x$. Then, for $\mu,\nu\in\Prob1(\R)$,
\begin{equation}\label{eq:scaling}
  \dRG(S_s\mu,S_s\nu)
  = s^{\alpha}\,\dRG(\mu,\nu).
\end{equation}
\end{proposition}
\begin{proof}
Since $F_{S_s\eta}(y)=\Feta(y/s)$, one has
$\secdiff{t}F_{S_s\eta}(y)=\secdiff{t/s}\Feta(y/s)$; substitute $z=y/s$, $u=t/s$
in~\eqref{eq:dRG-def}.
\end{proof}

\begin{proposition}[$\Lp{1}$ isometric embedding]\label{prop:L1-embedding}
Fix $\alpha\in(0,1)$ and a reference measure $\mu^\star\in\Prob{1}(\R)$, and set
$\mathcal{M}_\alpha:=\{\mu\in\Prob{1}(\R):\dRG(\mu,\mu^\star)<\infty\}$, so that
$\dRG$ is finite on $\mathcal{M}_\alpha\times\mathcal{M}_\alpha$ by the triangle
inequality of \Cref{prop:metric-homogeneous}(iii), which holds in $[0,\infty]$
without any finiteness hypothesis and therefore does yield this closure. The
logarithmic change of variables
$t=e^u$ yields an isometric embedding, after subtraction of a fixed element, of
$(\mathcal{M}_\alpha,\dRG)$ into
$\Lp{1}(\R^2,dy\,du)$.
\end{proposition}

\begin{proof}
Define $\widetilde\Phi_\mu(y,u):=e^{(\alpha-1)u}\,\secdiff{e^u}\!F_\mu(y)$.
Then with $t=e^u$, $dt=e^u\,du$, $t^{\alpha-2}\,dt=e^{(\alpha-1)u}\,du$,
and
\[
  \dRG(\mu,\nu)
  = \int_{\R}\int_{\R}
    \bigl|\widetilde\Phi_\mu(y,u)-\widetilde\Phi_\nu(y,u)\bigr|\,dy\,du
  = \bigl\|\widetilde\Phi_\mu-\widetilde\Phi_\nu\bigr\|_{\Lp{1}(\R^2)}.
\]
Setting
$\Psi_\mu:=\widetilde\Phi_\mu-\widetilde\Phi_{\mu^\star}$ gives the
claimed embedding: $\Psi_\mu\in\Lp{1}(\R^2)$ precisely because
$\|\Psi_\mu\|_{\Lp{1}}=\dRG(\mu,\mu^\star)<\infty$ on $\mathcal{M}_\alpha$.
\end{proof}

\noindent Each
$\widetilde\Phi_\mu$ alone is \emph{not} integrable: for $\mu=\delta_0$ one has
$\|\secdiff{t}F_{\delta_0}\|_{\Lp1}=2t$ for every $t$, and the scale integral
diverges at large~$t$; only differences are integrable.

An isometric embedding into $\Lp1$ makes a metric negative definite, so
\Cref{prop:L1-embedding} yields the negative definiteness of the
\emph{continuous} metric $\dRG$ directly.
This is a cleaner and more general route
than the tree-level argument of \Cref{prop:neg-def}, which we retain because it
also gives the computable, discretized kernel. Via Schoenberg's theorem this
route likewise produces positive definite kernels $\exp(-t\,\dRG)$
(\Cref{cor:pd-kernel}) at the population level.

\begin{remark}[Linear geometry]\label{rem:linear-geometry}
The right-hand side of~\eqref{eq:dRG-def} is a seminorm in $\eta=\mu-\nu$, so the
induced geometry is linear, as it is for $\Wone$ on the line. Mixtures
$\mu_t=(1-t)\mu_0+t\mu_1$ are constant-speed geodesics. Displacement paths are not
rectifiable: $x\mapsto\delta_x$ is an $\alpha$-snowflake embedding,
$\dRG(\delta_a,\delta_b)=4\abs{a-b}^\alpha/(\alpha(1-\alpha))$ (\Cref{ex:diracs}), and
sampling $t\mapsto\delta_{tr}$ at $n$ equally spaced times gives total length
$\asymp r^\alpha n^{1-\alpha}\to\infty$. Averages are mixtures, and minimizing a weighted
sum of distances is a convex problem on a convex set; uniqueness of minimizers is not
automatic, the norm being of $\ell^1$ type.
\end{remark}

\subsection{Extension to $\R^d$}\label{sec:extension-Rd}

The cumulative potential $\Feta(x)=\eta((-\infty,x])$ is intrinsically
one-dimensional: it relies on the total order of~$\R$. In $\R^d$ ($d\ge 2$)
there is no canonical ordering, and a different notion of potential is
needed.

\ptitle{Choice of potential.}
In one dimension, the distributional Fourier transform of the cumulative
potential satisfies $\widehat\Feta(\xi)=(2\pi i\xi)^{-1}\,\widehat\eta(\xi)$,
so $\Feta$ agrees, \emph{up to a Hilbert transform}, with the Riesz potential
of order one of the signed measure~$\eta$: the two symbols have the same
modulus but not the same phase (\Cref{rem:riesz-regularity}).
The natural $d$-dimensional analogue is therefore the Riesz
potential
\begin{equation}\label{eq:riesz-potential-Rd}
  I_1\eta(x) := \frac{1}{\gamma_d}\int_{\R^d}\frac{d\eta(y)}{|x-y|^{d-1}},
  \qquad
  \widehat{I_1\eta}(\xi) = (2\pi|\xi|)^{-1}\,\widehat\eta(\xi),
\end{equation}
where $\gamma_d$ is the normalizing constant of the Riesz kernel of order one,
$\gamma_d=2\pi^{(d+1)/2}/\Gamma\bigl(\tfrac{d-1}{2}\bigr)$
\cite[Ch.\,V, (4), p.~117]{Stein1970}.
The second identity is the symbol of $I_1$ in the normalization fixed in
\S\ref{sec:definition}, valid for Schwartz data
\cite[Ch.\,V, Lemma~1(b), p.~117]{Stein1970}; for a finite measure we take the
kernel expression as the definition. Throughout, in $\R^d$ the notation
$F_\eta$ refers to the Riesz potential $F_\eta=I_1\eta$, and to it only.

The kernel is locally integrable, which is all that is needed for the potential
to be a function rather than a distribution modulo polynomials:

\begin{lemma}[Well-posedness of the Riesz potential]\label{lem:riesz-wellposed}
Let $\eta$ be a finite signed measure on $\R^d$, $d\ge2$. Then the defining
integral converges absolutely for almost every~$x$, and for every ball $B$ of
radius~$R$,
\begin{equation}\label{eq:riesz-L1loc}
  I_1\eta\;\in\;\Lp1_{\mathrm{loc}}(\R^d),
  \qquad
  \int_{B}\bigl|I_1\eta\bigr|
  \;\le\;\frac{\bigl|\Sphere^{d-1}\bigr|\,R}{\gamma_d}\,\|\eta\|_{\TV}.
\end{equation}
In particular $I_1\eta$ is a function, for every finite signed measure
and with no zero-mass condition.
\end{lemma}

\begin{proof}
Since $d-1<d$, the kernel $|z|^{1-d}$ is integrable on bounded sets. Tonelli
gives
\[
  \int_B\int_{\R^d}\frac{d|\eta|(y)}{|x-y|^{d-1}}\,dx
  =\int_{\R^d}\Bigl(\int_B\frac{dx}{|x-y|^{d-1}}\Bigr)\,d|\eta|(y).
\]
For fixed~$y$ the integrand $x\mapsto|x-y|^{1-d}$ is radially decreasing
about~$y$, so its integral over a set of measure $|B|$ is largest on the ball of
that measure centred at~$y$; hence, for every~$y$,
\[
  \int_B\frac{dx}{|x-y|^{d-1}}
  \;\le\;\int_{|z|\le R}\frac{dz}{|z|^{d-1}}
  \;=\;\bigl|\Sphere^{d-1}\bigr|\,R .
\]
This gives \eqref{eq:riesz-L1loc}; in particular the defining integral converges
absolutely a.e.\ on~$B$ and $I_1\eta\in\Lp1(B)$. As $B$ was arbitrary,
$I_1\eta\in\Lp1_{\mathrm{loc}}$.
\end{proof}

\ptitle{The ambient metric.}
With the Riesz potential of \Cref{lem:riesz-wellposed} in hand, we define
the $\R^d$ extension of $\dRG$ by the scale integral of second differences that defines it
on the line, now taken in every direction.

\begin{definition}[{$\dRG$ in $\R^d$}]\label{def:dRG-Rd}
Let $d\ge 2$ and $\alpha\in(0,1)$. For probability measures $\mu,\nu$ on $\R^d$ with $\eta=\mu-\nu$, define
\begin{equation}\label{eq:dRG-Rd}
  \dRG(\mu,\nu)
  := \int_{\Sphere^{d-1}}\int_0^\infty
     \frac{\|\secdiff{tv}F_\eta\|_{\Lp1(\R^d)}}{t^{2-\alpha}}\,dt\dsigma(v)
     \;\in\;[0,\infty],
\end{equation}
\noindent where $F_\eta:=I_1\eta$ is the Riesz potential of \eqref{eq:riesz-potential-Rd},
a function by \Cref{lem:riesz-wellposed}, $\secdiff{tv}F(x):=F(x+tv)-2F(x)+F(x-tv)$ is the second difference of step~$t>0$ in
the direction $v\in\Sphere^{d-1}$, and $\sigma$ is the uniform probability measure
on~$\Sphere^{d-1}$.
\end{definition}

The right-hand side of \eqref{eq:dRG-Rd} is the difference form of the homogeneous Besov
seminorm of $F_\eta$ at smoothness $1-\alpha$, the one that reduces to \eqref{eq:dRG-def}
on the line; we write $\mathsf D(f)$ for it with a function~$f$ in place of~$F_\eta$, so
that $\dRG(\mu,\nu)=\mathsf D(F_\eta)$. For compactly supported measures it is equivalent
to the Littlewood--Paley form of the same seminorm (\Cref{thm:sliced-equivalence}).

The form $\mathsf D$ is homogeneous,
matching the homogeneous scale in which
\Cref{thm:besov-identification} identifies the one-dimensional metric. Since the
Riesz symbol is itself homogeneous, the whole composite $\eta\mapsto\dRG$ inherits
the exact scaling law of the real line:

\begin{remark}[Exact scaling law in $\R^d$]\label{rem:scaling-Rd}
For $s>0$ let $S_s$ denote the dilation $x\mapsto s\,x$ and
$\mu_s:=(S_s)_\#\mu$. Then
\begin{equation}\label{eq:scaling-Rd}
  \dRG(\mu_s,\nu_s)\;=\;s^{\alpha}\,\dRG(\mu,\nu),
  \qquad s>0,
\end{equation}
exactly as in \Cref{prop:scaling}, and with the same exponent in every
dimension. Indeed the kernel of \eqref{eq:riesz-potential-Rd} is homogeneous of degree
$1-d$, so
\[
  I_1\eta_s(x)=\gamma_d^{-1}\int|x-sw|^{1-d}\,d\eta(w)=s^{1-d}\,(I_1\eta)(x/s) ;
\]
and the functional $\mathsf D$ of \eqref{eq:dRG-Rd} satisfies
$\mathsf D(f(\cdot/s))=s^{\,d-1+\alpha}\,\mathsf D(f)$: the $\Lp1(\R^d)$ norm of
$\secdiff{tv}\bigl(f(\cdot/s)\bigr)$ is $s^{d}$ times that of $\secdiff{(t/s)v}f$,
and the substitution $t=su$ contributes $s^{\alpha-1}$. The
two dimensional factors cancel, $s^{1-d}\cdot s^{\,d-1+\alpha}=s^{\alpha}$,
leaving an exponent free of~$d$.
\end{remark}

The functional is finite on $\Prob1(\R^d)$, the probability measures on~$\R^d$ with
finite first moment, and the H\"older bound of the line holds in every dimension.

\begin{lemma}[{Uniform directional bound}]\label{lem:Sv-bound}
Let $d\ge2$, $\alpha\in(0,1)$, and let $\mu,\nu$ be probability measures on~$\R^d$
supported in $B(0,R)$, with $\eta=\mu-\nu$. For every $v\in\Sphere^{d-1}$,
\begin{equation}\label{eq:Sv-bound}
  \int_0^\infty t^{\alpha-2}\,\|\secdiff{tv}F_\eta\|_{\Lp1(\R^d)}\,dt
  \;\le\;B_{\alpha,d}\,R^{\alpha} ,
\end{equation}
with a constant $B_{\alpha,d}\lesssim_d\alpha^{-1}+(1-\alpha)^{-2}$ depending only on
$\alpha$ and~$d$.
\end{lemma}

The proof, in \Cref{app:MC-proof}, uses only that the Riesz kernel is homogeneous and
radial and that $\eta$ has zero mass. The exponent of~$R$ is the one forced by
\Cref{rem:scaling-Rd}.

\begin{proposition}[{Finiteness and H\"older bound in $\R^d$}]\label{prop:holder-Rd}
Let $d\ge2$, $\alpha\in(0,1)$, and $b_{\alpha,d}:=\dRG(\delta_0,\delta_{e_1})$ for a unit
vector~$e_1$. Then $b_{\alpha,d}$ is finite and does not depend on the choice of~$e_1$, and:
\begin{enumerate}[\quad\rm(i)]
  \item $\dRG(\delta_x,\delta_y)=b_{\alpha,d}\,|x-y|^{\alpha}$ for all $x,y\in\R^d$;
  \item for all $\mu,\nu\in\Prob1(\R^d)$, with the infimum taken over the couplings $\pi$
    of $\mu$ and~$\nu$,
    \[
      \dRG(\mu,\nu)\;\le\;b_{\alpha,d}\,\inf_{\pi}\int|x-y|^{\alpha}\,d\pi(x,y)
      \;\le\;b_{\alpha,d}\,\Wone(\mu,\nu)^{\alpha} .
    \]
\end{enumerate}
In particular $\dRG$ is finite on $\Prob1(\R^d)$, and both inequalities of~(ii) are
equalities on pairs of Dirac masses.
\end{proposition}

\begin{proof}
(i) Three invariances of \eqref{eq:dRG-Rd} are used. \emph{Translations:} $I_1$ is a
convolution, so translating $\eta$ translates $F_\eta$, and the $\Lp1(\R^d)$ norm of a
second difference does not change. \emph{Rotations:} the kernel is radial, so
$I_1(O_\#\eta)=(I_1\eta)\circ O^{-1}$ for an orthogonal map~$O$; since
$\secdiff{tv}(G\circ O^{-1})=(\secdiff{t\,O^{-1}v}G)\circ O^{-1}$ and $\sigma$ is invariant
under rotations, $\mathsf D(G\circ O^{-1})=\mathsf D(G)$. \emph{Dilations:}
\Cref{rem:scaling-Rd}. Hence
$\dRG(\delta_x,\delta_y)=\dRG(\delta_0,\delta_{y-x})
=|x-y|^{\alpha}\,\dRG(\delta_0,\delta_{e_1})$, and the rotation invariance shows that the last
factor is the same for every unit vector~$e_1$. It is finite: the pair
$(\delta_0,\delta_{e_1})$ is supported in $B(0,2)$, \Cref{lem:Sv-bound} bounds the inner
integral of \eqref{eq:dRG-Rd} uniformly in~$v$, and $\sigma$ is a probability measure.

(ii) Let $\pi$ be a coupling of $\mu$ and~$\nu$, and write
$\Phi_{x,y}:=I_1(\delta_x-\delta_y)$. Since $\mu$ and $\nu$ are the marginals of~$\pi$, and the
defining integrals of $I_1\mu$ and $I_1\nu$ converge absolutely for a.e.~$z$
(\Cref{lem:riesz-wellposed}), for a.e.\ $z\in\R^d$
\[
  F_\eta(z)=\int\Phi_{x,y}(z)\,d\pi(x,y) .
\]
Taking second differences and absolute values, and integrating in~$z$ by Tonelli's
theorem,
$\|\secdiff{tv}F_\eta\|_{\Lp1(\R^d)}\le\int\|\secdiff{tv}\Phi_{x,y}\|_{\Lp1(\R^d)}\,d\pi(x,y)$
for every $t>0$ and $v\in\Sphere^{d-1}$. Integrating against $t^{\alpha-2}\,dt\dsigma(v)$,
again by Tonelli, and using~(i),
\[
  \dRG(\mu,\nu)\;\le\;\int\dRG(\delta_x,\delta_y)\,d\pi(x,y)
  \;=\;b_{\alpha,d}\int|x-y|^{\alpha}\,d\pi(x,y) .
\]
This is the first inequality. The second is Jensen's inequality for the concave
function $r\mapsto r^{\alpha}$ and the probability measure~$\pi$, followed by the infimum
over~$\pi$. If $\mu=\delta_x$ and $\nu=\delta_y$ the only coupling is $\delta_{(x,y)}$, and
both inequalities are equalities by~(i).
\end{proof}

The middle term of~(ii) is the transport cost for the ground metric $|x-y|^{\alpha}$,
as in \Cref{sec:dual}.

\begin{proposition}[{$\dRG$ is a metric in $\R^d$}]\label{prop:metric-Rd}
Let $d\ge2$ and $\alpha\in(0,1)$. The functional $\dRG$ is a metric on $\Prob1(\R^d)$.
\end{proposition}

\begin{proof}
Symmetry and nonnegativity are immediate. The triangle inequality holds
because $\eta\mapsto I_1\eta$ is linear and
the right-hand side of \eqref{eq:dRG-Rd} is a seminorm in~$F_\eta$; exactly as in
\Cref{prop:metric-homogeneous}(iii) it is obtained under the integral sign and is valid in
$[0,\infty]$, and $\dRG$ is finite on $\Prob1(\R^d)$ by \Cref{prop:holder-Rd}.

For the identity of indiscernibles, suppose $\dRG(\mu,\nu)=0$. The argument
runs in two steps: first that $\widehat{F_\eta}$ is supported at the origin,
then that $\widehat{F_\eta}$ and $\widehat\eta$ have the same zero set off
the origin.

\emph{Step 1.} If \eqref{eq:dRG-Rd} vanishes, then $\secdiff{tv}F_\eta=0$ a.e.\ on~$\R^d$
for a.e.\ $(t,v)$. Mollify as in the proof of \Cref{lem:affine-char}:
$F_\varepsilon:=F_\eta*\chi_\varepsilon$ is smooth and $\secdiff{tv}F_\varepsilon\equiv0$ for
a.e.\ $(t,v)$, hence for all of them by continuity. Dividing by $t^2$ and letting $t\to0$
gives $\partial_v^2F_\varepsilon\equiv0$ for every direction~$v$, so $F_\varepsilon$ is affine,
and so is its $\Lp1_{\mathrm{loc}}$ limit $F_\eta$. Hence $\widehat{F_\eta}$
is supported in $\{0\}$.

\emph{Step 2.} By \Cref{lem:riesz-wellposed} the potential is locally
integrable, and the bound \eqref{eq:riesz-L1loc} is uniform in the centre of the ball, so
$(1+|x|)^{-d-1}F_\eta\in\Lp1(\R^d)$ and $F_\eta$ defines a tempered distribution. Testing against
Schwartz functions supported away from the origin and using Fubini transfers
the symbol identity of \eqref{eq:riesz-potential-Rd}, stated there for
Schwartz data, to $\eta$, giving
$\widehat{F_\eta}=(2\pi|\xi|)^{-1}\widehat\eta(\xi)$ for $\xi\ne0$.

Combining the two steps, $\widehat\eta(\xi)=0$ for every $\xi\ne0$. Since
$\widehat\eta$ is the Fourier transform of a finite measure it is
continuous, so $\widehat\eta\equiv0$, and therefore $\eta=0$, that is
$\mu=\nu$.
\end{proof}

\begin{remark}[{The Littlewood--Paley form, and the case $d=1$}]\label{rem:riesz-regularity}
Let $\eta$ be a signed measure
with $\eta(\R^d)=0$ supported in a set of diameter~$D$, and write
$|F|_{\Besov{1-\alpha}{1}{1}(\R^d)}:=\sum_{j\in\Z}2^{(1-\alpha)j}\|\Delta_jF\|_{\Lp1(\R^d)}$
for the Littlewood--Paley form of the seminorm, with blocks $\Delta_j$ defined in~$\R^d$ as in
the proof of \Cref{cor:besov-density}. Then
\begin{equation}\label{eq:riesz-seminorm-bound}
  |I_1\eta|_{\Besov{1-\alpha}{1}{1}(\R^d)}
  \;\lesssim\;\bigl(\alpha^{-1}+(1-\alpha)^{-1}\bigr)\,D^{\alpha}\,\|\eta\|_{\TV},
  \qquad\alpha\in(0,1),
\end{equation}
where the implied constant
depends only on~$d$. Indeed, at every frequency
$\|\Delta_jI_1\eta\|_{\Lp1}\lesssim2^{-j}\|\Delta_j\eta\|_{\Lp1}$, and
$\|\Delta_j\eta\|_{\Lp1}$ admits two bounds: the trivial one
$\|\Delta_j\eta\|_{\Lp1}\lesssim\|\eta\|_{\TV}$, and, writing
$\Delta_j\eta(x)=\int\bigl(\check\psi_j(x-y)-\check\psi_j(x-y_0)\bigr)\,d\eta(y)$
for any fixed $y_0$ in the support --- legitimate precisely because
$\eta(\R^d)=0$ --- the coarse-scale bound
$\|\Delta_j\eta\|_{\Lp1}\lesssim2^{j}D\,\|\eta\|_{\TV}$, from
$\|\nabla\check\psi_j\|_{\Lp1}\asymp2^{j}$. Hence
\[
  |I_1\eta|_{\Besov{1-\alpha}{1}{1}}
  \;\lesssim\;\|\eta\|_{\TV}\sum_{j\in\Z}2^{-j\alpha}\min\bigl(1,2^{j}D\bigr),
\]
and splitting the sum at $2^{j}=D^{-1}$ gives $D^{\alpha}/(1-\alpha)$ from the
low-frequency branch and $D^{\alpha}/\alpha$ from the high-frequency one.
Zero mass is used: without it the low-frequency branch is only $\|\eta\|_{\TV}$ and
$\sum_{j<0}2^{-j\alpha}$ diverges. The growth $D^{\alpha}$ is the one forced by
\eqref{eq:scaling-Rd}.
Global integrability is lost: $|z|^{1-d}$ is not integrable at
infinity, and under zero mass the leading term of $I_1\eta$ at infinity is the dipole
field $(d-1)\gamma_d^{-1}\,m\cdot x/|x|^{d+1}$, with $m=\int x\,d\eta(x)$ the difference of
the means, of order $|x|^{-d}$ (compare \Cref{lem:riesz-tail}(a)); so
$I_1\eta\notin\Lp1(\R^d)$ unless the two means coincide, and the pair
$(\Lp1,\BV)$ of \Cref{rem:interpolation} has no counterpart for $d\ge2$.

At $d=1$ the kernel $|z|^{1-d}$ is constant and $I_1$ exists only as the Fourier
multiplier $(2\pi\abs\xi)^{-1}$, whereas the primitive $\Feta$ has symbol
$(2\pi i\xi)^{-1}$: the two differ by the Hilbert transform, $I_1\eta=-H\Feta$. Since
$H$ is bounded on $\Besov{1-\alpha}{1}{1}(\R)$ with $H^2=-I$ (proof of \Cref{cor:besov-density}),
$|I_1\eta|_{\Besov{1-\alpha}{1}{1}(\R)}\asymp|\Feta|_{\Besov{1-\alpha}{1}{1}(\R)}$, so the two potentials give equivalent functionals. On the line
the object is always the primitive~$\Feta$.
\end{remark}

Direct computation of~\eqref{eq:dRG-Rd} requires evaluating
$d$-dimensional integrals of second differences in all directions. In~\Cref{sec:sliced}, we develop two
complementary strategies: a \emph{dyadic discretization} that replaces
the scale integral by a bilaterally equivalent tree-structured sum (with the bonus of
producing positive definite kernels), and a \emph{Radon-sliced}
formulation that reproduces the ambient metric exactly
by averaging one-dimensional scale integrals along all affine lines.

\section{Comparison with Wasserstein distances}\label{sec:comparison}

We establish two-sided comparison bounds between $\dRG$ and the
Wasserstein distance~$\Wone$ on the real line.
Both have counterparts in~$\R^d$: the upper bound is \Cref{prop:holder-Rd} and the
lower bound is \Cref{prop:lower-Rd}.
The bounds are asymmetric: $\Wone$ is controlled linearly by~$\dRG$
(so $\dRG$ is finer on measures with  bounded support), but $\dRG$
is controlled by a \emph{fractional power}~$\Wone^\alpha$ of~$\Wone$.
The upper bound is sharp, as confirmed by the
examples in~\Cref{sec:strict-separation}.%

\subsection{Lower bound\texorpdfstring{ of $\dRG$}{ of dRG}: $\dRG$ refines $\Wone$}\label{sec:lower-bound}

The first bound shows that $\dRG$ is at least as fine as $\Wone$:
any two measures that are close in~$\dRG$ are necessarily close
in~$\Wone$. The proof exploits a disjoint-support phenomenon
at scales exceeding the diameter of the support.

\begin{lemma}[Coarse-scale plateau]\label{lem:plateau}
Let $f\in\Lp{1}(\R)$ be supported in an interval of diameter at
most~$D$. Then
\begin{equation}\label{eq:plateau}
  \|\secdiff{t}f\|_{\Lp{1}} = 4\,\|f\|_{\Lp{1}}
  \qquad\text{for every } t>D.
\end{equation}
\end{lemma}

\begin{proof}
For $t>D$ the three translates $f(\cdot+t)$, $f(\cdot)$ and
$f(\cdot-t)$ have pairwise disjoint supports: each is contained in an
interval of length~$D$, and successive centers are separated by~$t>D$.
Hence the triangle inequality in $\Lp{1}$ is an equality,
$\|\secdiff{t}f\|_{\Lp{1}}
=\|f(\cdot+t)\|_{\Lp{1}}+2\|f\|_{\Lp{1}}+\|f(\cdot-t)\|_{\Lp{1}}
=4\|f\|_{\Lp{1}}$.
\end{proof}

\begin{theorem}[$\Wone$ control]\label{thm:W1-control}
Let $\alpha\in(0,1)$, $D>0$, and let $\mu,\nu$ be probability measures
on~$\R$ supported in an interval of diameter at most~$D$.
Then
\begin{equation}\label{eq:W1-bound}
  \Wone(\mu,\nu) \;\le\;
  \frac{(1-\alpha)\,D^{1-\alpha}}{4}\;\dRG(\mu,\nu).
\end{equation}
\end{theorem}

\begin{proof}
Set $f:=\Feta$, which is supported in an interval~$\Omega$
of length at most~$D$, with
$\Wone(\mu,\nu)=\|f\|_{\Lp{1}}$ by the Vallender
identity~\cite{DallAglio1956,Vallender1974}.
We lower-bound $\dRG$ by restricting
the defining integral~\eqref{eq:dRG-def} to scales $t>D$, where
\Cref{lem:plateau} applies. Integrating over $t>D$:
\begin{align*}
  \dRG(\mu,\nu)
  &= \int_0^\infty t^{\alpha-2}\,\|\secdiff{t}f\|_{\Lp{1}}\,dt
  \;\ge\; \int_D^\infty t^{\alpha-2}\cdot 4\,\|f\|_{\Lp{1}}\,dt\\
  &= \frac{4\,D^{\alpha-1}}{1-\alpha}\,\Wone(\mu,\nu).
\end{align*}
Rearranging gives~\eqref{eq:W1-bound}.
\end{proof}

\subsection{Upper bound\texorpdfstring{ of $\dRG$}{ of dRG}: H\"older control by $\Wone$}\label{sec:upper-bound}

The more interesting direction is the upper bound. We show that
$\dRG$ is controlled by a \emph{fractional power} of~$\Wone$,
with an exponent that is sharp.

\begin{theorem}[H\"older upper bound]\label{thm:W2-control}
Let $\alpha\in(0,1)$ and let $\mu,\nu$ be probability measures
on~$\R$ with $\eta=\mu-\nu$. Then
\begin{equation}\label{eq:W2-bound}
  \dRG(\mu,\nu)
  \;\le\; \frac{2^{1+\alpha}}{\alpha(1-\alpha)}\;
  \Wone(\mu,\nu)^\alpha\cdot\|\eta\|_{\TV}^{1-\alpha}.
\end{equation}
Since $\|\eta\|_{\TV}\le 2$ for probability measures and
$\Wone\le\Wtwo$ (by H\"older's inequality on the transport cost),
this implies
\begin{equation}\label{eq:W2-bound-simple}
  \dRG(\mu,\nu)
  \;\le\; \frac{4}{\alpha(1-\alpha)}\;\Wtwo(\mu,\nu)^\alpha.
\end{equation}
The exponent~$\alpha$ is sharp: \eqref{eq:W2-bound} is attained, with matching constant, by every Dirac pair $\eta_r=\delta_0-\delta_r$
(see~\Cref{ex:diracs}).
\end{theorem}

For probability measures $\|\eta\|_{\TV}\le2$, and~\eqref{eq:W2-bound} then
reduces to the bound~\eqref{eq:finiteness-bound} of \Cref{prop:finiteness}, which is
therefore attained on Dirac pairs as well. Step~1 reproves the second bound
of~\eqref{eq:secdiff-elementary} for arbitrary $f\in\Lp{1}\cap\BV(\R)$;
for $f=\Feta$ it is \Cref{lem:uniform-L1}.

\begin{proof}
Set $s:=1-\alpha\in(0,1)$ and $f:=\Feta$.
By the Vallender identity, $\|f\|_{\Lp{1}}=\Wone(\mu,\nu)$,
and $\TV(f)=\|\eta\|_{\TV}$ since $f'=\eta$ in the sense of distributions.

\medskip\noindent\emph{Step~1: Elementary bounds on second differences.}
For any $f\in\Lp{1}(\R)$ with bounded variation:
\begin{equation}\label{eq:secdiff-elementary}
  \|\secdiff{t}f\|_{\Lp{1}}
  \;\le\; \min\!\bigl(4\,\|f\|_{\Lp{1}},\;
    2t\,\TV(f)\bigr).
\end{equation}
The first bound follows from the triangle inequality:
$|\secdiff{t}f(x)|=|f(x+t)-2f(x)+f(x-t)|\le|f(x+t)|+2|f(x)|+|f(x-t)|$,
giving $\|\secdiff{t}f\|_{\Lp{1}}\le 4\|f\|_{\Lp{1}}$.
For the second bound, write
$\secdiff{t}f(x)=[f(x+t)-f(x)]-[f(x)-f(x-t)]$.
Since $f\in\BV(\R)$ with distributional derivative $df$,
each first difference satisfies $|f(x+t)-f(x)|\le|df|((x,x+t])$,
whence $|\secdiff{t}f(x)|\le|df|((x-t,x+t])$.
Integrating and applying Fubini:
$\|\secdiff{t}f\|_{\Lp{1}}\le\int_\R|df|((x-t,x+t])\,dx
= 2t\,|df|(\R) = 2t\,\TV(f)$.

\medskip\noindent\emph{Step~2: Interpolation of the Besov seminorm.}
Define the crossover scale
$t_*:=2\|f\|_{\Lp{1}}/\TV(f)$, at which the two bounds
in~\eqref{eq:secdiff-elementary} are equal.
Since the bounds in~\eqref{eq:secdiff-elementary} are nondecreasing in~$t$,
they hold for every $|h|\le t$ and hence for the modulus
$\omega_2(f,t)_1=\sup_{|h|\le t}\|\secdiff{h}f\|_{\Lp{1}}$ itself.
Split the Besov integral at~$t_*$:
\begin{align*}
  \|f\|_{\Besov{s}{1}{1}}
  &= \int_0^{t_*}\!\!t^{-s-1}\,\omega_2(f,t)_1\,dt
    + \int_{t_*}^\infty\!\!t^{-s-1}\,\omega_2(f,t)_1\,dt \\
  &\le \int_0^{t_*}\!\!t^{-s-1}\cdot 2t\,\TV(f)\,dt
    + \int_{t_*}^\infty\!\!t^{-s-1}\cdot 4\|f\|_{\Lp{1}}\,dt \\
  &= \frac{2\,\TV(f)}{1-s}\,t_*^{1-s}
    + \frac{4\,\|f\|_{\Lp{1}}}{s}\,t_*^{-s}.
\end{align*}
Substituting $t_*=2\|f\|_{\Lp{1}}/\TV(f)$ and simplifying:
\begin{equation}\label{eq:besov-interpolation}
  \|f\|_{\Besov{s}{1}{1}}
  \;\le\;
  \frac{2^{2-s}}{s(1-s)}\;
  \|f\|_{\Lp{1}}^{1-s}\;\TV(f)^{s}.
\end{equation}

\medskip\noindent\emph{Step~3: Conclusion.}
With $s=1-\alpha$, $f=\Feta$, $\|f\|_{\Lp{1}}=\Wone(\mu,\nu)$,
and $\TV(f)=\|\eta\|_{\TV}$,
the metric
$\dRG(\mu,\nu)=\int_0^\infty t^{\alpha-2}\,
\|\secdiff{t}\Feta\|_{\Lp{1}}\,dt$
of~\eqref{eq:dRG-def} is dominated by the integral bounded in Step~2,
since $\|\secdiff{t}\Feta\|_{\Lp{1}}\le\omega_2(\Feta,t)_1$ pointwise in~$t$.
Hence~\eqref{eq:besov-interpolation} gives~\eqref{eq:W2-bound}
directly, and substituting $\|\eta\|_{\TV}\le 2$ and
$\Wone\le\Wtwo$ yields~\eqref{eq:W2-bound-simple}.
\end{proof}

\begin{remark}[Sharpness]\label{rem:upper-sharpness}
For $\eta_r=\delta_0-\delta_r$, the exact computations
in~\Cref{ex:diracs} give
$\dRG=\frac{4r^\alpha}{\alpha(1-\alpha)}$ and $\Wone=r$,
$\|\eta_r\|_{\TV}=2$.
Substituting into~\eqref{eq:W2-bound}:
$\frac{2^{1+\alpha}}{\alpha(1-\alpha)}\cdot r^\alpha\cdot 2^{1-\alpha}
=\frac{4}{\alpha(1-\alpha)}\,r^\alpha$,
which \emph{equals} the exact value of~$\dRG$.
The bound~\eqref{eq:W2-bound} is an \emph{equality} for every $r>0$ on the Dirac family, so it is sharp not only in the exponent $\alpha$ but in the constant: the optimal constant in~\eqref{eq:W2-bound} over Dirac pairs is exactly $2^{1+\alpha}/(\alpha(1-\alpha))$, equivalently $4/(\alpha(1-\alpha))$ after $\|\eta\|_{\TV}=2$.%

\end{remark}

\begin{corollary}[Sandwich bound, inhomogeneous form]\label{cor:sandwich}
Let $\alpha\in(0,1)$ and $\lambda>0$.
For all probability measures $\mu,\nu$ on~$\R$,
\begin{equation}\label{eq:sandwich-inh}
  \lambda\,\Wone(\mu,\nu)
  \;\le\; \dRGinh(\mu,\nu)
  \;\le\; \frac{4}{\alpha(1-\alpha)}\,\Wone(\mu,\nu)^\alpha
         + \lambda\,\Wone(\mu,\nu).
\end{equation}
\end{corollary}

\noindent The lower bound follows directly from
definition~\eqref{eq:dRG-inh-def}.
The upper bound applies \Cref{thm:W2-control} to the Besov
term of~\eqref{eq:dRG-inh-def}: the integral over
$(0,1)$ is bounded by the full Besov seminorm, and
$\|\eta\|_{\TV}\le 2$ for probability measures.
In particular, $\dRGinh$ and $\Wone$ induce equivalent topologies
on $\Prob{1}(\R)$.

The topology just named is the weak one, and saying so separates the interior of
the range from its left endpoint. Fix a bounded interval and let $\mu,\nu$ range
over probability measures supported in it: for every $\alpha\in(0,1)$ the
two-sided comparison of \Cref{thm:W1-control} and \Cref{thm:W2-control} makes
$\dRG$ induce the same topology as $\Wone$ there, so a sequence converges in
$\dRG$ precisely when it converges weakly; for $\dRGinh$ the statement on all of
$\Prob1(\R)$ is \Cref{cor:sandwich} above. The limiting metric at $\alpha\to0$
does not behave this way: $\delta_{1/n}\to\delta_0$ weakly, while
$\|\delta_{1/n}-\delta_0\|_{\TV}=2$ for every~$n$. Moving $\alpha$ towards the
fine-scale end therefore redistributes emphasis across scales without leaving the
weak topology, and that property is lost only in the limit.

\begin{remark}[Calibration of the anchor parameter]%
\label{rem:calibration-lambda}
By \Cref{lem:plateau}, for measures supported in an interval of
diameter~$D$ the homogeneous metric accumulates a contribution of
exactly $4\,\Wone\cdot D^{\alpha-1}/(1-\alpha)$ from scales $t>D$.
In the inhomogeneous form~\eqref{eq:dRG-inh-def}, the scale
integral is truncated at $t=1$ and the anchor term $\lambda\,\Wone$
replaces the tail.
Matching these two contributions at the truncation scale
$D=1$ gives the natural calibration
\begin{equation}\label{eq:lambda-calibration}
  \lambda \;\approx\; \frac{4}{1-\alpha}\,.
\end{equation}
For measures supported in an interval of diameter~$D\ne 1$, the
same argument yields $\lambda\approx 4\,D^{\alpha-1}/(1-\alpha)$,
encoding the characteristic length scale of the problem.
With the calibration~\eqref{eq:lambda-calibration}, defining the ratio
$\mathcal{R}:=\dRGinh/(\lambda\,\Wone)$, the sandwich becomes
\begin{equation}\label{eq:sandwich-dimensionless}
  1 \;\le\; \mathcal{R} \;\le\; 1 + \frac{1}{\alpha}\,\Wone^{\alpha-1}.
\end{equation}
\end{remark}

\subsection{\texorpdfstring{The comparison in $\R^d$}{The comparison in R\textasciicircum d}}\label{sec:comparison-Rd}

In~$\R^d$, $d\ge2$, the upper bound is \Cref{prop:holder-Rd}, with the same exponent as in
\Cref{thm:W2-control}. The lower bound is the following.

\begin{proposition}[{Lower bound in $\R^d$}]\label{prop:lower-Rd}
Let $d\ge2$, $\alpha\in(0,1)$, and let $\mu,\nu$ be probability measures on~$\R^d$
supported in a set of diameter~$D$, with $\eta=\mu-\nu$. Put
$\kappa_d:=\int_{\Sphere^{d-1}}|v_1|\dsigma(v)
=\Gamma(d/2)\big/\bigl(\sqrt\pi\,\Gamma((d+1)/2)\bigr)$ and
\[
  \zeta_\alpha(\mu,\nu)\;:=\;\sup\Bigl\{\Bigl|\int_{\R^d}g\,d\eta\Bigr| :
  |g(x)-g(y)|\le|x-y|^{\alpha}\ \text{for all }x,y\in\R^d\Bigr\}.
\]
Then
\begin{equation}\label{eq:lower-Rd}
  \zeta_\alpha(\mu,\nu)\;\le\;\frac{1}{\pi\kappa_d}\,\dRG(\mu,\nu)
  \qquad\text{and}\qquad
  \Wone(\mu,\nu)\;\le\;\frac{D^{1-\alpha}}{\pi\kappa_d}\,\dRG(\mu,\nu).
\end{equation}
\end{proposition}

The constant does not depend on~$\alpha$; $\kappa_2=2/\pi$ and $\kappa_3=1/2$. The power
of~$D$ is the one forced by \Cref{rem:scaling-Rd}. The proof of \Cref{thm:W1-control} does not
extend: it rests on \Cref{lem:plateau}, and in~$\R^d$ the potential $I_1\eta$ is not compactly
supported and, unless the two means coincide, not integrable (\Cref{rem:riesz-regularity}).
The argument below pairs the second differences of the potential with those of a test
function.
That transport distances are bounded by Besov norms of negative smoothness of $\mu-\nu$ is
known: for $\Wone$ and densities on the cube it is noted in \cite{NilesWeedBerthet2022}, and
\cite{Zighem2026} bounds $W_p^p$, $p\ge1$, by the $\BesovI{-p}{1}{1}$ norm for measures on a
ball. \Cref{prop:lower-Rd} is the corresponding statement for the cost $|x-y|^{\alpha}$,
written with the potential and with an explicit constant.

\begin{proof}
\emph{Step 1: a multiplier.} For $s\in\R$ the substitution $u=\pi t|s|$ gives
$\int_0^\infty\sin^4(\pi ts)\,t^{-2}\,dt=\pi|s|\int_0^\infty u^{-2}\sin^4u\,du=\pi^2|s|/4$.
Taking $s=\ip{v}{\xi}$ and using $\int_{\Sphere^{d-1}}|\ip{v}{\xi}|\dsigma(v)=\kappa_d|\xi|$,
\begin{equation}\label{eq:lower-Rd-multiplier}
  \int_{\Sphere^{d-1}}\int_0^\infty\sin^4\bigl(\pi t\,\ip{v}{\xi}\bigr)\,\frac{dt}{t^{2}}\dsigma(v)
  \;=\;\frac{\pi^{2}\kappa_d}{4}\,|\xi|,\qquad\xi\in\R^d .
\end{equation}

\emph{Step 2: a bilinear identity.} Let $g\in C_c^\infty(\R^d)$. The potential $F_\eta$ is
locally integrable (\Cref{lem:riesz-wellposed}) and bounded away from the support of~$\eta$,
hence a tempered distribution. The kernel $\gamma_d^{-1}|x|^{1-d}$ has Fourier transform
$(2\pi|\xi|)^{-1}$ in $\mathcal S'(\R^d)$ and $\eta$ has compact support, so the Fourier
transform of~$F_\eta$ is $\widehat\eta(\xi)/(2\pi|\xi|)$, a locally integrable function because
$d\ge2$. For
$h\in\R^d$ a change of variables gives
$\int\secdiff{h}g\,\secdiff{h}F_\eta\,dx=\langle F_\eta,\secdiff{h}\secdiff{h}g\rangle$, and
the inverse Fourier transform of $\secdiff{h}\secdiff{h}g$ is
$\bigl(2\cos(2\pi\ip{h}{\xi})-2\bigr)^2\check g(\xi)=16\sin^4(\pi\ip{h}{\xi})\,\check g(\xi)$.
Hence
\[
  \int_{\R^d}\secdiff{h}g\,\secdiff{h}F_\eta\,dx
  =\int_{\R^d}16\sin^4(\pi\ip{h}{\xi})\,\check g(\xi)\,\frac{\widehat\eta(\xi)}{2\pi|\xi|}\,d\xi .
\]
Put $h=tv$ and integrate against $t^{-2}\,dt\dsigma(v)$. The order of integration may be
exchanged: $\check g$ is a Schwartz function, $\widehat\eta$ is bounded, and by
\eqref{eq:lower-Rd-multiplier} the factor $16\sin^4(\pi t\ip{v}{\xi})$ integrates to
$4\pi^{2}\kappa_d|\xi|$, so the integral of the absolute value is
$2\pi\kappa_d\int|\check g|\,|\widehat\eta|\,d\xi<\infty$. The same identity gives
\begin{equation}\label{eq:lower-Rd-bilinear}
  \int_{\Sphere^{d-1}}\int_0^\infty\Bigl(\int_{\R^d}\secdiff{tv}g\,\secdiff{tv}F_\eta\,dx\Bigr)
  \frac{dt}{t^{2}}\dsigma(v)
  \;=\;2\pi\kappa_d\int\check g\,\widehat\eta\,d\xi
  \;=\;2\pi\kappa_d\int g\,d\eta .
\end{equation}

\emph{Step 3: smooth test functions.} Let $g\in C_c^\infty(\R^d)$ with
$|g(x)-g(y)|\le|x-y|^{\alpha}$. Then
$|\secdiff{h}g(x)|\le|g(x+h)-g(x)|+|g(x)-g(x-h)|\le2|h|^{\alpha}$, and by
\eqref{eq:lower-Rd-bilinear} and \eqref{eq:dRG-Rd}
\[
  2\pi\kappa_d\,\Bigl|\int g\,d\eta\Bigr|
  \le\int_{\Sphere^{d-1}}\int_0^\infty\|\secdiff{tv}g\|_{\Lp\infty}\,
     \|\secdiff{tv}F_\eta\|_{\Lp1(\R^d)}\,\frac{dt}{t^{2}}\dsigma(v)
  \le2\,\dRG(\mu,\nu).
\]

\emph{Step 4: general test functions.} Let $K$ be the closure of a set of diameter~$D$ containing
both supports and let $g$ satisfy $|g(x)-g(y)|\le|x-y|^{\alpha}$ on~$\R^d$. Since
$\eta(\R^d)=0$ we may subtract a constant and assume $g(x_0)=0$ for some $x_0\in K$, so that
$|g|\le D^{\alpha}$ on~$K$. The function
$\psi(x):=\bigl(2D^{\alpha}-\operatorname{dist}(x,K)^{\alpha}\bigr)_+$ has compact support and
satisfies the same H\"older condition, and so does
$\tilde g:=\max\bigl(-\psi,\min(g,\psi)\bigr)$, which has compact support and coincides
with~$g$ on~$K$. Its mollifications lie in $C_c^\infty(\R^d)$, satisfy the same condition and
converge uniformly to~$\tilde g$, so Step~3 gives
$|\int g\,d\eta|=|\int\tilde g\,d\eta|\le\dRG(\mu,\nu)/(\pi\kappa_d)$. This is the first
inequality of \eqref{eq:lower-Rd}.

\emph{Step 5: from $\zeta_\alpha$ to $\Wone$.} Let $f$ be $1$-Lipschitz. On~$K$,
$|f(x)-f(y)|\le|x-y|\le D^{1-\alpha}|x-y|^{\alpha}$, and
$g(x):=\inf_{y\in K}\bigl(f(y)+D^{1-\alpha}|x-y|^{\alpha}\bigr)$ coincides with~$f$ on~$K$ and
satisfies $|g(x)-g(y)|\le D^{1-\alpha}|x-y|^{\alpha}$ on~$\R^d$, because $|x-y|^{\alpha}$ is a
metric. Hence $\int f\,d\eta=\int g\,d\eta\le D^{1-\alpha}\zeta_\alpha(\mu,\nu)$, and the
supremum over~$f$ is $\Wone(\mu,\nu)$ by Kantorovich--Rubinstein duality.
\end{proof}

\begin{corollary}[{Equivalence with $\zeta_\alpha$ in $\R^d$}]\label{cor:equiv-Rd}
Let $d\ge2$, $\alpha\in(0,1)$, and let $\mu,\nu$ be probability measures on~$\R^d$
supported in a set of diameter~$D$. With $\kappa_d$ and $\zeta_\alpha$ as in
\Cref{prop:lower-Rd}, $b_{\alpha,d}$ as in \Cref{prop:holder-Rd}, and all the quantities
evaluated at~$(\mu,\nu)$,
\[
  \pi\kappa_d\,D^{\alpha-1}\,\Wone\;\le\;\pi\kappa_d\,\zeta_\alpha\;\le\;\dRG
  \;\le\;b_{\alpha,d}\,\zeta_\alpha\;\le\;b_{\alpha,d}\,\Wone^{\alpha}.
\]
In particular, on the probability measures supported in a fixed compact set, $\dRG$
metrizes weak convergence.
\end{corollary}

\begin{proof}
The first inequality, $\Wone\le D^{1-\alpha}\zeta_\alpha$, is Step~5 of the proof of
\Cref{prop:lower-Rd}, and the second is the first inequality of \eqref{eq:lower-Rd}. By
Kantorovich--Rubinstein duality
for the metric $|x-y|^{\alpha}$ \cite[\S4.3]{Rachev1991}, the middle term of
\Cref{prop:holder-Rd}(ii) is $\zeta_\alpha(\mu,\nu)$, which gives the last two. The outer
inequalities show that $\dRG$ and $\Wone$ have the same convergent sequences on the
probability measures supported in a fixed compact set, where $\Wone$ metrizes weak
convergence.
\end{proof}

The two inner inequalities are the counterpart in~$\R^d$ of \Cref{cor:primal-dual}.

\subsection{Strict separation: examples where $\dRG\gg\Wone$}
\label{sec:strict-separation}

The bound~\eqref{eq:sandwich-dimensionless} allows the ratio
$\mathcal{R}=\dRGinh/(\lambda\,\Wone)$ of \Cref{rem:calibration-lambda} to grow like
$\alpha^{-1}\Wone^{\alpha-1}$. The two families below realize that growth.

\begin{example}[Oscillatory perturbations]\label{ex:oscillatory}
Fix $\alpha\in(0,1)$.
Let $\mu$ be the uniform measure on $[0,1]$ and, for $n\in\N$, let
$\nu_n$ have density $1+a\sin(2\pi n x)$ on $[0,1]$, where
$0<a<1$ ensures $\nu_n$ is a probability measure.
Set $\eta_n=\mu-\nu_n$, so $\eta_n(x)=-a\sin(2\pi n x)$ on $[0,1]$.
Then:
\begin{enumerate}[\quad\rm(a)]
  \item The cumulative potential is
    $F_{\eta_n}(x)=\frac{a}{2\pi n}\bigl(\cos(2\pi nx)-1\bigr)\le0$
    on $[0,1]$, vanishing outside
    (the sign follows the orientation $\eta_n=\mu-\nu_n$ fixed above).
    Hence $\Wone(\mu,\nu_n)=\|F_{\eta_n}\|_{\Lp{1}}
    =\frac{a}{2\pi n}\int_0^1\bigl(1-\cos(2\pi n x)\bigr)\,dx
    = \frac{a}{2\pi n}$.
  \item For the second differences, on the interior of $[0,1]$,
    $\bigl|\secdiff{t}F_{\eta_n}(x)\bigr|=\frac{a}{2\pi n}\cdot
    4\sin^2(\pi nt)\cdot|\cos(2\pi nx)|$ exactly.
    Since $\int_0^1|\cos(2\pi nx)|\,dx=2/\pi$, the $\Lp{1}$ norm satisfies
    $\|\secdiff{t}F_{\eta_n}\|_{\Lp{1}}=
    \frac{4a}{\pi^2 n}\sin^2(\pi nt)+O(at/n)$: the stencil leaves $[0,1]$ only on
    a set of measure at most~$4t$, where
    $|\secdiff{t}F_{\eta_n}|\le 4\|F_{\eta_n}\|_{\Lp\infty}\le 4a/(\pi n)$.
    That error contributes $O(a/(\alpha n))$ to the scale integral over $(0,1]$,
    and the scales $t>1$, where the interior formula does not apply, contribute
    exactly $4\Wone(\mu,\nu_n)/(1-\alpha)=2a/(\pi(1-\alpha)n)$
    by \Cref{lem:plateau}. Both are $O(n^{-1})=o(n^{-\alpha})$, so substituting
    $u=\pi nt$ in the integral
    $\dRG(\mu,\nu_n)=\int_0^\infty t^{\alpha-2}
    \|\secdiff{t}F_{\eta_n}\|_{\Lp{1}}\,dt$ gives
    $\dRG(\mu,\nu_n)\sim C_\alpha\,a\,n^{-\alpha}$.
\end{enumerate}
Therefore the ratio
\[
  \frac{\dRG(\mu,\nu_n)}{\Wone(\mu,\nu_n)}
  \;\sim\; C'_\alpha\,n^{1-\alpha}
  \;\xrightarrow{n\to\infty}\;\infty,
\]
showing that $\dRG$ detects the oscillatory texture
that $\Wone$ averages out. The divergence rate $n^{1-\alpha}$
reflects the fact that smaller~$\alpha$ (higher Besov regularity) penalizes
oscillations more severely. \Cref{fig:oscillatory} shows this
scaling; the fitted slopes are pre-asymptotic
(\Cref{rem:preasymptotic}).
In the ratio of~\eqref{eq:sandwich-dimensionless}, $\mathcal{R}-1$ grows
like $n^{1-\alpha}$, the rate permitted by the upper bound.
\end{example}

\begin{example}[Shifted Diracs at varying separation]\label{ex:diracs}
Let $\eta_r=\delta_0-\delta_r$ for $r>0$. The cumulative potential is
$F_{\eta_r}=\mathbf{1}_{[0,r)}$.
Its second difference $\secdiff{t}F_{\eta_r}$ is supported in the two intervals of
length~$2t$ centred at the jumps $0$ and~$r$, and a case analysis gives
$\|\secdiff{t}F_{\eta_r}\|_{\Lp{1}}=4\min\{t,r\}$. Hence, for all $\alpha\in(0,1)$,
\[
  \dRG(\delta_0,\delta_r)
  = 4\biggl(\int_0^r t^{\alpha-1}\,dt + r\int_r^\infty t^{\alpha-2}\,dt\biggr)
  = \frac{4\,r^\alpha}{\alpha(1-\alpha)},
  \quad
  \Wone(\delta_0,\delta_r) = r.
\]
Hence $\dRG/\Wone=\frac{4}{\alpha(1-\alpha)}\,r^{\alpha-1}\to\infty$ as
$r\to 0$: for nearby point masses, $\dRG$ is much larger than~$\Wone$.
Conversely, for large separations the ratio vanishes, since
$r^{\alpha-1}\to 0$ as $r\to\infty$.
With $\lambda=4/(1-\alpha)$ and $r\le 1$, the ratio
is $\mathcal{R}=r^{\alpha-1}/\alpha$,
which asymptotically saturates the upper bound
$1+\alpha^{-1}r^{\alpha-1}$
of~\eqref{eq:sandwich-dimensionless} as $r\to 0$.
\end{example}

\par\vskip 0pt plus 8\baselineskip\penalty-500\vskip 0pt plus -8\baselineskip
\section{Discretization, slicing, and computation}%
\label{sec:sliced}

This section builds the bridge with computation. On the line, the scale integral is equivalent
to a weighted $\ell^1$-sum of Haar coefficients of the potential on a dyadic tree
(\Cref{thm:haar-equiv}, and \Cref{cor:haar-anchored} on a grid anchored to the data), with
constants governed by $\kappa_\alpha$. The upper bounds are self-contained; the lower
bounds rest on the cited equivalence~\eqref{eq:besov-diagonal}, and through them so does
everything built on the dyadic form. That form is negative definite, which gives positive
definite kernels (\Cref{sec:tree-kernel}). In $\R^d$, averaging the one-dimensional
scale integral over all affine lines gives back the ambient metric exactly
(\Cref{sec:radon-sliced}). For compactly supported measures the metric is equivalent to the
Littlewood--Paley seminorm of the potential, with constants depending only on $(d,\alpha)$.
The estimator obtained by sampling directions has
quantified truncation and Monte Carlo errors (\Cref{sec:algorithm}).

\subsection{Dyadic discretization\texorpdfstring{ on the line}{ on the line}}\label{sec:dyadic}

The one-dimensional Besov seminorm admits a discretization, up to constants depending on~$\alpha$, by
a dyadic Haar/Faber system. For each level $j\in\Z$ let
$t_j:=2^{-(j+1)}$ and let $\mathcal{D}_j$ denote the standard dyadic
partition of~$\R$ into intervals of length $2t_j=2^{-j}$. A parent
$J\in\mathcal{D}_j$ splits into children $J_L,J_R$ of length $t_j$
with $J_R=J_L+t_j$. We use the \emph{unnormalized} Haar function
\[
  \psi_J:=\ind_{J_L}-\ind_{J_R},
\]
which is the convention the scale weight $2^{(1-\alpha)j}$ is matched to
throughout, and write
\[
  \sigma_j(g):=\sum_{J\in\mathcal{D}_j}\bigl|\langle g,\psi_J\rangle\bigr|,
  \qquad
  \mathsf{I}(g):=\int_0^{\infty}
    \frac{\|\secdiff{t}g\|_{\Lp{1}(\R)}}{t^{2-\alpha}}\,dt ,
\]
so that $\mathsf{I}(\Feta)=\dRG(\mu,\nu)$ by~\eqref{eq:dRG-def}.

\begin{lemma}[First-difference bound]\label{lem:firstdiff}%
For every $g\in\Lp{1}(\R)$ and $j\in\Z$,
\[
  \sigma_j(g)\;\le\;\|\fd{t_j}g\|_{\Lp{1}(\R)},
  \qquad (\fd{\tau} g)(x):=g(x+\tau)-g(x).
\]
\end{lemma}

\begin{proof}
Since $J_R=J_L+t_j$,
$\langle g,\psi_J\rangle=\int_{J_L}g-\int_{J_R}g
=-\int_{J_L}\fd{t_j}g$, so
$|\langle g,\psi_J\rangle|\le\int_{J_L}|\fd{t_j}g|$; the left
children $J_L$ are pairwise disjoint as $J$ ranges over
$\mathcal{D}_j$, and summing gives the claim.
\end{proof}

\begin{theorem}[Continuous--dyadic equivalence]\label{thm:haar-equiv}%
Let $\alpha\in(0,1)$ and $g\in\Lp{1}(\R)$. Then, as inequalities in $[0,\infty]$,
\begin{equation}\label{eq:haar-equiv}
  c_\alpha\sum_{j\in\Z}2^{(1-\alpha)j}\,\sigma_j(g)
  \;\le\;\mathsf{I}(g)\;\le\;
  C_\alpha\sum_{j\in\Z}2^{(1-\alpha)j}\,\sigma_j(g),
\end{equation}
where the sums run over all levels $j\in\Z$ of the standard grid,
$C_\alpha=8\kappa_\alpha$, and $c_\alpha^{-1}\le C\kappa_\alpha$ with $C$ an absolute multiple
of the constant of~\eqref{eq:besov-diagonal} at $s=1-\alpha$, $p=1$.
\end{theorem}

\noindent The constants are not absolute: both bounds degenerate as $\alpha\to0^+$ and
$\alpha\to1^-$, and the constant of~\eqref{eq:besov-diagonal} is not exhibited.

\begin{proof}
\emph{Upper bound.} We record the self-contained \emph{martingale
synthesis} estimate, which also drives the anchored form below. Write, for the
conditional expectation on the level-$j$ grid and its increment,
\[
  E_jg:=\sum_{J\in\mathcal{D}_j}\Bigl(|J|^{-1}\!\int_J g\Bigr)\ind_J,
  \qquad
  D_jg:=E_{j+1}g-E_jg
       =\sum_{J\in\mathcal{D}_j}|J|^{-1}\langle g,\psi_J\rangle\,\psi_J .
\]
The disjoint supports give $\|D_jg\|_{\Lp{1}}=\sigma_j(g)$ and
$\TV(D_jg)\le4\cdot2^{j}\sigma_j(g)$, whence
$\|\secdiff{t}D_jg\|_{\Lp{1}}\le8\min(1,t2^{j})\,\sigma_j(g)$.
The telescoping is performed at the level of second differences, since
$g=\sum_{j\in\Z}D_jg$ need not converge in $\Lp{1}$: with $E_{-N}g$ the
conditional expectation on the level-$(-N)$ grid,
$\|E_{-N}g\|_{\Lp{1}}\to\bigl|\int_\R g\bigr|$, which for $g=\Feta$ equals
$\bigl|\int_\R x\,d\eta(x)\bigr|$, the difference of the means of $\mu$ and $\nu$,
and is generically nonzero. Instead, for each $N\in\N$, the exact decomposition
\begin{equation}\label{eq:telescope-secdiff}
  \secdiff{t}g
  =\secdiff{t}\bigl(g-E_{N+1}g\bigr)
  +\secdiff{t}E_{-N}g
  +\sum_{-N\le j\le N}\secdiff{t}D_jg
\end{equation}
holds pointwise, because $\sum_{-N\le j\le N}D_jg=E_{N+1}g-E_{-N}g$.
Fix $t>0$ and let $N\to\infty$.
The first term tends to $0$ in $\Lp{1}$: $\|\secdiff{t}h\|_{\Lp{1}}\le4\|h\|_{\Lp{1}}$
and $E_{N+1}g\to g$ in $\Lp{1}$ by martingale convergence.
For the second, $E_{-N}g$ is the step function equal to
$2^{-N}\int_Jg$ on each $J\in\mathcal{D}_{-N}$ (intervals of length~$2^{N}$), so
$\TV(E_{-N}g)\le2\sum_{J\in\mathcal{D}_{-N}}2^{-N}\bigl|\int_Jg\bigr|
\le2^{1-N}\|g\|_{\Lp{1}}$, whence
$\|\secdiff{t}E_{-N}g\|_{\Lp{1}}\le2t\,\TV(E_{-N}g)\le2^{2-N}t\,\|g\|_{\Lp{1}}\to0$.
Therefore, for every $t>0$,
\[
  \|\secdiff{t}g\|_{\Lp{1}}
  \;\le\;\sum_{j\in\Z}\|\secdiff{t}D_jg\|_{\Lp{1}}
  \;\le\;8\sum_{j\in\Z}\min(1,t2^{j})\,\sigma_j(g).
\]
Integrating against $t^{\alpha-2}\,dt$ and using
$\int_0^\infty t^{\alpha-2}\min(1,t2^{j})\,dt
=2^{(1-\alpha)j}\bigl(\alpha^{-1}+(1-\alpha)^{-1}\bigr)$ yields
$\mathsf{I}(g)\le8\bigl(\alpha^{-1}+(1-\alpha)^{-1}\bigr)
\sum_{j}2^{(1-\alpha)j}\sigma_j(g)$.

\emph{Lower bound.} Combining \Cref{lem:firstdiff}
with the exact identity $\fd{t}g=\tfrac12\fd{2t}g-\tfrac12\sd{t}g$, iterated, yields
\[
  \sum_{j\in\Z} 2^{(1-\alpha)j}\sigma_j(g)
  \;\le\; \frac{1}{2(1-2^{-\alpha})}\,S,
  \qquad
  S:=\sum_{i\in\Z}2^{(1-\alpha)i}\,\|\sd{t_i}g\|_{\Lp1};
\]
the computation is \eqref{eq:S-lower} of \Cref{prop:S-equiv}. It remains to pass from the dyadic
scale sum $S$ to the continuous integral $\mathsf I(g)$. Since
$\|\sd{t_i}g\|_{\Lp1}=\|\secdiff{t_i}g\|_{\Lp1}\le\omega_2(g,t_i)_1$
(\Cref{rem:fwd-centred}), the modulus $\omega_2$ is nondecreasing in~$t$,
$\int_{t_i}^{t_{i-1}}t^{\alpha-2}\,dt
=t_i^{\alpha-1}(1-2^{\alpha-1})/(1-\alpha)\ge\tfrac12\,2^{(1-\alpha)i}$, and the
intervals $[t_i,t_{i-1}]$, $i\in\Z$, tile $(0,\infty)$,
\[
  S\;\le\;2\sum_{i\in\Z}\int_{t_i}^{t_{i-1}}t^{\alpha-2}\,\omega_2(g,t_i)_1\,dt
  \;\le\;2\int_0^\infty t^{\alpha-2}\,\omega_2(g,t)_1\,dt
  \;\asymp\;\mathsf I(g),
\]
the last step being the cited equivalence~\eqref{eq:besov-diagonal} with
$s=1-\alpha$ and $p=1$ (its left-hand side is the
definition~\eqref{eq:besov-seminorm}). That step cannot be replaced by a pointwise comparison of
$\|\secdiff{t}g\|_{\Lp1}$ across a dyadic block, since $t\mapsto\|\secdiff{t}g\|_{\Lp1}$
is not monotone: on the family of \Cref{ex:oscillatory} it is proportional to
$\sin^2(\pi nt)$.
\end{proof}

The equivalence
$\|g\|_{\Besov{1-\alpha}{1}{1}}\asymp\sum_{j\in\Z}2^{(1-\alpha)j}\sigma_j(g)$ contained in
\Cref{thm:haar-equiv} is known. The Haar system is an unconditional basis of the Besov
space in the window $1/p-1<s<\min(1/p,1)$, which contains $p=q=1$, $s=1-\alpha$ for every
$\alpha\in(0,1)$: see \cite[Thm.~2.9, p.~80]{Triebel2010},
\cite[Thm.~9.1(i)]{Malecka2015} and \cite{GarrigosSeegerUllrich2019} on the inhomogeneous
scale, and \cite[Thm.~5, p.~503]{Bourdaud1995} on the homogeneous one, where the window
$0<s<1$ is sharp. The degeneration of our constants as $\alpha\to0^+$ and $\alpha\to1^-$
is the approach to the two ends of that window.

A layer-by-layer comparison, and the truncation to $j\ge0$, are both
invalid. For $g=\ind_{[0,1)}$ (i.e.\ $\eta=\delta_0-\delta_1$) every
coefficient $\langle g,\psi_J\rangle$ with $J\in\mathcal{D}_j$,
$j\ge0$, vanishes --- the jumps at $0,1$ are grid points at every
level $j\ge0$, so $g$ is constant on each such~$J$ --- yet
$\mathsf{I}(g)\ge\int_0^{1/3}4t^{\alpha-1}\,dt>0$. The jump
information has migrated to the \emph{coarse} level $j=-1$, where $1$
is the midpoint of $[0,2)$ and $\langle g,\psi_{[0,2)}\rangle=1$. The
Haar--Besov equivalence is intrinsically inter-scale; truncating
coarse levels breaks the upper bound, and the root term of
\Cref{cor:haar-anchored} supplies what the truncated sum cannot see.

\begin{corollary}[Anchored, truncated form \textup{[T]}]\label{cor:haar-anchored}%
Let $\alpha\in(0,1)$ and $g\in\Lp{1}(\R)$ with $\operatorname{supp}g\subset K$, where $K$
is a standard dyadic interval of level $j_K$ ($|K|=2^{-j_K}$). Put
\[
  I_K(g):=\int_0^{2|K|}\frac{\|\secdiff{t}g\|_{\Lp{1}}}{t^{2-\alpha}}\,dt,
  \qquad
  R(g):=|K|^{\alpha-1}\Bigl|\int_K g\Bigr| .
\]
Then
\begin{equation}\label{eq:haar-anchored}
  I_K(g)
  \;\asymp_\alpha\;
  \sum_{j\ge j_K}2^{(1-\alpha)j}\,\sigma_j(g)
  \;+\;R(g),
\end{equation}
with constants depending only on~$\alpha$: the upper bound holds with the constant $8\kappa_\alpha$, and the lower bound with $C\kappa_\alpha^{2}$, with $C$
determined by the
constant of~\eqref{eq:besov-diagonal}.
\end{corollary}

\noindent A dyadic interval~$K$ containing the support is reached by translating the
grid to the data. The root-level
term is necessary (for $g=\ind_K$ all $\sigma_j$, $j\ge j_K$, vanish
while the integral is positive); for $g=\Feta$ one has
$\int_K g=-\int x\,d\eta$, the difference of means.
The upper bound and the $R(g)$~half of the lower bound are proved below without appeal
to~\eqref{eq:besov-diagonal}; the remaining half uses it, as does the lower bound of
\Cref{thm:haar-equiv}. The proof is in \Cref{app:anchored-proof}.

The finite truncation to levels $j\le J_\tau$
(scale threshold $\tau:=2^{-(J_\tau+1)}$) is controlled
deterministically by the residual bound
\begin{equation}\label{eq:trunc-residual}
  0\;\le\;
  \int_0^{\tau}\frac{\|\secdiff{t}g\|_{\Lp{1}}}{t^{2-\alpha}}\,dt
  \;\le\; \frac{2}{\alpha}\,\tau^\alpha\,\TV(g),
\end{equation}
since $\|\secdiff{t}g\|_{\Lp{1}}\le2t\,\TV(g)$.

The dyadic sum~\eqref{eq:haar-equiv} is structurally related to the
tree-Wasserstein distance $W_1^{\mathrm{tree}}$
\cite{EvansMatsen2012}, which
weights level~$j$ by $|J|=2^{-j}$.
However, the two are not the same construction with different weights:
$W_1^{\mathrm{tree}}$ aggregates subtree masses~$\eta(J)$, whereas the
coefficients here are the tent moments $\int\Psi_J\,d\eta$
of~\eqref{eq:tent-coeff} below, that is, Haar coefficients
of the potential~$\Feta$ rather than of~$\eta$.%

\subsection{Tree-discretized metric and positive definite kernels}
\label{sec:tree-kernel}

The dyadic representation has a purely algebraic consequence
that is useful for kernel-based applications:
the tree-discretized metric is \emph{negative definite}, which
implies that $\exp(-t\,\dRGtree{})$ is a positive definite kernel for every $t>0$.
This property does not follow from that of the continuous metric
(\Cref{prop:L1-embedding}) and the equivalence of \Cref{thm:haar-equiv}; it is proved
separately.

The discretization must use the correct coefficients. Integrating by
parts, the \emph{tent function} (Faber--Schauder primitive)
$\Psi_J(x):=\int_{-\infty}^x\psi_J$ (supported on~$J$, of
height~$t_j$) satisfies
\begin{equation}\label{eq:tent-coeff}
  \langle\Feta,\psi_J\rangle=-\int_\R\Psi_J\,d\eta .
\end{equation}
Thus the coefficients of the discretization are the \emph{tent
moments} $\int\Psi_J\,d\eta$ of~$\eta$, \emph{not} the sibling
imbalances $\delta_J(\eta)=\eta(J_L)-\eta(J_R)=\int\psi_J\,d\eta$:
the $\delta_J$ are the Haar coefficients of $\eta$ \emph{at the
measure level}, i.e.\ smoothness $s=-\alpha<0$ with $p=1$, outside
the Haar window recalled after \Cref{thm:haar-equiv}, so no weighting of the
$\delta_J$ can be equivalent to~$\dRG$ on any grid (cf.\
the example $g=\ind_{[0,1)}$ of \S\ref{sec:dyadic}). The tent moments differ from the
imbalances by the integration~\eqref{eq:tent-coeff}, reflecting the
index shift $\alpha\leftrightarrow1-\alpha$ between the density and
the cumulative-potential levels.

Accordingly, on a standard dyadic interval $K$ anchored to the data
($\operatorname{supp}\mu\cup\operatorname{supp}\nu\subset K$, level
$j_K$) and a truncation level $J_\tau$, for $\eta = \mu - \nu$, define the
\emph{tree-discretized metric}
\begin{equation}\label{eq:dRG-tree}
  \dRGtree{}(\mu,\nu)
  \;:=\;
  |K|^{\alpha-1}
     \Bigl|{\textstyle\int} x\,d\eta\Bigr|
  \;+\;
  \sum_{j=j_K}^{J_\tau} 2^{(1-\alpha)j}
    \sum_{J\in\mathcal{D}_j(K)}
      \Bigl|\int\Psi_J\,d\eta\Bigr|.
\end{equation}
Here $\mathcal{D}_j(K)$ denotes the intervals of $\mathcal{D}_j$ contained in~$K$.
The notation suppresses two parameters the object depends on: the anchor
interval~$K$ and the truncation level~$J_\tau$; both must be fixed once and
shared across all pairs compared (\Cref{rem:kernels}).
By \Cref{cor:haar-anchored} and the fine-truncation
bound~\eqref{eq:trunc-residual},
$\dRGtree{}\asymp_\alpha\dRG$ with truncation error
$O(\tau^\alpha\|\eta\|_{\TV}/\alpha)$; the root-level term
$|K|^{\alpha-1}|\int x\,d\eta|$ is the difference of means.
For discrete measures with $m$ atoms in total, \Cref{app:algorithms} gives an algorithm
that evaluates~\eqref{eq:dRG-tree} in $O(m\log m+mL)$ operations, $L$ being the number of
levels (\Cref{prop:mode1}).

\begin{proposition}[Negative definiteness]
\label{prop:neg-def}
The tree metric $\dRGtree{}$ is a negative
definite kernel on the space of probability measures supported
in~$K$.
That is, for any $N\ge 1$, measures $\mu_1,\ldots,\mu_N$, and
reals $c_1,\ldots,c_N$ with $\sum_i c_i=0$,
\begin{equation}\label{eq:neg-def}
  \sum_{i,j=1}^N c_i\,c_j\,
    \dRGtree{}(\mu_i,\mu_j)
  \;\le\; 0.
\end{equation}
\end{proposition}

\begin{proof}
Each coefficient map $\mu\mapsto\int\Psi_J\,d\mu$ and the first-moment
map $\mu\mapsto\int x\,d\mu$ are real-valued \emph{linear}
functionals~$L$, so every summand has the form
$(\mu,\nu)\mapsto|L(\mu)-L(\nu)|$. The absolute value $|a-b|$ is a
negative definite kernel on~$\R$ (the $L^1$ distance; see, e.g.,
\cite{BergChristensenRessel1984}, Ch.~3), hence so is each
$|L(\mu)-L(\nu)|$; positive-weighted sums of negative definite
kernels are negative definite, so~\eqref{eq:dRG-tree} is negative
definite.
\end{proof}

The negative definiteness requires a \emph{single grid shared across all pairs} entering the Gram matrix (anchored once at dataset level); per-pair anchoring yields only a quasi-metric and is not a fixed function on $\mathcal P(K)^2$. See \Cref{rem:kernels} for the precise statement.

\begin{corollary}[Positive definite kernel]
\label{cor:pd-kernel}
For every $t>0$ the function
\begin{equation}\label{eq:pd-kernel}
  k_t(\mu,\nu)
  \;:=\;
  \exp\!\bigl(-t\cdot \dRGtree{}(\mu,\nu)\bigr)
\end{equation}
is a positive definite kernel on the space of probability measures
supported in~$K$.%

\end{corollary}

\noindent This is Schoenberg's theorem \cite{Schoenberg1938} applied to \Cref{prop:neg-def}.

\begin{corollary}[Hilbert embedding of the square root]\label{cor:hilbert-embedding}
There exist
a Hilbert space~$H$ and a map $\Phi:\mathcal P(K)\to H$ with
\[
  \bigl\|\Phi(\mu)-\Phi(\nu)\bigr\|_H^{2}=\dRGtree{}(\mu,\nu)
  \qquad\text{for all }\mu,\nu\in\mathcal P(K).
\]
\end{corollary}

\noindent This follows from \cite[Ch.~3, Prop.~3.2]{BergChristensenRessel1984}, since
$\dRGtree{}$ is negative definite and vanishes on the diagonal. It is the \emph{square root}
that embeds isometrically; $\dRGtree{}$ itself need not.

\subsection{\texorpdfstring{Radon slicing}{Radon slicing}}\label{sec:radon-sliced}

In~$\R^d$ the metric is the average, over all affine lines, of the one-dimensional
scale integral of the potential. This subsection records that identity and the equivalence
of $\dRG$ with the Littlewood--Paley seminorm of the potential.

\ptitle{Notation and setup.}
Let $d\ge 2$. For $v\in\Sphere^{d-1}$, denote by
$v^\perp:=\{y\in\R^d:\ip{y}{v}=0\}$ the orthogonal complement.
Each $x\in\R^d$ decomposes uniquely as $x=zv+y$ with $z\in\R$, $y\in v^\perp$.

\begin{definition}[Affine slice]\label{def:affine-slice}
For $F:\R^d\to\R$, $v\in\Sphere^{d-1}$, and $y\in v^\perp$, define
$F_{v,y}(z):=F(zv+y)$, $z\in\R$.
\end{definition}

\begin{lemma}[Slice--Fubini identity]\label{lem:slice-fubini}
Let $F:\R^d\to\R$ be measurable, $v\in\Sphere^{d-1}$, and $t>0$. Then, as an
identity in $[0,\infty]$,
\begin{equation}\label{eq:slice-fubini}
  \int_{\R^d}\bigl|\secdiff{tv}F(x)\bigr|\,dx
  = \int_{v^\perp}\int_{\R}
    \bigl|\secdiff{t}F_{v,y}(z)\bigr|\,dz\,dy.
\end{equation}
\end{lemma}

\begin{proof}
The change of variables $x=zv+y$ with $z\in\R$, $y\in v^\perp$ has
unit Jacobian. Since
$\secdiff{tv}F(zv+y)
  =F((z+t)v+y)-2F(zv+y)+F((z-t)v+y)
  =\secdiff{t}F_{v,y}(z)$,
the identity follows from Tonelli's theorem, the integrand being
nonnegative and measurable; no integrability of~$F$ is needed, which
matters because the ambient potential $I_1\eta$ need not lie in
$\Lp1(\R^d)$ (\Cref{rem:riesz-regularity}).
\end{proof}

\begin{proposition}[{Radon slicing}]\label{prop:radon-slicing}
Let $d\ge2$, $\alpha\in(0,1)$, let $\mu,\nu$ be probability measures on~$\R^d$, and let
$F_{v,y}$ be the slices of the potential $F_\eta$ of $\eta=\mu-\nu$ (\Cref{def:dRG-Rd}). For
$v\in\Sphere^{d-1}$ put
\begin{equation}\label{eq:MC-reduction}
  \Sv{v}\;:=\;\int_{v^\perp}\mathsf I(F_{v,y})\,dy
  \;=\;\int_0^\infty t^{\alpha-2}\,\|\secdiff{tv}F_\eta\|_{\Lp{1}(\R^d)}\,dt ,
\end{equation}
where $\mathsf I$ is the scale integral of \Cref{sec:dyadic}, the one that defines $\dRG$
on the line. Then
\begin{equation}\label{eq:sliced-identity}
  \dRG(\mu,\nu)\;=\;\int_{\Sphere^{d-1}}\Sv{v}\dsigma(v)
  \;=\;\int_{\Sphere^{d-1}}\int_{v^\perp}\mathsf I(F_{v,y})\,dy\dsigma(v) ,
\end{equation}
all terms being in $[0,\infty]$.
\end{proposition}

\begin{proof}
The second equality in \eqref{eq:MC-reduction} is Tonelli's theorem and
\Cref{lem:slice-fubini}, all integrands being nonnegative. Integrating in~$v$
against~$\sigma$ gives \eqref{eq:sliced-identity}, by \eqref{eq:dRG-Rd}.
\end{proof}

The integral over $v^\perp$ (with Lebesgue measure) combined with the
sphere average corresponds to averaging over \emph{all affine lines}
in~$\R^d$---the Radon mode of slicing. This differs from the standard
sliced Wasserstein construction, which averages only over lines through
the origin (projections). 
The projection mode, which averages the one-dimensional $\dRG$ between
projected measures, costs $O(n_v\cdot m\log m)$ but computes a different quantity; all
results of this section are for the Radon mode.

The slices of the ambient potential are not compactly supported; the next lemma records
how fast they decay and what truncating them costs.

\begin{lemma}[Tail of the ambient potential and of its slices]\label{lem:riesz-tail}
Let $d\ge2$, let $\eta$ have zero total mass and $\operatorname{supp}\eta\subset B(0,R)$,
and let $F_\eta=I_1\eta$. Then:
\begin{enumerate}[\quad\rm(a)]
  \item for $|x|\ge2R$,
    $\;|F_\eta(x)|\le C_d\,R\,\|\eta\|_{\TV}\,|x|^{-d}$;
  \item for a.e.\ $(v,y)\in\Sphere^{d-1}\times v^\perp$ the slice $F_{v,y}$ lies
    in $\Lp1(\R)$;
  \item for $\rho\ge2R$ let $h_\rho:=F_\eta\,\ind_{\{|x|\ge\rho\}}$ be the part of the
    potential outside $B(0,\rho)$; then, for every $v\in\Sphere^{d-1}$,
    \[
      \int_0^\infty t^{\alpha-2}\,\|\secdiff{tv}h_\rho\|_{\Lp1(\R^d)}\,dt
      \;\le\;C_d\,\bigl(\alpha^{-1}+(1-\alpha)^{-2}\bigr)\,
      \|\eta\|_{\TV}\,R^{\alpha}\,(\rho/R)^{-(1-\alpha)} .
    \]
    If moreover $\int x\,d\eta(x)=0$, the bound holds with $(\rho/R)^{-(2-\alpha)}$ in place
    of $(\rho/R)^{-(1-\alpha)}$ and $\alpha^{-1}+(1-\alpha)^{-1}$ in place of
    $\alpha^{-1}+(1-\alpha)^{-2}$.
\end{enumerate}
\end{lemma}

\begin{proof}
(a) Zero mass lets us subtract a constant: $F_\eta(x)=\gamma_d^{-1}\int(|x-w|^{1-d}-|x|^{1-d})\,d\eta(w)$.
For $|x|\ge2R$ and $|w|\le R$ the segment from $x$ to $x-w$ stays outside $B(0,|x|/2)$,
so the mean value theorem and $|\nabla|z|^{1-d}|=(d-1)|z|^{-d}$ give
$\bigl||x-w|^{1-d}-|x|^{1-d}\bigr|\le(d-1)(|x|/2)^{-d}R$; integrate against $|\eta|$.

(b) Split at $|x|=2R$. Outside, (a) gives $|F_{v,y}(z)|\lesssim R\|\eta\|_{\TV}|z|^{-d}$,
integrable in~$z$ at infinity because $d\ge2$. Inside, $F_\eta\in\Lp1_{\mathrm{loc}}$
(the kernel $|x|^{1-d}$ is locally integrable), so by Tonelli
$\int\!\!\int_{|zv+y|\le2R}|F_{v,y}(z)|\,dz\,dy<\infty$ and the inner integral is
finite for a.e.~$y$.

(c) See \Cref{app:MC-proof}.
\end{proof}

\begin{proposition}[Directional characterization
  {\cite[\S5.2.3, Thm.~2, (7)]{Triebel1983}}]\label{prop:directional}
Let $s\in(0,2)$ and $p\in[1,\infty)$. There exist constants
$0<c\le C<\infty$, depending only on $(d,s,p)$, such that for all
$g\in\Besov{s}{p}{p}(\R^d)$,
\begin{equation}\label{eq:directional}
  c\,|g|_{\Besov{s}{p}{p}(\R^d)}^p
  \;\le\;
  \inf_{P}\int_{\Sphere^{d-1}}\int_0^\infty
    \frac{\|\secdiff{tv}(g{}+P)\|_{\Lp{p}(\R^d)}^p}{t^{1+sp}}\,dt\dsigma(v)
  \;\le\;
  C\,|g|_{\Besov{s}{p}{p}(\R^d)}^p,
\end{equation}
where $|g|_{\Besov{s}{p}{p}(\R^d)}$ is the Littlewood--Paley seminorm and the infimum is
over polynomials~$P$.
\end{proposition}

Equation~\eqref{eq:directional} is the cited norm~(7) written in polar coordinates:
with $h=tv$, $\mathrm{d}h=|\Sphere^{d-1}|\,t^{d-1}\,\mathrm{d}t\,\mathrm{d}\sigma(v)$ and $q=p$,
$M=2$, the integral
$\int_{\R^d}|h|^{-sp}\|\secdiff{h}g\|_{\Lp{p}}^p\,\mathrm{d}h/|h|^d$ becomes
$|\Sphere^{d-1}|$ times the double integral in~\eqref{eq:directional}, and the factor goes
into the constants. The cited norm is read modulo polynomials
\cite[\S5.2.3, Rem.~1, (4), and Rem.~2]{Triebel1983}; this is the infimum
in~\eqref{eq:directional}.

\begin{theorem}[{Besov equivalence in $\R^d$}]\label{thm:sliced-equivalence}
Let $d\ge 2$, $\alpha\in(0,1)$, let $\mu,\nu$ be compactly supported probability
measures on~$\R^d$, $\eta=\mu-\nu$, and $F=F_\eta$ as in~\Cref{def:dRG-Rd}. There exist
constants $0<c\le C<\infty$, depending only on $(d,\alpha)$, such that
\begin{equation}\label{eq:sliced-equivalence}
  c\,|F|_{\Besov{1-\alpha}{1}{1}(\R^d)}
  \;\le\;
  \dRG(\mu,\nu)
  \;\le\;
  C\,|F|_{\Besov{1-\alpha}{1}{1}(\R^d)},
\end{equation}
where $|\cdot|_{\Besov{1-\alpha}{1}{1}(\R^d)}$ is the Littlewood--Paley seminorm of
\Cref{rem:riesz-regularity}.
\end{theorem}

\begin{proof}
For $p=1$ and $s=1-\alpha$ the middle term of \eqref{eq:directional} is
$\inf_P\mathsf D(g+P)$, with $\mathsf D$ as in \S\ref{sec:extension-Rd}, and
$\dRG(\mu,\nu)=\mathsf D(F)$. Both $|F|_{\Besov{1-\alpha}{1}{1}(\R^d)}$ and $\mathsf D(F)$ are
finite: the first by \eqref{eq:riesz-seminorm-bound}, which uses the zero mass of~$\eta$ and
the compact support, the second by \Cref{lem:Sv-bound}. \Cref{prop:directional}
then gives
\[
  c\,|F|_{\Besov{1-\alpha}{1}{1}(\R^d)}
  \;\le\;\inf_{P}\mathsf D(F+P)\;\le\;
  C\,|F|_{\Besov{1-\alpha}{1}{1}(\R^d)},
\]
the infimum being over polynomials. That infimum equals $\mathsf D(F)$: if $P$ is a
polynomial with $\mathsf D(F+P)<\infty$, then
$\mathsf D(P)\le\mathsf D(F+P)+\mathsf D(F)<\infty$, so the polynomial $\secdiff{tv}P$ is
integrable for a.e.\ $(t,v)$, hence zero; thus $P$ is affine and
$\mathsf D(F+P)=\mathsf D(F)$.
\end{proof}

The constants of \Cref{thm:sliced-equivalence} depend on $d$ and $\alpha$,
through~\eqref{eq:directional}, but on neither the measures nor the radius of their
support; how they grow with~$d$ is open. The bound of
\Cref{lem:Sv-bound} does depend on the support, as
$B_{\alpha,d}R^{\alpha}$, and no bound free of~$R$ is possible, the functional being
homogeneous of degree~$\alpha$ (\Cref{rem:scaling-Rd}).

\begin{corollary}[{Negative definiteness in $\R^d$}]\label{cor:negdef-Rd}
Let $d\ge2$ and $\alpha\in(0,1)$. Then $\dRG$ is a negative definite kernel on
$\Prob1(\R^d)$: for $\mu_1,\dots,\mu_N\in\Prob1(\R^d)$ and reals $c_1,\dots,c_N$ with
$\sum_ic_i=0$,
\[
  \sum_{i,j=1}^{N}c_i\,c_j\,\dRG(\mu_i,\mu_j)\;\le\;0 .
\]
\end{corollary}

\begin{proof}
For a probability measure $\mu$ and $(x,t,v)$ put
$\Lambda_{x,t,v}(\mu):=\secdiff{tv}(I_1\mu)(x)$. By \Cref{lem:riesz-wellposed} the potential
$I_1\mu$ is finite almost everywhere, so for a.e.\ $(x,t,v)$ the numbers
$\Lambda_{x,t,v}(\mu_i)$, $i=1,\dots,N$, are all finite, and
$\secdiff{tv}F_{\mu_i-\mu_j}(x)=\Lambda_{x,t,v}(\mu_i)-\Lambda_{x,t,v}(\mu_j)$. The kernel
$(a,b)\mapsto|a-b|$ on~$\R$ is negative definite, as in the proof of \Cref{prop:neg-def},
so $\sum_{i,j}c_ic_j\,|\Lambda_{x,t,v}(\mu_i)-\Lambda_{x,t,v}(\mu_j)|\le0$ for a.e.\ $(x,t,v)$.
Integrating against $t^{\alpha-2}\,dx\,dt\dsigma(v)$, which is legitimate because each
$\dRG(\mu_i,\mu_j)$ is finite (\Cref{prop:holder-Rd}), gives the claim by
\eqref{eq:dRG-Rd}.
\end{proof}

As in \Cref{cor:pd-kernel} and \Cref{cor:hilbert-embedding}, it follows that
$\exp(-t\,\dRG)$ is a positive definite kernel on $\Prob1(\R^d)$ for every $t>0$ and that
$\sqrt{\dRG}$ embeds isometrically into a Hilbert space; no grid is involved. The dyadic
discretization of \Cref{sec:dyadic} applies line by line: for compactly supported $\mu,\nu$
the slice $F_{v,y}$ lies in $\Lp1(\R)$ for a.e.\ $(v,y)$ (\Cref{lem:riesz-tail}(b)), and
integrating the bounds of \Cref{thm:haar-equiv} over all lines gives, by
\eqref{eq:sliced-identity},
$c_\alpha\,\mathsf T(\mu,\nu)\le\dRG(\mu,\nu)\le C_\alpha\,\mathsf T(\mu,\nu)$, where
$\mathsf T(\mu,\nu):=\int_{\Sphere^{d-1}}\int_{v^\perp}\sum_{j\in\Z}2^{(1-\alpha)j}
\sigma_j(F_{v,y})\,dy\dsigma(v)$, with the standard grid on each line. The constants are
those of \Cref{thm:haar-equiv} and do not depend on~$d$, and $\mathsf T$ is negative
definite, as an integral of terms $|L(\mu)-L(\nu)|$ with $L$ linear.

\subsection{Algorithm and concentration}\label{sec:algorithm}

All results are at the population level (fixed measures $\mu,\nu$); the only randomness
is the choice of directions.

\ptitle{Algorithm (Radon-sliced Besov).}
Given probability measures $\mu,\nu$ on~$\R^d$, supported in
$B(0,R)$, and a radius $\rho\ge2R$:
\begin{enumerate}[\quad\rm 1.]
  \item Sample $n_v$ directions $v_1,\ldots,v_{n_v}$ uniformly on
    $\Sphere^{d-1}$.
  \item For each~$v_k$, approximate the inner integral
    \[
      \Sv{v_k} \;:=\;
      \int_{v_k^\perp}\!
        \mathsf I(F_{v_k,y})
      \,dy
    \]
    by numerical quadrature over offsets
    $y\in v_k^\perp\cap B(0,\rho)$. For each offset~$y$,
    evaluate $F_{v_k,y}(z)=F_\eta(zv_k+y)$ on a
    one-dimensional grid over the chord $|z|<(\rho^{2}-|y|^{2})^{1/2}$, set the slice to
    zero outside the chord, and compute the scale integral~$\mathsf I$ of this truncated
    slice: by quadrature in~$t$, or, up to the constants of \Cref{cor:haar-anchored}, by the
    dyadic representation~\eqref{eq:haar-anchored} on a grid anchored to the
    chord.
  \item Return
    $\widehat S_{n_v} = \frac{1}{n_v}\sum_{k=1}^{n_v} \Sv{v_k}$.
\end{enumerate}

\ptitle{What is discarded.}
Cutting every line to the ball amounts to replacing the potential by
$F_\rho:=F_\eta\,\ind_{\{|x|<\rho\}}$. By the argument of \Cref{prop:radon-slicing},
applied to~$F_\rho$, what step~2 computes for the direction~$v$ is
\begin{equation}\label{eq:Sv-truncated}
  \int_{v^\perp\cap B(0,\rho)}\mathsf I\bigl((F_\rho)_{v,y}\bigr)\,dy
  \;=\;\int_0^\infty t^{\alpha-2}\,\|\secdiff{tv}F_\rho\|_{\Lp1(\R^d)}\,dt .
\end{equation}
The right-hand side is a seminorm in the potential, so it differs from $\Sv{v}$
by at most its value at $h_\rho=F_\eta-F_\rho$, which \Cref{lem:riesz-tail}(c) bounds
uniformly in~$v$. The concentration bound of \Cref{prop:MC-concentration} below then
holds for the truncated estimator, with the range enlarged by that quantity and around a
mean that differs from $\dRG(\mu,\nu)$ by at most it. The bound decays like
$(\rho/R)^{-(1-\alpha)}$, and like $(\rho/R)^{-(2-\alpha)}$ when the two means coincide.

If the scale integral starts at a smallest scale $t_{\min}$, the discarded range
contributes $\lesssim_d\|\eta\|_{\TV}\,t_{\min}^{\alpha}/\alpha$, since there
$\|\secdiff{tv}F_\rho\|_{\Lp1}\lesssim_d t\,\|\eta\|_{\TV}$, by
\eqref{eq:MC-young}--\eqref{eq:MC-Gt} and the fine-scale bound in the proof of
\Cref{lem:riesz-tail}(c). The discretization errors of the quadratures are not analyzed
here.

\ptitle{Complexity.}
Fix $n_z$ grid points per affine slice, $M$ offset samples per
direction, and $n_v$ directions.
Evaluating $F_\eta(zv+y)$ for discrete measures costs $O(m)$ per grid point for $m$ atoms in total (one kernel evaluation per atom), giving $O(m\cdot n_z)$ per slice and $O(n_v\cdot M\cdot m\cdot n_z)$ total. The scale
integral of a slice adds $O(n_t\cdot n_z)$ for $n_t$ scales by quadrature, or $O(n_z)$ in the
dyadic form. In low dimension the potential can instead be computed once on a grid of~$\R^d$,
by a fast convolution; the slices are then read off it by interpolation, or the right-hand
side of \eqref{eq:Sv-truncated} is evaluated on the grid directly. \Cref{sec:radon-2d} does
both.
For $d=2$, $v^\perp$ is one-dimensional, so $M$ is modest; in general the offsets
fill a ball of dimension $d-1$, and $M$ grows accordingly.

\begin{proposition}[Monte Carlo concentration]
\label{prop:MC-concentration}
Let $\mu,\nu$ be probability measures on~$\R^d$ supported in $B(0,R)$, let
$v_1,\ldots,v_{n_v}$ be i.i.d.\ uniform on $\Sphere^{d-1}$, and put
$\widehat{S}_{n_v}:=\frac{1}{n_v}\sum_{k=1}^{n_v}\Sv{v_k}$. With $B_{\alpha,d}$ the constant
of \Cref{lem:Sv-bound},
\begin{equation}\label{eq:MC-concentration}
  \Pr\!\Bigl(\bigl|\widehat S_{n_v} - \dRG(\mu,\nu)\bigr|>\varepsilon\Bigr)
  \;\le\; 2\exp\!\Bigl(-\frac{2n_v\varepsilon^2}{B_{\alpha,d}^2R^{2\alpha}}\Bigr).
\end{equation}
\end{proposition}

\begin{proof}
By \eqref{eq:MC-reduction} and \Cref{lem:Sv-bound} the variables $\Sv{v_k}$ are i.i.d.\ in
$[0,B_{\alpha,d}R^{\alpha}]$, with mean $\dRG(\mu,\nu)$ by \eqref{eq:sliced-identity}.
Hoeffding's inequality gives~\eqref{eq:MC-concentration}.
\end{proof}

The rate in~\eqref{eq:MC-concentration} is dimension-free; the constant is not. Read
literally, Hoeffding is a conservative guide: it involves the range
$B_{\alpha,d}R^{\alpha}$ of $\Sv{v}$, whereas what governs practice is the
directional variance, which can be far smaller (\Cref{sec:radon-2d}).

\section{Examples and numerical validation}\label{sec:examples}

We report two numerical experiments on the line: the oscillatory family of
\Cref{ex:oscillatory}, where $\dRG/\Wone$ grows without bound
(\Cref{sec:examples-osc}), and a ranking experiment in which the ordering of a family of
perturbations changes between $\Wone$ and $\dRG$, also when the transport cost is held
fixed (\Cref{sec:ranking}); a population validation of the Radon-sliced construction in
$\R^2$ closes the section (\Cref{sec:radon-2d}). The one-dimensional experiments use
a finite-difference quadrature of the scale
integral~\eqref{eq:dRG-def}, computed directly from
$\Feta=F_\mu-F_\nu$ with no slicing. The code that generates the figures and tables
is available from the authors upon request.

\subsection{Oscillatory examples: $\dRG\gg\Wone$}\label{sec:examples-osc}

The oscillatory family from \Cref{ex:oscillatory}
($\mu=\mathrm{Unif}[0,1]$, $\nu_n$ with density $1+0.3\sin(2\pi n x)$)
provides the sharpest demonstration that $\dRG$ captures structure
that $\Wone$ barely registers.

\begin{figure}[htbp]
\centering
\includegraphics[width=\textwidth]{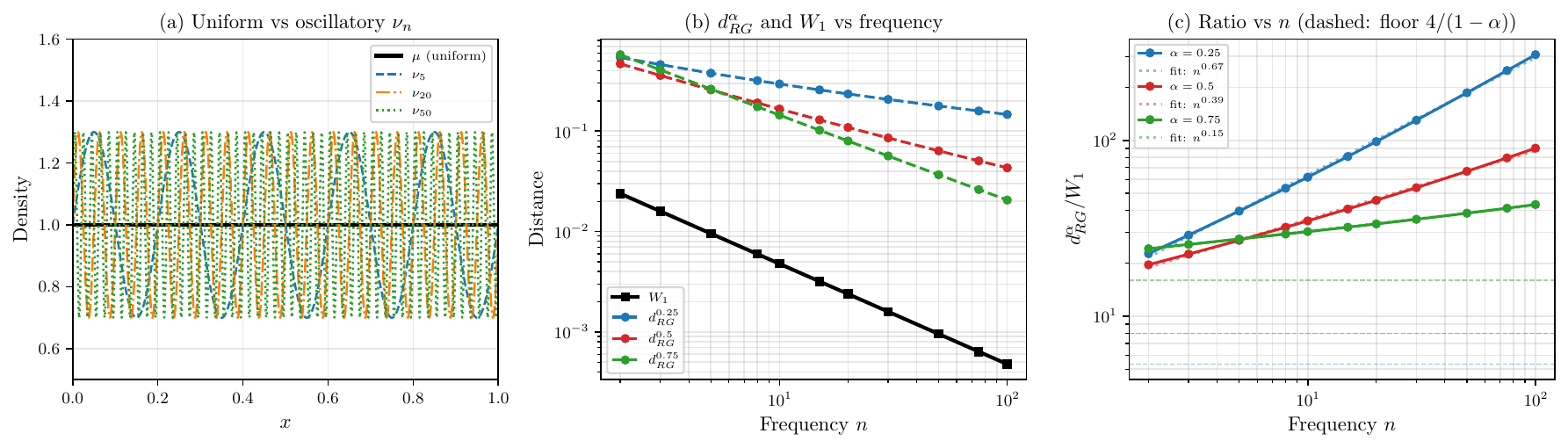}
\caption{Oscillatory perturbations of the uniform measure on $[0,1]$,
  with amplitude $a=0.3$.
  (a)~Densities for $n=5,20,50$---visually distinct but with similar
  $\Wone$.
  (b)~$\dRG$ and $\Wone$ as functions of oscillation frequency $n$
  (log--log). While $\Wone\sim 1/n$, the Besov metric decays more slowly
  as $\dRG\sim n^{-\alpha}$.
  (c)~Ratio $\dRG/\Wone$ against $n$: log--log fits give exponents
  $\approx 0.67$, $0.39$, $0.15$ for $\alpha=0.25$, $0.5$, $0.75$.
  These sit below the asymptotic rate $n^{1-\alpha}$ because the ratio carries an
  additive term $4/(1-\alpha)$, constant in $n$ and equal to $16$ at $\alpha=0.75$,
  coming from the scales $t>D$; a constant addend flattens a log--log fit over a finite
  range of~$n$. The rate $n^{1-\alpha}$ is asymptotic, and $n\in[2,100]$ is
  pre-asymptotic (\Cref{rem:preasymptotic}).}
\label{fig:oscillatory}
\end{figure}

\begin{figure}[htbp]
\centering
\includegraphics[width=\textwidth]{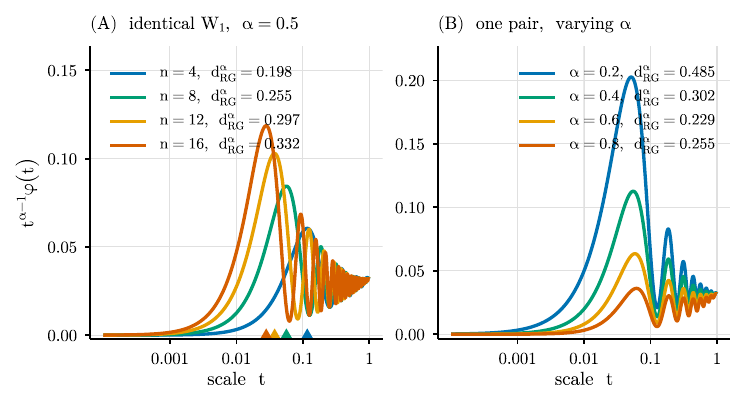}
\caption{\emph{Scale profile of the discrepancy.} The defining integral
  \eqref{eq:dRG-def} is plotted as a density in $\log t$: the curves are
  $t^{\alpha-1}\|\secdiff{t}\Feta\|_{\Lp1}$, so that the \emph{area under each curve is
  the distance}, $\int_0^\infty t^{\alpha-1}\|\secdiff{t}\Feta\|_{\Lp1}\,d(\log t)
  =\dRG(\mu,\nu)$. Family: the oscillatory pairs of \Cref{ex:oscillatory},
  uniform against density $1+a\sin(2\pi nx)$ on $[0,1]$.
  \textbf{(A)} Four pairs whose $\Wone$ is \emph{identical by construction} --- fixing
  $a/n$ fixes $\Wone=a/(2\pi n)$, and the four agree to $3\times10^{-13}$ in relative
  terms --- so no ranking here can be read off $\Wone$. The profiles nevertheless peak at
  different scales and enclose different areas, spreading $\dRG$ over a range of
  $67\%$. Triangles mark the peak of each profile; they track the oscillation scale, at
  $t_{\mathrm{peak}}=0.90\cdot(2n)^{-1}$ to within $4\%$ across the four.
  \textbf{(B)} A single pair at four exponents: the weight $t^{\alpha-1}$ tilts the
  profile, and $\dRG$ is not monotone in~$\alpha$ --- the constant degenerates at both
  endpoints (\Cref{rem:alpha-nonmonotone}).
  Computed with the quadrature described at the start of \Cref{sec:examples}; each profile is integrated back and
  agreed with an independent evaluation of $\dRG$ to better than $2\times10^{-3}$
  relative.}
\label{fig:scalogram}
\end{figure}

\Cref{fig:oscillatory} shows the growth of the ratio $\dRG/\Wone$ across nearly two orders of magnitude in~$n$; the fitted exponents stay below the asymptotic $1-\alpha$, for the reason given in \Cref{rem:preasymptotic}.
\Cref{tab:oscillatory} gives representative values.
\Cref{fig:scalogram} reads the same family one level finer. Instead of reporting the
number $\dRG$, it plots the \emph{density} of the scale integral that produces it, on
pairs whose $\Wone$ has been made identical: what separates them is visibly the scale at
which their discrepancy sits, which is the diagnostic use of the primal form recorded in
\Cref{sec:discussion}.

\begin{remark}[Pre-asymptotic slopes]\label{rem:preasymptotic}
The fitted exponents understate $1-\alpha$, the more so the larger $\alpha$, for a
reason that is structural rather than numerical: by \Cref{thm:W1-control} the scales
$t>D$ contribute exactly $4\Wone D^{\alpha-1}/(1-\alpha)$, so $\dRG/\Wone$ equals a term
growing like $n^{1-\alpha}$ plus a constant, equal to $5.33$, $8$ and $16$ for
$\alpha=0.25,0.5,0.75$ when $D=1$. On the torus, where there is no such tail, the same
family gives fitted slopes $0.79$, $0.58$, $0.39$, markedly closer to $1-\alpha$.
\end{remark}

\begin{table}[htbp]
\centering
\caption{Ratio $\dRG(\mu,\nu_n)/\Wone(\mu,\nu_n)$ for oscillatory
  perturbations with $a=0.3$.
  The ratio grows with~$n$, demonstrating strict separation; the rate $n^{1-\alpha}$ is asymptotic (\Cref{rem:preasymptotic}).
  Computed with the full scale integral: quadrature on $(0,D]$ plus the closed-form tail
  $4\Wone D^{\alpha-1}/(1-\alpha)$ for $t>D$, where $D=1$ is the diameter of the common
  support. All entries satisfy the lower bound
  $\dRG/\Wone\ge 4D^{\alpha-1}/(1-\alpha)$ of \Cref{thm:W1-control}, equal to
  $5.33$, $8$ and $16$ in the three columns.}
\label{tab:oscillatory}
\smallskip
\begin{tabular}{r c c c c}
\toprule
$n$ & $\Wone\times 10^3$ & $\alpha=0.25$ & $\alpha=0.5$ & $\alpha=0.75$ \\
\midrule
  2  & 23.87 &  22.70 & 19.61 & 24.21 \\
  5  &  9.55 &  39.60 & 26.99 & 27.47 \\
 10  &  4.77 &  61.78 & 34.83 & 30.26 \\
 20  &  2.39 &  98.36 & 45.61 & 33.46 \\
 50  &  0.95 & 186.58 & 66.67 & 38.52 \\
100  &  0.48 & 307.16 & 90.25 & 43.15 \\
\bottomrule
\end{tabular}
\end{table}

\par\vskip 0pt plus 5\baselineskip\penalty-250\vskip 0pt plus -5\baselineskip
\subsection{Ranking reversal: translations versus texture}\label{sec:ranking}

The examples above demonstrate that $\dRG/\Wone$ can be large for
individual oscillatory families. A stronger statement is that
$\dRG$ and $\Wone$ can produce qualitatively different \emph{rankings}
when applied to a heterogeneous collection of perturbations. We
now present a controlled experiment that exhibits this ranking reversal.

\ptitle{Setup.}
Fix $\mu = N(0,1)$ and consider nine perturbations of four qualitative
types:
\begin{itemize}
  \item \emph{Pure translations:}
    $\nu = N(\delta,1)$ with $\delta\in\{0.05,0.10,0.20,0.50\}$, denoted $T(\delta)$.
  \item \emph{Oscillatory (ripple) contaminations:}
    $\nu$ has density proportional to
    $\varphi(x)(1+\varepsilon\sin(2\pi kx))$ with
    $(\varepsilon,k)\in\{(0.5,3),(0.5,8),(0.8,10)\}$, denoted $R(\varepsilon,k)$; here $\varphi$ is the standard normal density, and $\varepsilon$
    and $k$ play the roles of the amplitude~$a$ and the frequency~$n$ of \Cref{ex:oscillatory}.
  \item \emph{Scale change:} $\nu = N(0,1.3^2)$, denoted $S(\sigma)$ with $\sigma=1.3$.
  \item \emph{Bimodal:}
    $\nu = \tfrac{1}{2}N(-1,0.5^2)+\tfrac{1}{2}N(1,0.5^2)$, denoted $B(\pm1)$.
\end{itemize}
For each pair $(\mu,\nu)$ we compute $\Wone$ and $\dRGval{0.3}$ from
exact densities on a grid of $N=4096$ points over $[-8,8]$.
The scale integral~\eqref{eq:dRG-def} is evaluated with the quadrature described at the
start of this section.

\ptitle{Results.}
\Cref{tab:ranking} reports distances and rankings. Under~$\Wone$,
the three ripple perturbations occupy ranks~1--3 (closest to~$\mu$),
because their CDF differences have small $\Lp{1}$~norm: the
oscillations nearly cancel upon integration.
Under $\dRGval{0.3}$ the ordering is rearranged: $T(\delta\!=\!0.05)$ is ranked
closest, $T(\delta\!=\!0.10)$ moves to rank~3 with
$R(\varepsilon\!=\!0.5,k\!=\!8)$ at rank~2, and the ripples occupy ranks~2, 4 and~5.
The largest shift is $R(\varepsilon\!=\!0.8,k\!=\!10)$: rank~2
under~$\Wone$ but rank~5 under~$\dRGval{0.3}$, a change of three
positions. The Kendall rank correlation between the two orderings
is $\tau=0.667$: the orderings disagree on the placement of the ripples relative to the
translations, while agreeing on the coarse ordering.

The scale change $S(\sigma\!=\!1.3)$ retains rank~7 under both metrics,
consistent with it being a ``global'' perturbation intermediate between
translation and texture.

\begin{table}[htbp]
\centering
\caption{Distances and rankings for nine perturbations of
  $\mu=N(0,1)$.  Rank~1 = closest to~$\mu$.  The column
  $\Delta$rank$\,=\,$($\Wone$~rank)$\,-\,$($\dRGval{0.3}$~rank):
  positive values indicate that $\dRGval{0.3}$ considers the
  perturbation \emph{closer} to~$\mu$ than $\Wone$~does.
  Computed on $[-8,8]$ with $N=4096$ grid points, using the full scale integral with
  the closed-form tail for $t>D$, $D=16$.}
\label{tab:ranking}
\smallskip
\begin{tabular}{@{}l r r r r r@{}}
\toprule
Perturbation & $\Wone$ & $\dRGval{0.3}$ &
  $\Wone$\,rk & $\dRGval{0.3}$\,rk & $\Delta$rk \\
\midrule
$T(\delta\!=\!0.05)$    & 0.0500 & 0.2325 & 4 & 1 & $+3$ \\
$T(\delta\!=\!0.10)$    & 0.1000 & 0.4649 & 5 & 3 & $+2$ \\
$T(\delta\!=\!0.20)$    & 0.2000 & 0.9290 & 6 & 6 &  $0$ \\
$T(\delta\!=\!0.50)$    & 0.5000 & 2.3085 & 9 & 9 &  $0$ \\
\midrule
$R(\varepsilon\!=\!0.5,k\!=\!3)$  & 0.0169 & 0.5554 & 3 & 4 & $-1$ \\
$R(\varepsilon\!=\!0.5,k\!=\!8)$  & 0.0063 & 0.3957 & 1 & 2 & $-1$ \\
$R(\varepsilon\!=\!0.8,k\!=\!10)$ & 0.0080 & 0.5867 & 2 & 5 & $-3$ \\
\midrule
$S(\sigma\!=\!1.3)$     & 0.2394 & 1.3153 & 7 & 7 &  $0$ \\
$B(\pm 1.0)$            & 0.2477 & 2.1853 & 8 & 8 &  $0$ \\
\bottomrule
\end{tabular}
\end{table}

\begin{figure}[htbp]
\centering
\includegraphics[width=\textwidth]{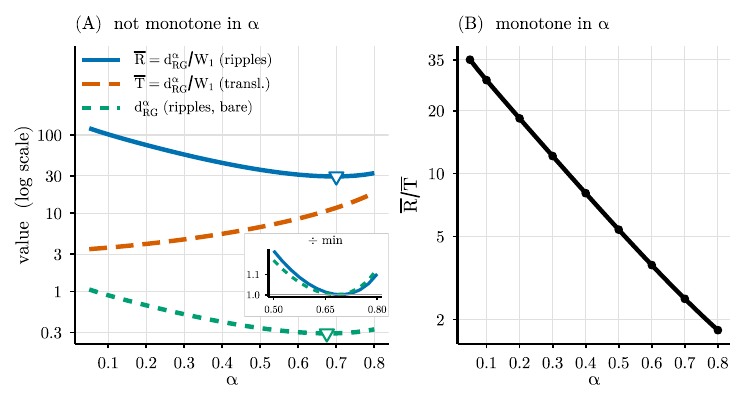}
\caption{\emph{Dependence on $\alpha$: family averages and their quotient.}
  Averages over the two families of \Cref{tab:ranking} that the claim contrasts: the
  three ripples and the four translations. \textbf{(A)} The two ratios
  $\overline{R},\overline{T}$ and, for the ripples, the \emph{bare} $\dRG$; the axis is
  logarithmic so that the three shapes are comparable. Both ripple curves fall and turn
  back up --- triangles mark the minima, at $\alpha=0.70$ and $0.675$ --- so the
  non-monotonicity survives removing $\Wone$ from the quotient. The rebound is genuine
  but small, $+10\%$ and $+13\%$ above the minimum, which on an axis spanning $2.6$
  decades is thinner than the line; the inset magnifies it, each curve divided by its own
  minimum on a linear axis. The translations increase throughout, from $3.5$ to $18.3$.
  \textbf{(B)} The between-family quotient $\overline{R}/\overline{T}$, from $35.1$ to
  $1.8$: the additive term $4D^{\alpha-1}/(1-\alpha)$ contributed by the scales $t>D$
  (\Cref{thm:W1-control}) is common to both families and grows from $0.30$ to $11.5$ over
  this range, which drives the quotient towards~$1$ --- a common summand does not cancel,
  but a growing one flattens the ratio it is shared by. It is nearly a straight line on the
  logarithmic axis, so the decay is nearly exponential in~$\alpha$. Dots mark the nine
  values printed in \Cref{tab:separation}; the curve interpolates them at $31$ exponents,
  which costs nothing because $\|\secdiff{t}\Feta\|_{\Lp1}$ does not depend on~$\alpha$
  and is computed once per perturbation. Same engine, window and closed-form tail as
  \Cref{tab:ranking}: at the nine tabulated exponents the values reproduce the archived
  computation to machine precision, and $\Wone$ and $\dRGval{0.3}$ reproduce the printed
  table.}
\label{fig:alpha-separation}
\end{figure}

\ptitle{The role of~$\alpha$.}
The parameter $\alpha$ controls how much the metric separates textural from
transport-like discrepancies. The informative quantity is the ratio between families
rather than either ratio on its own: writing $\overline{R}(\alpha)$ and
$\overline{T}(\alpha)$ for the mean of $\dRG/\Wone$ over the three ripple perturbations
and the four translations respectively, the separation $\overline{R}/\overline{T}$
decreases monotonically from about $35$ at $\alpha=0.05$ to about $1.8$ at $\alpha=0.8$
(\Cref{tab:separation}, drawn in \Cref{fig:alpha-separation}): the metric slides from a
texture-sensitive regime to a transport-dominated one.

\begin{table}[htbp]
\centering
\caption{Separation between perturbation families,
  $\overline{R}/\overline{T}$, as a function of $\alpha$: $\overline{R}$ and
  $\overline{T}$ are the means of $\dRG/\Wone$ over the three ripples and over the four
  translations. Computed from the nine
  perturbations of \Cref{tab:ranking} on the window $[-8,8]$.}
\label{tab:separation}
\smallskip
\begin{tabular}{lccccccccc}
\toprule
$\alpha$ & 0.05 & 0.10 & 0.20 & 0.30 & 0.40 & 0.50 & 0.60 & 0.70 & 0.80\\
\midrule
$\overline{R}/\overline{T}$ & 35.1 & 28.0 & 18.4 & 12.1 & 8.1 & 5.4 & 3.6 & 2.5 & 1.8\\
\bottomrule
\end{tabular}
\end{table}

The individual ratios do not behave monotonically. Each
contains the additive term $4D^{\alpha-1}/(1-\alpha)$ contributed by the scales $t>D$
(\Cref{thm:W1-control}), which diverges as $\alpha\to1$; here $D=16$, so the term runs
from $0.30$ at $\alpha=0.05$ to $11.5$ at $\alpha=0.8$, and for the ripples it makes
$\dRG/\Wone$ decrease up to $\alpha\approx0.6$--$0.7$ and increase again at
$\alpha=0.8$. In the quotient the term does \emph{not} cancel (a common summand never
does), but it is shared, and a shared summand growing this fast drives
$\overline{R}/\overline{T}$ towards~$1$, which is what \Cref{tab:separation} shows. This is also why the
homogeneous functional has no finite endpoint as $\alpha\to1$,
and why the inhomogeneous variant $\dRGinh$ is the one that reaches $\Wone$.

\begin{remark}[The absolute ratio is not monotone in $\alpha$]
\label{rem:alpha-nonmonotone}
Concretely, on the window $[-8,8]$ the ripple ratios $\dRG/\Wone$ run
$54.8\to24.0\to29.3$ for $R(\varepsilon\!=\!0.5,k\!=\!3)$,
$138.8\to31.1\to33.6$ for $R(\varepsilon\!=\!0.5,k\!=\!8)$ and
$172.3\to32.8\to34.7$ for $R(\varepsilon\!=\!0.8,k\!=\!10)$, at
$\alpha=0.05$, at the minimum ($\alpha=0.6$ or $0.7$), and at $\alpha=0.8$; the
translations increase throughout, from $3.5$ to $18.3$. The interpolation
between texture and transport is therefore not read off these numbers; it is the
quotient $\overline{R}/\overline{T}$ of \Cref{tab:separation} that decreases
monotonically, and that is the quantity the claim rests on.
\Cref{fig:alpha-separation} puts the three curves side by side, which is what makes the
point visible rather than merely tabulated: the non-monotonicity is not an artefact of
dividing by $\Wone$, since the bare $\dRG$ averaged over the ripples turns back up at the
same place.
\end{remark}

\begin{figure}[htbp]
\centering
\includegraphics[width=0.95\textwidth]{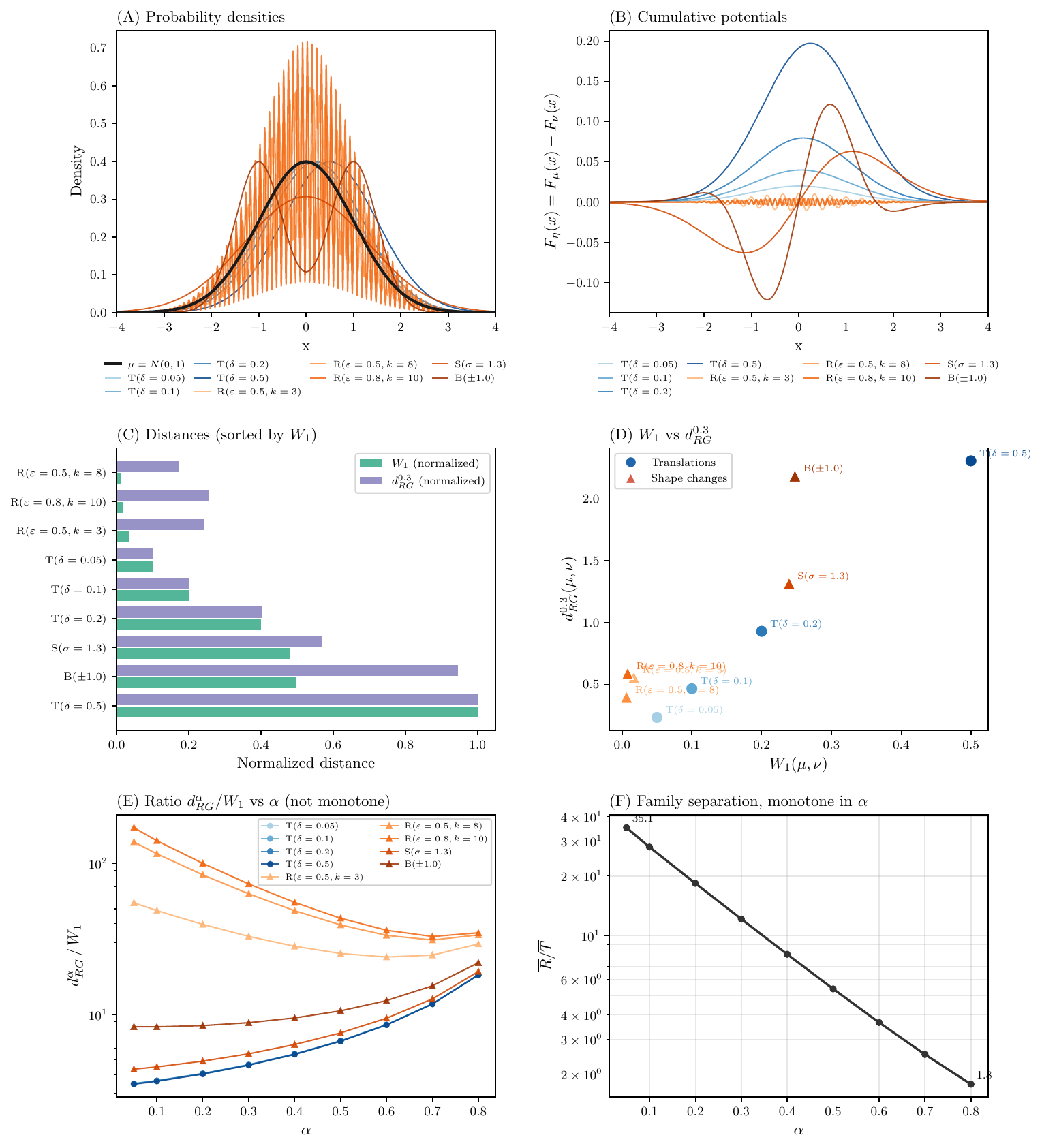}
\caption{Ranking experiment comparing $\Wone$ and $\dRGval{0.3}$
for nine perturbations of $\mu=N(0,1)$.
\textbf{(A)}~Probability densities: translations (blue tones) and
shape changes (orange tones).
\textbf{(B)}~Cumulative potentials $\Feta$: smooth for translations,
oscillatory for ripples.
\textbf{(C)}~Normalized distances sorted by~$\Wone$ (teal) vs.\
$\dRGval{0.3}$ (purple).
\textbf{(D)}~Scatter of $\Wone$ vs.\ $\dRGval{0.3}$: the two
perturbation families lie in different regions.
\textbf{(E)}~Ratio $\dRG/\Wone$ vs.~$\alpha$ (log scale): ripples
show ratios of $55$--$172\times$ at $\alpha=0.05$; the individual ratios are not
monotone in~$\alpha$ (\Cref{rem:alpha-nonmonotone}), the separation between families is
(\Cref{tab:separation}).
\textbf{(F)}~Ranking reversal: lines connect each perturbation's
$\Wone$~rank (left) to its $\dRGval{0.3}$~rank (right); crossing
lines indicate reordering (Kendall $\tau=0.667$).}
\label{fig:ranking}
\end{figure}

\ptitle{Cumulative-potential viewpoint.}
\Cref{fig:ranking}(B) shows $\Feta$ for each perturbation.
Translations produce smooth, unimodal potentials---large $\Lp{1}$
norm but high Besov regularity. Ripples produce potentials of small
amplitude but rapid oscillation---small $\Lp{1}$ norm but low Besov
regularity.  The metric $\dRG$ penalizes the latter, $\Wone$ does not.

\ptitle{Matched pairs.}
The perturbations of \Cref{tab:ranking} have $\Wone$ values spanning almost two
orders of magnitude, so a reader may ask whether the reordering says something
about what the two metrics see or only about the scales on which they report.
The following variant removes that reading, by comparing perturbations at
\emph{identical} $\Wone$. Two closed forms are available on $\mu=N(0,1)$:
\begin{equation}\label{eq:paired-closed-forms}
  \Wone\bigl(N(0,1),N(\delta,1)\bigr)=\delta,
  \qquad
  \Wone\bigl(N(0,1),N(0,\sigma^{2})\bigr)=|\sigma-1|\,\sqrt{2/\pi},
\end{equation}
the second because the quantile coupling gives $|\sigma-1|\,\E|Z|$ with $Z\sim N(0,1)$. Equating them
fixes $\sigma=1\pm\delta\sqrt{\pi/2}$, so each translation already in
\Cref{tab:ranking} acquires two partners at the same transport cost: one that
dilates and one that compresses.

\begin{table}[htbp]
\centering
\caption{Perturbations of $\mu=N(0,1)$ matched in $\Wone$ by
  \eqref{eq:paired-closed-forms}: each row holds the transport distance fixed and
  varies only the \emph{kind} of departure. Same grid, window and truncation as
  \Cref{tab:ranking}; the translation column reproduces its entries. The last
  column is $\dRGval{0.3}$ relative to the translation of the same row.}
\label{tab:paired}
\smallskip
\begin{tabular}{@{}l r r r r@{}}
\toprule
Perturbation & $\Wone$ & $\|\eta\|_{\TV}$ & $\dRGval{0.3}$ & ratio \\
\midrule
$T(\delta\!=\!0.05)$      & 0.0500 & 0.0399 & 0.2325 & $1.00$ \\
$S(\sigma\!=\!1.0627)$    & 0.0500 & 0.0588 & 0.2966 & $1.28$ \\
$S(\sigma\!=\!0.9373)$    & 0.0500 & 0.0626 & 0.3099 & $1.33$ \\
\midrule
$T(\delta\!=\!0.20)$      & 0.2000 & 0.1593 & 0.9290 & $1.00$ \\
$S(\sigma\!=\!1.2507)$    & 0.2000 & 0.2156 & 1.1160 & $1.20$ \\
$S(\sigma\!=\!0.7493)$    & 0.2000 & 0.2774 & 1.3310 & $1.43$ \\
\midrule
$T(\delta\!=\!0.50)$      & 0.5000 & 0.3948 & 2.3085 & $1.00$ \\
$S(\sigma\!=\!1.6267)$    & 0.5000 & 0.4618 & 2.5018 & $1.08$ \\
$S(\sigma\!=\!0.3733)$    & 0.5000 & 0.8838 & 3.9396 & $1.71$ \\
\bottomrule
\end{tabular}
\end{table}

Two readings should be kept apart. That $\dRG$ takes different values along a row
is a difference of degree, and the size of the gap depends on the row: the two
scale changes sit within $5\%$ of each other at $\Wone=0.05$ and $57\%$ apart at
$\Wone=0.5$, so the comparison is only meaningful at a stated~$\Wone$ and an
average over rows would mix two regimes. What is not a matter of degree is the
second and third entry of each block: by~\eqref{eq:paired-closed-forms} the
transport cost depends on $|\sigma-1|$ alone, so a dilation and the matching
compression are at \emph{exactly} the same $\Wone$ from~$\mu$, to every order and
not approximately. A criterion that orders them is not refining the ordering
of~$\Wone$; it is making a distinction $\Wone$ cannot express. With the single
scale change of \Cref{tab:ranking} the point cannot even be stated.

The sensitivity is inherited rather than new, and the interpolation inequality
says from where. In \Cref{thm:W2-control} the fine-scale factor is
$\|\eta\|_{\TV}$, and the total variation column above already separates the two
directions; what $\alpha$ does is move the metric along that interpolation, at the
price of the transport factor. The table is that dial read at $\alpha=0.3$.%

\ptitle{The tree metric on the same family.}
The tree-discretized metric of \Cref{sec:tree-kernel} is compared here with the
continuous one on the ten measures of this subsection, $\mu$ and its nine perturbations:
all $45$ pairs, on a single grid with anchor $K=[-16,16]$ and finest cells of length
$2^{-10}$. \Cref{tab:tree} gives the range of $\dRGtree{}/\dRG$ over the pairs. The ratio
depends on~$\alpha$, as the constants of \Cref{cor:haar-anchored} do, but for each~$\alpha$
it varies across pairs by a factor of at most $1.6$, and the two functionals order the nine
perturbations by distance to~$\mu$ in the same way, up to one transposition at
$\alpha=0.5$.

\begin{table}[htbp]
\centering
\caption{Tree-discretized metric against the continuous one on the ten measures of
  \Cref{tab:ranking} ($45$ pairs; anchor $K=[-16,16]$, finest cells $2^{-10}$). Kendall's
  $\tau$ compares the two orderings of the nine perturbations by distance to~$\mu$.}
\label{tab:tree}
\begin{tabular}{cccc}
\toprule
$\alpha$ & $\min\dRGtree{}/\dRG$ & $\max\dRGtree{}/\dRG$ & $\tau$\\
\midrule
$0.3$ & $0.35$ & $0.44$ & $1.00$\\
$0.5$ & $0.26$ & $0.34$ & $0.94$\\
$0.7$ & $0.16$ & $0.25$ & $1.00$\\
\bottomrule
\end{tabular}
\end{table}

\subsection{Radon-sliced metric in two dimensions}\label{sec:radon-2d}

\begin{figure}[htbp]
\centering
\includegraphics[width=\textwidth]{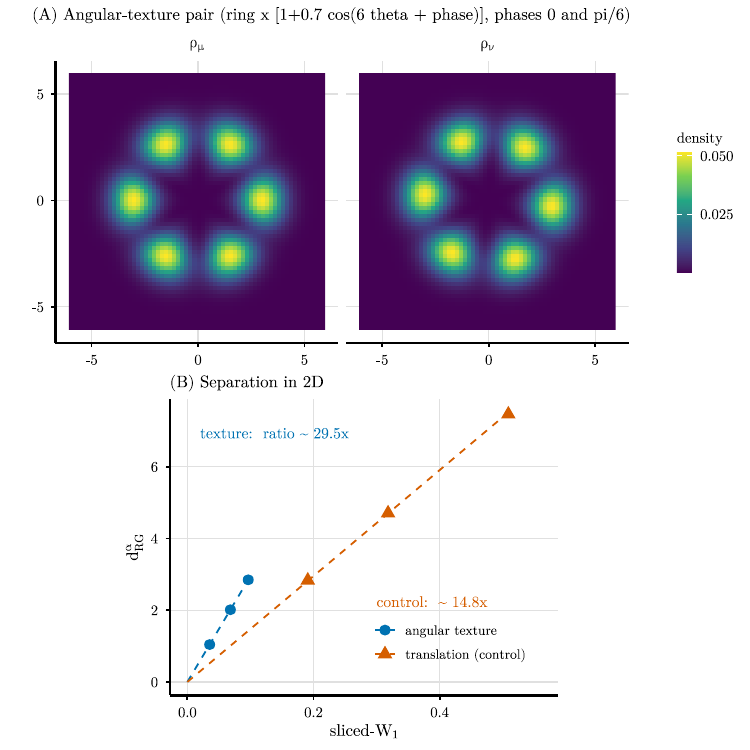}
\caption{Radon-sliced metric in $\R^2$, on exact densities (no sampling).
  \textbf{(A)}~the angular-texture pair: a ring modulated by $\cos(6\theta+\varphi)$
  at phases $0$ and $\pi/6$ (the six-fold ripple largely averages out in any $1$D projection).
  \textbf{(B)}~separation: $d^\alpha_{\mathrm{RG}}$ against
  sliced-$\Wone$---the ratio is ${\approx}29.5$ on the angular-texture pairs and
  ${\approx}14.8$ on the translation controls, so $d^\alpha_{\mathrm{RG}}$ is more
  sensitive to angular texture (which sliced-$\Wone$ registers only weakly) while
  both see translation.}
\label{fig:2d-radon}
\end{figure}

The experiments so far are one-dimensional; we close with a population validation
of the Radon-sliced construction of \Cref{sec:radon-sliced} in $\R^2$, at $\alpha=0.5$, on exact grid
densities (no sampling), reusing the same directional machinery
(\Cref{fig:2d-radon}). We use a ring density modulated by a high angular frequency,
$b(r)\,(1+0.7\cos(6\theta+\varphi))$ with the Gaussian annulus
$b(r)=\exp\bigl(-(r-3)^2/(2\cdot0.7^2)\bigr)$ on a $192^2$ grid over $[-6,6]^2$; two phases give an \emph{angular-texture} pair
at matched coarse statistics---the six-fold ripple largely averages out in every
one-dimensional projection, so their sliced-$\Wone$ is small, while the fine
directional structure survives in the potential. A translation control (a ring
against a shifted ring) anchors the comparison.
We use phase differences $\pi/6$, $\pi/3$ and $\pi/2$; changing the phase difference
only rotates and rescales the difference of the two densities, so the three texture pairs
share one ratio. The controls are translations by $a=0.3$, $0.5$ and $0.8$.

The Riesz potential of the grid density is computed by a non-periodic convolution with
the kernel $1/(2\pi|x|)$, and $\Sv{v}$ is evaluated in the two ways of \Cref{sec:algorithm}:
line by line on the potential cut to $B(0,\rho)$, $\rho=12$, and by differencing the same
truncated potential on the grid, \eqref{eq:Sv-truncated}. The two agree to within $1\%$
over all pairs and $32$ directions.

For the texture pairs, which have equal means, cutting at~$\rho$ changes the value by
less than $0.1\%$. For the translation controls the truncated value is $71\%$ of the full
one, in line with the slow rate $(\rho/R)^{-(1-\alpha)}$ of \Cref{sec:algorithm}. For these
we add the coarse scales from the dipole term of \Cref{rem:riesz-regularity}, which gives
$\|\secdiff{tv}F_\eta\|_{\Lp1(\R^2)}=(8|m|/\pi)\log t+B_v+o(1)$ as $t\to\infty$, with $m$ the
difference of the means. We use this expansion without proof, beyond $t=24$, where the
measured slope is within $1\%$ of $8|m|/\pi$; it accounts for about half of each control
value.

Two facts. First, \emph{the directional spread}. On the texture pair the directional
integral $\Sv{v}$, computed line by line for $1600$ directions, has a coefficient of variation
of $1.7\times10^{-3}$ over directions: the functional is nearly isotropic on this pair, and a
handful of directions already suffices.

Second, \emph{separation}: $d^\alpha_{\mathrm{RG}}$ is more sensitive to the
angular texture than sliced-$\Wone$. On the texture pairs the ratio
$d^\alpha_{\mathrm{RG}}/\text{sliced-}\Wone\approx29.5$, whereas on the translations
it is $\approx14.8$. Sliced-$\Wone$ is \emph{not} blind to the texture---it registers
$0.035$--$0.097$---but is much less sensitive than $d^\alpha_{\mathrm{RG}}$. This is the
two-dimensional analogue of the ranking reversal of \Cref{sec:ranking}, with a contrast of
about~$2$ in the ratio. For the controls, $\dRG/\Wone^{\alpha}$ equals $5.2$, $6.7$ and $8.3$
at $a=0.3,0.5,0.8$, against the constant $b_{0.5,2}\approx26.0$ of
\Cref{prop:holder-Rd}.

\section{Discussion}\label{sec:discussion}

\subsection{Higher dimensions, the choice of anchor, and variants}

The inhomogeneous variant $\dRGinh$ is defined here on the line only. There the
anchor is the $\Lp1$ norm of the potential, $\Wone=\|\Feta\|_{\Lp1}$, so the anchored
functional is still an explicit integral of~$\Feta$ and is comparable to its inhomogeneous
Besov norm~\eqref{eq:inh-besov}. In~$\R^d$ the Riesz potential is not integrable unless the
two means coincide (\Cref{rem:riesz-regularity}), and that norm is infinite. One can still
add $\lambda\Wone$ to the scale integral truncated at $t=1$ and obtain a metric, but $\Wone$
is then no longer a functional of the potential: the sum is not explicit, and the negative
definiteness argument does not apply to it. Replacing $I_1$ by the Bessel potential
$J_1=(1-\Delta)^{-1/2}$ removes the obstruction: $J_1\eta$ is integrable for every finite
measure, and $\|J_1\eta\|_{\Lp1}+\mathsf D(J_1\eta)$ is comparable to the inhomogeneous norm
$\|\eta\|_{\BesovI{-\alpha}{1}{1}(\R^d)}$ \cite[\S2.3.8, \S2.5.12]{Triebel1983}, still
explicit and negative definite. The price is a fixed length scale: the scaling law is lost
and the distance is bounded, so the coarse term no longer plays the role of~$\Wone$.
Whether another coarse term does better, such as $W_p$ for $p\neq1$ or an energy distance
\cite{SzekelyRizzo2013}, remains open.
We also note the parallel with the Sobolev transport of Le et al.\
\cite{LeEtAl2022}, which constructs a closely related
IPM on graph metric spaces using graph-based Sobolev norms rather
than Besov norms.
Finally, the same construction can be run with $\Lp{p}$ in place of $\Lp1$.
The present paper treats $p=1$, whose interpolation pair $(\Lp1,\BV)$ for the
potential gives the Besov geometry above; the case $p=2$ would put a Hilbertian
pair in its place, and its relation to the negative-Sobolev norms underlying
MMD and energy distances \cite{GrettonEtAl2012,SzekelyRizzo2013} is not
pursued here.

\subsection{Limitations and open questions}

\begin{itemize}
  \item \emph{The role of $\alpha$.} We regard $\alpha$ as a feature rather
    than a nuisance parameter to be tuned away: the map
    $\alpha\mapsto\dRG(\mu,\nu)$ is a multiscale diagnostic signature that
    interpolates between a texture-sensitive regime ($\alpha\to0$) and a
    transport-dominated one ($\alpha\to1$), as the between-family separation of \Cref{tab:separation} and \Cref{fig:alpha-separation} illustrates. When a single value is nonetheless
    required, there is currently no automatic selector; a data-driven choice is left open.
  \item \emph{Scale-resolved diagnostics.} Because the primal form is an
    \emph{integral} over scales rather than a supremum, every evaluation of
    $\dRG$ produces, as a by-product, the profile
    $t\mapsto t^{\alpha-2}\|\secdiff{t}\Feta\|_{\Lp{1}}$ whose total mass is the
    metric itself: one can ask not only how much two measures differ but at
    which scales. The dual form returns a single number and an optimal test
    function, and cannot resolve this. \Cref{fig:scalogram} shows the
    profile on the oscillatory family, normalized so that the area under the curve is the
    metric; on pairs with identical $\Wone$ it is the scale of the peak, and not the size
    of the distance, that tells them apart. Its systematic use as a
    two-sample diagnostic---and its relation to the $\alpha$-sweep above, which varies the
    weight rather than decomposing a fixed one---is left to future work.
  \item \emph{Empirical convergence rates.} All results in this paper
    are at the population level: the only randomness is the choice of
    directions in the Monte Carlo estimator of \Cref{prop:MC-concentration},
    not sampling from $\mu$ or~$\nu$. Concentration bounds for the plug-in
    estimator, sharp minimax rates
    \cite{NilesWeedBerthet2022,UppalEtAl2019}, and multiscale two-sample tests
    are left to future work.
\end{itemize}

\appendix

\section{Dyadic computation: exact identities and deterministic guarantees}
\label{app:computation}

\noindent\emph{Conventions.} Throughout this appendix $\alpha\in(0,1)$,
$\eta=\mu-\nu$ with $\mu,\nu\in\mathcal{P}(\R)$ compactly supported, and
$\Feta(x)=\eta((-\infty,x])$. We reuse the standard dyadic grid $\Dj$, the
unnormalized Haar function $\psi_J=\ind_{J_L}-\ind_{J_R}$, and
$\sigma_j=\sum_{J\in\Dj}|\ip{\Feta}{\psi_J}|$ of \Cref{sec:dyadic}, and write
$\kappa_\alpha:=\alpha^{-1}+(1-\alpha)^{-1}$. Every statement below is proved
from scratch; none invokes \Cref{thm:haar-equiv} or \Cref{cor:haar-anchored},
which is what makes \eqref{eq:S-lower} available to the proof of the former.

\begin{remark}[Forward versus centred second difference]\label{rem:fwd-centred}
The main text uses the centred second difference
$\secdiff{t}g(x)=g(x+t)-2g(x)+g(x-t)$, whereas the dyadic identities below are
cleanest with the \emph{forward} one $\sd{t}g(x)=g(x+2t)-2g(x+t)+g(x)$ and the
forward first difference $\fd{t}g(x)=g(x+t)-g(x)$. The two second differences are
a translation apart, $\sd{t}g(x)=\secdiff{t}g(x+t)$, so their $L^1$ norms
coincide, $\|\sd{t}g\|_{L^1}=\|\secdiff{t}g\|_{L^1}$; in particular
$\dRG(\mu,\nu)=\int_0^\infty\|\sd{t}\Feta\|_{\Lp{1}}\,t^{\alpha-2}\,dt$
agrees with~\eqref{eq:dRG-def}. We use $\sd{}$ and $\fd{}$ in this appendix.
\end{remark}

\par\vskip 0pt plus 5\baselineskip\penalty-250\vskip 0pt plus -5\baselineskip
\subsection{The second cumulative function and tent coefficients}
\label{app:tent}

The Haar coefficients of $\Feta$ admit a closed form in terms of the
\emph{second cumulative function}
\begin{equation}\label{eq:G}
\Geta(s):=\int_\R (x-s)_+\,d\eta(x),\qquad s\in\R .
\end{equation}
Since $\eta(\R)=0$, $\Geta$ is locally Lipschitz with $\Geta'(s)=-\eta((s,\infty))=\Feta(s)$ a.e., $\Geta(s)\to0$ as $s\to+\infty$, and $\Geta(s)\to\int x\,d\eta$ as $s\to-\infty$. For an atomic discrepancy $\eta=\sum_{i=1}^m w_i\delta_{x_i}$ (with $\sum_i w_i=0$), $\Geta$ is the piecewise-linear spline
\begin{equation}\label{eq:G-empirical}
\begin{split}
\Geta(s)&=\sum_{i:\,x_i>s} w_i\,(x_i-s)= M(s)-s\,W(s),\\
M(s)&:=\!\!\sum_{i:\,x_i>s}\!\!w_ix_i,\qquad W(s):=\!\!\sum_{i:\,x_i>s}\!\!w_i,
\end{split}
\end{equation}
with knots exactly at the data points; $M,W$ are suffix sums over the sorted sample.

\begin{lemma}[Tent identity]\label{lem:tent}
Let $J=[a,b)\in\Dj$ with midpoint $c$, and let $\Psi_J(x):=\int_{-\infty}^x\psi_J$ be the tent function of height $t_j$ supported on $J$. Then
\[
\Psi_J(x)=(x-a)_+-2(x-c)_++(x-b)_+ ,
\]
and consequently
\begin{equation}\label{eq:tent}
\ip{\Feta}{\psi_J}
=-\int_\R \Psi_J\,d\eta
=-\bigl[\Geta(a)-2\Geta(c)+\Geta(b)\bigr]
=-\sd{t_j}\Geta(a).
\end{equation}
In particular, $\abs{\ip{\Feta}{\psi_J}}\le t_j\,\abs{\eta}(J)$, and $\ip{\Feta}{\psi_J}=0$ whenever $\operatorname{supp}\eta\cap(a,b)=\emptyset$.
\end{lemma}

\begin{proof}
The formula for $\Psi_J$ is checked directly ($\Psi_J$ vanishes for $x\le a$, has slope $+1$ on $J_L$, slope $-1$ on $J_R$, and $(x-a)-2(x-c)+(x-b)=2c-a-b=0$ for $x\ge b$). Integration by parts gives $\int\Feta\psi_J\,dx=[\Feta\Psi_J]_{-\infty}^{\infty}-\int\Psi_J\,d\Feta=-\int\Psi_J\,d\eta$ ($\Feta$ bounded, $\Psi_J$ compactly supported, $d\Feta=\eta$), and \eqref{eq:G} turns each hinge term into a value of $\Geta$. The bound follows from $0\le\Psi_J\le t_j\ind_J$; the vanishing statement from the fact that $\Geta$ is affine on any interval free of $\operatorname{supp}\eta$, so its second difference at $(a,c,b)$ vanishes.
\end{proof}

Thus the anchored discretization \eqref{eq:haar-anchored} is computable from \emph{second differences of $\Geta$ at dyadic points}: structurally identical to the sibling-imbalance statistic $\delta_J(\eta)=\eta(J_L)-\eta(J_R)=-\sd{t_j}\Feta(a)$, one integration order up. This shift of one integration order is exactly the cumulative-potential versus density index shift $\alpha\leftrightarrow1-\alpha$: $\delta_J$ are Haar coefficients of $\eta$ itself (smoothness $-\alpha$, outside the $p=1$ Haar window), while \eqref{eq:tent} gives Haar coefficients of $\Feta$ (smoothness $1-\alpha$, inside the window). We also record, for the root datum of \eqref{eq:haar-anchored}: integration by parts gives $\int_\R\Feta\,dx=-\int x\,d\eta=\E_\nu[X]-\E_\mu[X]$, and since $\Feta\equiv0$ off $K$ when $\operatorname{supp}\eta\subset K$, this equals $\int_K\Feta$; the root term is thus $|K|^{\alpha-1}$ times the absolute mean difference.

\subsection{The dyadic Riemann sum dominates the Haar sum}
\label{app:S-equiv}

The lower bound below is stated for the \emph{dyadic Riemann sum}
\begin{equation}\label{eq:S}
S(g):=\sum_{j\in\Z}2^{(1-\alpha)j}\,\|\sd{t_j}g\|_{\Lp{1}(\R)} ,
\end{equation}
which discretizes the scale integral on the dyadic grid.

\begin{proposition}[The Haar sum is dominated by the dyadic Riemann sum]\label{prop:S-equiv}
Let $g\in\Lp1(\R)$ and write $\sigma_j=\sigma_j(g)$. Then
\begin{equation}\label{eq:S-lower}
\sum_{j\in\Z}2^{(1-\alpha)j}\sigma_j\;\le\;\frac{1}{2(1-2^{-\alpha})}\,S(g)\;\le\;\frac{C}{\alpha}\,S(g).
\end{equation}
\end{proposition}

\noindent The bound is self-contained and does not use compact support: this is what lets
\Cref{thm:haar-equiv} invoke it for a general $g\in\Lp1(\R)$.

\begin{proof}
By the first-difference identity (\Cref{lem:firstdiff}: $J_R=J_L+t_j$ gives $\ip{g}{\psi_J}=-\int_{J_L}\fd{t_j}g$, and the $J_L$ are disjoint),
$\sigma_j\le\|\fd{t_j}g\|_{\Lp{1}}$.
The exact identity $\fd{t}g=\tfrac12\fd{2t}g-\tfrac12\sd{t}g$, iterated $N$ times, yields
\[
\|\fd{t}g\|_{\Lp{1}}\le2^{-N}\|\fd{2^{N}t}\,g\|_{\Lp{1}}+\tfrac12\sum_{k=0}^{N-1}2^{-k}\|\sd{2^{k}t}\,g\|_{\Lp{1}};
\]
since $\|\fd{T}g\|_{\Lp{1}}\le2\|g\|_{\Lp{1}}<\infty$, the first term vanishes as $N\to\infty$, so
$\|\fd{t_j}g\|_{\Lp{1}}\le\tfrac12\sum_{k\ge0}2^{-k}\|\sd{t_{j-k}}g\|_{\Lp{1}}$
(here $2^{k}t_j=t_{j-k}$ stays on the dyadic scale grid). Therefore
\[
\sum_j2^{(1-\alpha)j}\sigma_j
\le\tfrac12\sum_{k\ge0}2^{-k}\,2^{(1-\alpha)k}\sum_i2^{(1-\alpha)i}\|\sd{t_i}g\|_{\Lp{1}}
=\frac{S}{2(1-2^{-\alpha})}. \qedhere
\]
\end{proof}

\section{Algorithms}\label{app:algorithms}

We give the algorithm for discrete inputs
$\mu=\sum_{i}a_i\delta_{y_i}$, $\nu=\sum_{i}b_i\delta_{z_i}$; merge into the signed sample $\{(x_i,w_i)\}_{i=1}^m$, sorted, with $\sum_iw_i=0$, $\|\eta\|_{\TV}\le2$. It runs after an $O(m\log m)$ sort and uses $L:=J_\tau-j_K=O(\log(|K|/\tau))$ levels.

\subsection{\texorpdfstring{Deterministic}{Deterministic} anchored tent transform}\label{app:mode1}

\begin{algorithm}[ht]
\caption{\textsc{TentTransform}$(\{(x_i,w_i)\},\alpha,J_\tau)$ --- deterministic; evaluates the right-hand side of \eqref{eq:haar-anchored} truncated at level $J_\tau$}
\begin{algorithmic}[1]
\State Sort $\{x_i\}$; translate the grid so that $\operatorname{supp}\eta\subset K$, a standard dyadic interval with $|K|=2^{-j_K}\ge\operatorname{diam}\operatorname{supp}\eta$. \Comment{grid anchored to data, \Cref{cor:haar-anchored}}
\State Precompute suffix sums $W_i=\sum_{l\ge i}w_l$, $M_i=\sum_{l\ge i}w_lx_l$. \Comment{$\Geta(s)=M_{i(s)}-sW_{i(s)}$, eq.~\eqref{eq:G-empirical}}
\State $T\gets|K|^{\alpha-1}\,\bigl|\sum_i w_ix_i\bigr|$ \Comment{root term of \eqref{eq:haar-anchored}: $\int_K\Feta=-\int x\,d\eta$}
\For{$j=j_K,\dots,J_\tau$}
  \For{each node $J=[a,b)\in\Dj(K)$ with $\operatorname{supp}\eta\cap(a,b)\neq\emptyset$} \Comment{$\le\min(m,2^{j})$ nodes; \Cref{lem:tent}}
    \State $T\gets T+2^{(1-\alpha)j}\,\bigl|\Geta(a)-2\Geta(c)+\Geta(b)\bigr|$ \Comment{$O(1)$ per query along sorted traversal}
  \EndFor
\EndFor
\State \Return $T$
\end{algorithmic}
\end{algorithm}

\begin{proposition}[{Guarantee and complexity of \textsc{TentTransform}}]\label{prop:mode1}
\textsc{TentTransform} runs in $O(m\log m+mL)$ time and $O(m)$ memory, and its output $T$ satisfies
\[
c\,\kappa_\alpha^{-2}\,\dRG(\mu,\nu)\;-\;\rho'_\tau
\;\le\;T\;\le\;C\,\kappa_\alpha^{2}\,\dRG(\mu,\nu),
\qquad
\rho'_\tau:=\frac{\|\eta\|_{\TV}\,2^{-\alpha(J_\tau+1)}}{1-2^{-\alpha}},
\]
with $c,C$ absolute.
\end{proposition}

\noindent The residual enters additively, outside the equivalence constants: the discarded fine tail is bounded directly, before \eqref{eq:haar-anchored} is invoked. It is geometric in~$J_\tau$; it vanishes only when every atom of $\eta$ lies on the level-$J_\tau$ grid, since by \Cref{lem:tent} a tent coefficient vanishes exactly when the interior of its node misses $\operatorname{supp}\eta$ --- a condition on \emph{alignment}, not on spacing. What remains is the bilateral equivalence with its $\alpha$-dependent constants, not an equality.

\begin{proof}
Correctness: $T$ is precisely the right-hand side of \eqref{eq:haar-anchored} truncated at $J_\tau$; nodes not meeting the data contribute $0$ by \Cref{lem:tent}. The omitted fine levels obey, by $\abs{\ip{\Feta}{\psi_J}}\le t_j\abs{\eta}(J)$ and disjointness, $\sum_{j>J_\tau}2^{(1-\alpha)j}\sigma_j\le\|\eta\|_{\TV}\sum_{j>J_\tau}2^{-\alpha j-1}\le\rho'_\tau$. Hence $T\le\text{RHS of \eqref{eq:haar-anchored}}\le C\kappa_\alpha^{2}\,\dRG$ (the lower bound of \eqref{eq:haar-anchored} carries $C\kappa_\alpha^{2}$), while $c\,\kappa_\alpha^{-2}\dRG\le\text{RHS of \eqref{eq:haar-anchored}}\le T+\rho'_\tau$ (chaining $\dRG\le(1+\tfrac2{1-\alpha})I_K$ with the upper bound $8\kappa_\alpha$ of \eqref{eq:haar-anchored}), which rearranges to the stated lower bound. Complexity: per level, active nodes are visited by a single sweep of the sorted sample, and each evaluation of $\Geta$ at a dyadic point is $O(1)$ amortized: within a level the nodes are visited in increasing order, so a single pointer into the sorted sample advances monotonically and never backtracks, and the suffix sums $M,W$ are read off in $O(1)$.
\end{proof}

\subsection{Practical remarks}\label{app:practical}

\begin{remark}[Kernels: a fixed grid is required]\label{rem:kernels}
Negative definiteness holds for functions of the form $(\mu,\nu)\mapsto\sum_i\lambda_i\abs{L_i(\mu)-L_i(\nu)}$ with \emph{fixed} linear functionals $L_i$ and $\lambda_i\ge0$, and is preserved by mixtures (cf.\ \Cref{prop:neg-def}); Schoenberg's theorem then yields positive definite kernels $\exp(-t\,\widehat d\,)$ as in \Cref{sec:tree-kernel}. \textsc{TentTransform} as stated anchors the grid to the pair, so $K$ and $j_K$ depend on $(\mu,\nu)$ and the output is \emph{not} a fixed function on $\mathcal P(K)^2$; moreover, per-pair anchoring only guarantees a quasi-metric (pairwise equivalence with uniform constants), not the exact triangle inequality of the computed values. Both issues are resolved simultaneously by anchoring \emph{once at dataset level} (a single grid whose root contains the union of all supports), after which its output is a fixed weighted $\ell^1$ norm of $\eta$: negative definite, Schoenberg-compatible, and an exact \emph{pseudo}metric --- the triangle inequality holds exactly, while for finite $J_\tau$ the finitely many tent moments do not separate $\mathcal P(K)$. (A randomized variant on randomly shifted grids, deferred to future work, is negative definite under the analogous condition that a single shift realization be shared across all pairs entering the Gram matrix.)
\end{remark}

\begin{remark}[$\R^d$]
\textsc{TentTransform} composes with the projection mode recalled in \Cref{sec:radon-sliced} (apply per projected sample; $O(\#\text{projections}\times m\log m)$ total), which computes a different quantity from the Radon-sliced functional,.
\end{remark}

\section{Proofs for the anchored form and the Monte Carlo bound}\label{app:anchored-proof}\label{app:MC-proof}

\begin{proof}[Proof of \Cref{cor:haar-anchored}]
Write $c:=|K|^{-1}\int_Kg$, so that $E_{j_K}g=c\,\ind_K$ and $R(g)=|c|\,|K|^{\alpha}$.

\smallskip
\emph{Step 1: upper bound.} Only finitely many coarse levels are discarded, so the
decomposition
\[
  g=c\,\ind_K+\sum_{j\ge j_K}D_jg
\]
converges in $\Lp{1}$ by martingale convergence: the obstruction met in the proof of
\Cref{thm:haar-equiv} (the coarse blocks of~\eqref{eq:telescope-secdiff}, which do not
tend to $0$ in $\Lp1$ when $\int g\neq0$) does not arise here, because the coarse level
is fixed at $j_K$ and its contribution is exactly the root term.

For the coarse block, $\|\secdiff{t}\ind_K\|_{\Lp{1}}=4\min(t,|K|)$ (the computation
of \Cref{ex:diracs} with $r=|K|$), whence
\[
  \int_0^{2|K|}t^{\alpha-2}\,4|c|\min(t,|K|)\,dt
  =4|c|\,|K|^{\alpha}\Bigl[\frac1\alpha+\frac{1-2^{\alpha-1}}{1-\alpha}\Bigr]
  \le 4\kappa_\alpha R(g).
\]
For the fine blocks, the martingale synthesis estimate recorded in the proof of
\Cref{thm:haar-equiv} ($\|D_jg\|_{\Lp{1}}=\sigma_j(g)$ and
$\TV(D_jg)\le4\cdot2^{j}\sigma_j(g)$) gives
\[
  \|\secdiff{t}D_jg\|_{\Lp{1}}\le8\min(1,t2^{j})\,\sigma_j(g),
\]
and
\[
  \int_0^{\infty}t^{\alpha-2}\min(1,t2^{j})\,dt=2^{(1-\alpha)j}\kappa_\alpha .
\]
Summing over $j\ge j_K$ and adding the coarse block yields
\[
  I_K(g)\;\le\;8\kappa_\alpha
  \Bigl[\sum_{j\ge j_K}2^{(1-\alpha)j}\sigma_j(g)+R(g)\Bigr].
\]

\smallskip
\emph{Step 2: the root term, with an absolute constant.} Since $g$ is supported
in~$K$, \Cref{lem:plateau} gives $\|\secdiff{t}g\|_{\Lp{1}}=4\|g\|_{\Lp{1}}$
exactly for $t>|K|$. Restricting the defining integral to $[\,|K|,2|K|\,]$,
\begin{equation}\label{eq:anchored-root-lower}
  I_K(g)\;\ge\;4\|g\|_{\Lp{1}}|K|^{\alpha-1}\,\frac{1-2^{\alpha-1}}{1-\alpha}
  \;\ge\;2\,\|g\|_{\Lp{1}}\,|K|^{\alpha-1}\;\ge\;2\,R(g),
\end{equation}
since $u\mapsto(1-2^{-u})/u$ is decreasing on $(0,1]$ with values in
$[\tfrac12,\log 2]$, so that $(1-2^{\alpha-1})/(1-\alpha)\ge\tfrac12$ for every
$\alpha\in(0,1)$. No $\alpha$-dependent constant is needed, and the bound controls the
stronger quantity $\|g\|_{\Lp{1}}$.

\smallskip
\emph{Step 3: the Haar sum.} By \Cref{lem:firstdiff},
$\sigma_j(g)\le\|\fd{t_j}g\|_{\Lp{1}}$; iterating the exact identity
$\fd{t}g=\tfrac12\fd{2t}g-\tfrac12\sd{t}g$ as in the proof of \Cref{prop:S-equiv}
gives $\|\fd{t_j}g\|_{\Lp{1}}\le\tfrac12\sum_{k\ge0}2^{-k}\|\sd{t_{j-k}}g\|_{\Lp{1}}$.
Exchanging the order of summation with $i=j-k$,
\begin{multline*}
  \sum_{j\ge j_K}2^{(1-\alpha)j}\sigma_j(g)
  \;\le\;\frac{1}{2(1-2^{-\alpha})}
  \Bigl[\underbrace{\sum_{i\ge j_K}2^{(1-\alpha)i}\|\sd{t_i}g\|_{\Lp{1}}}_{=:S_{\ge j_K}(g)}\\
  {}+\underbrace{2^{-\alpha j_K}\!\!\sum_{i<j_K}2^{i}\,\|\sd{t_i}g\|_{\Lp{1}}}_{\text{coarse tail}}\Bigr].
\end{multline*}
The coarse tail is absorbed by Step~2: using $\|\sd{t}g\|_{\Lp{1}}\le4\|g\|_{\Lp{1}}$
and $\sum_{i<j_K}2^{i}=2^{j_K}$ it is at most
$4\|g\|_{\Lp{1}}|K|^{\alpha-1}\le2\,I_K(g)$ by~\eqref{eq:anchored-root-lower}.

For $S_{\ge j_K}(g)$, recall that $\|\sd{t}g\|_{\Lp1}=\|\secdiff{t}g\|_{\Lp1}$ (the two
second differences are translates of one another) and bound it by the second-order
modulus $\omega_2(g,t_i)_1$, which is non-decreasing in~$t$. Since
$\int_{t_i}^{t_{i-1}}t^{\alpha-2}\,dt=t_i^{\alpha-1}(1-2^{\alpha-1})/(1-\alpha)
\ge\tfrac12 t_i^{\alpha-1}\ge\tfrac12 2^{(1-\alpha)i}$ and the intervals
$[t_i,t_{i-1}]$, $i\ge j_K$, tile $(0,2|K|]$,
\[
  S_{\ge j_K}(g)\;\le\;2\int_0^{2|K|}t^{\alpha-2}\,\omega_2(g,t)_1\,dt
  \;\le\;2\int_0^{\infty}t^{\alpha-2}\,\omega_2(g,t)_1\,dt
  \;\asymp\;\mathsf I(g),
\]
the last step being~\eqref{eq:besov-diagonal} with $s=1-\alpha$ and $p=1$. Finally
$\mathsf I(g)$ returns to $I_K(g)$: for $t>2|K|$ the integrand is again
$4\|g\|_{\Lp{1}}t^{\alpha-2}$ by disjointness, so
\[
  \mathsf I(g)=I_K(g)+\frac{4\|g\|_{\Lp{1}}(2|K|)^{\alpha-1}}{1-\alpha}
  \;\le\;I_K(g)\Bigl(1+\frac{2}{1-\alpha}\Bigr),
\]
again by~\eqref{eq:anchored-root-lower}. Since $(1-2^{-\alpha})^{-1}\lesssim\alpha^{-1}$,
combining the two contributions gives
$\sum_{j\ge j_K}2^{(1-\alpha)j}\sigma_j(g)\lesssim\kappa_\alpha^{2}\,I_K(g)$, which
together with Step~2 completes the lower bound.
\end{proof}

\begin{proof}[Proof of \Cref{lem:Sv-bound}]
We bound $\|\secdiff{tv}I_1\eta\|_{\Lp1(\R^d)}$ in two regimes,
with constants free of~$v$. Write $I_1\eta=\mathsf K*\eta$ with
$\mathsf K(x)=\gamma_d^{-1}|x|^{1-d}$, and put $G_t:=\secdiff{tv}\mathsf K$, so that
$\secdiff{tv}I_1\eta=G_t*\eta$ and
\begin{equation}\label{eq:MC-young}
  \|\secdiff{tv}I_1\eta\|_{\Lp1}\;\le\;\|G_t\|_{\Lp1}\,\|\eta\|_{\TV}.
\end{equation}
Everything follows from two properties of $\mathsf K$: it is \emph{homogeneous} and
\emph{radial}.

\emph{Homogeneity gives the fine-scale bound, with the exact power of~$t$.}
From $\mathsf K(\lambda x)=\lambda^{1-d}\mathsf K(x)$ one gets
$\secdiff{tv}\mathsf K(tx)=t^{1-d}\secdiff{v}\mathsf K(x)$, i.e.\ $G_t(y)=t^{1-d}G_1(y/t)$, whence
\begin{equation}\label{eq:MC-Gt}
  \|G_t\|_{\Lp1}=t\,\|G_1\|_{\Lp1}=:c_d\,t .
\end{equation}
Here $c_d<\infty$: near the three singularities $\secdiff{v}\mathsf K$ is $O(|x-x_0|^{1-d})$,
which is locally integrable since $d\ge2$, and at infinity two cancellations give
$|\secdiff{v}\mathsf K(x)|\lesssim\sup_{|\theta|\le1}|\partial_v^2\mathsf K(x+\theta v)|
\lesssim|x|^{-1-d}$, which is integrable there. Radiality makes $c_d$ independent
of~$v$: for a rotation~$O$, $\secdiff{Ov}\mathsf K\circ O=\secdiff{v}\mathsf K$, and the $\Lp1$
norm is rotation invariant.

\emph{Zero mass gives the coarse-scale bound.} Since $\eta(\R^d)=0$ we may
subtract a fixed point $y_0\in\operatorname{supp}\eta$,
\[
  \secdiff{tv}I_1\eta(x)
  =\int\bigl[G_t(x-y)-G_t(x-y_0)\bigr]\,d\eta(y),
\]
so that $\|\secdiff{tv}I_1\eta\|_{\Lp1}\le\|\eta\|_{\TV}\,
\sup_{|h|\le2R}\|\tau_hG_t-G_t\|_{\Lp1}$, the support having diameter at
most~$2R$; here $\tau_hG:=G(\cdot-h)$. Rescaling as in \eqref{eq:MC-Gt},
$\|\tau_hG_t-G_t\|_{\Lp1}=t\,\|\tau_{h/t}G_1-G_1\|_{\Lp1}$, and the $\Lp1$
modulus of continuity of $G_1$ obeys
$\|\tau_wG_1-G_1\|_{\Lp1}\lesssim_d|w|\log(e/|w|)$ for $|w|\le\tfrac14$: on
$|x-x_0|\le2|w|$ around each singularity the two terms are separately integrable
and contribute $O(|w|)$; away from the singularities and inside a fixed ball the
mean value theorem gives $|w|\,|\nabla G_1|\lesssim|w|\,\mathrm{dist}^{-d}$,
whose integral over $2|w|<\mathrm{dist}<2$ is $O(|w|\log(1/|w|))$; and outside
that ball $|\nabla G_1|\lesssim|x|^{-2-d}$ contributes $O(|w|)$. Hence, for
$t\ge8R$,
\begin{equation}\label{eq:MC-zeromass}
  \|\secdiff{tv}I_1\eta\|_{\Lp1}\;\lesssim_d\;R\,\log(e+t/R)\,\|\eta\|_{\TV},
\end{equation}
again with a constant free of~$v$, by radiality.

\emph{Conclusion.} The two bounds combine on all of $(0,\infty)$, although
\eqref{eq:MC-zeromass} was only established for $t\ge8R$: in the complementary range
$t<8R$ one has $R\log(e+t/R)\ge R>t/8$, so the fine bound alone already dominates the
minimum up to the factor~$8$, which the implied constant absorbs. Hence, substituting
$t=Ru$,
\begin{multline*}
  \int_0^\infty t^{\alpha-2}\,\|\secdiff{tv}I_1\eta\|_{\Lp1}\,dt
  \;\lesssim_d\;\|\eta\|_{\TV}\int_0^\infty t^{\alpha-2}
    \min\bigl\{t,\;R\log(e+t/R)\bigr\}\,dt\\
  {}=\;\|\eta\|_{\TV}\,R^{\alpha}\int_0^\infty u^{\alpha-2}
    \min\bigl\{u,\;\log(e+u)\bigr\}\,du,
\end{multline*}
and the last integral is finite for $\alpha\in(0,1)$: near $u=0$ the integrand is
$u^{\alpha-1}$, contributing $O(\alpha^{-1})$, and near $u=\infty$ it is
$u^{\alpha-2}\log u$, contributing $O((1-\alpha)^{-2})$. With
$\|\eta\|_{\TV}\le2$ this is the assertion, with
$B_{\alpha,d}\lesssim_d\alpha^{-1}+(1-\alpha)^{-2}$, uniformly in~$v\in\Sphere^{d-1}$.
\end{proof}

\begin{proof}[Proof of \Cref{lem:riesz-tail}(c)]
Each derivative of $F_\eta$ decays one order faster than the previous one: for
$|x|\ge2R$,
\[
  |\nabla F_\eta(x)|\le C_d\,R\,\|\eta\|_{\TV}\,|x|^{-d-1},
  \qquad
  |D^2F_\eta(x)|\le C_d\,R\,\|\eta\|_{\TV}\,|x|^{-d-2} .
\]
This is the argument of~(a) applied to the derivatives of the kernel, whose derivatives
of order~$k$ are $O_d(|z|^{1-d-k})$.

\emph{Fine scales.} By \Cref{lem:slice-fubini} and the second bound of \eqref{eq:secdiff-elementary} on each slice,
\[
  \|\secdiff{tv}h_\rho\|_{\Lp1(\R^d)}
  \;\le\;2t\int_{v^\perp}\TV\bigl((h_\rho)_{v,y}\bigr)\,dy .
\]
A slice of $h_\rho$ varies by $\int|\partial_zF_{v,y}|$ over the part of the line outside the
ball, plus at most two jumps where the line crosses the sphere $|x|=\rho$. Each jump has size
at most $C_dR\|\eta\|_{\TV}\rho^{-d}$, by~(a), and jumps occur only for $|y|<\rho$. Integrating
in~$y$, the first part is at most $\int_{|x|\ge\rho}|\nabla F_\eta|$, which is
$\lesssim_dR\|\eta\|_{\TV}\rho^{-1}$, and the jumps contribute a term of the same order,
$R\|\eta\|_{\TV}\rho^{-d}\cdot\rho^{d-1}$. Hence, for every $t>0$,
\[
  \|\secdiff{tv}h_\rho\|_{\Lp1(\R^d)}\;\lesssim_d\;t\,R\,\|\eta\|_{\TV}/\rho .
\]

\emph{Coarse scales.} Let $t\ge\rho$. For $|x|\ge2t$ the points $x+\theta tv$,
$|\theta|\le1$, satisfy $|x+\theta tv|\ge|x|/2\ge\rho$, where $h_\rho=F_\eta$ is smooth, so
$|\secdiff{tv}h_\rho(x)|\le t^{2}\sup_{|\theta|\le1}|D^2F_\eta(x+\theta tv)|
\lesssim_d t^{2}R\|\eta\|_{\TV}|x|^{-d-2}$, whose integral over $\{|x|\ge2t\}$ is
$\lesssim_dR\|\eta\|_{\TV}$. For $|x|<2t$ bound the three terms of the second difference
separately: each of them integrates to at most
$\int_{\rho\le|z|\le3t}|F_\eta|\lesssim_dR\|\eta\|_{\TV}\log(3t/\rho)$, by~(a). Hence
$\|\secdiff{tv}h_\rho\|_{\Lp1(\R^d)}\lesssim_dR\|\eta\|_{\TV}\bigl(1+\log(3t/\rho)\bigr)$ for
$t\ge\rho$.

\emph{Conclusion.} Splitting the scale integral at $t=\rho$,
$\int_0^{\rho}t^{\alpha-2}\,(t/\rho)\,dt=\rho^{\alpha-1}/\alpha$ and
$\int_\rho^\infty t^{\alpha-2}\bigl(1+\log(3t/\rho)\bigr)\,dt
=\rho^{\alpha-1}\bigl((1+\log3)(1-\alpha)^{-1}+(1-\alpha)^{-2}\bigr)$. Multiplying by
$R\|\eta\|_{\TV}$ and writing $R\rho^{\alpha-1}=R^{\alpha}(\rho/R)^{-(1-\alpha)}$ gives the
claim.

\emph{Equal means.} If $\int x\,d\eta=0$, the expansion of the kernel can be carried one
order further, and $|D^kF_\eta(x)|\lesssim_dR^{2}\|\eta\|_{\TV}|x|^{-d-1-k}$ for $|x|\ge2R$ and
$k=0,1,2$. The same argument then gives
$\|\secdiff{tv}h_\rho\|_{\Lp1(\R^d)}\lesssim_d t\,R^{2}\|\eta\|_{\TV}/\rho^{2}$ for every $t>0$ and
$\lesssim_dR^{2}\|\eta\|_{\TV}/\rho$ for $t\ge\rho$, without logarithm, and the scale integral
is $\lesssim_dR^{2}\|\eta\|_{\TV}\,\rho^{\alpha-2}\bigl(\alpha^{-1}+(1-\alpha)^{-1}\bigr)$.
\end{proof}

\section{Proofs for the dual formulation}\label{app:dual-proofs}

The proof is a Littlewood--Paley computation. It is placed here because the
paper's route is the primal one: \Cref{sec:dual} states what the dual reading is and what
the primal representation buys, and nothing downstream uses the internals of the
argument.

\begin{proof}[Proof of \Cref{lem:norming-measures}]
Fix a Littlewood--Paley family $(\Delta_j)_{j\in\Z}$ with real, even kernels (so each
$\Delta_j$ is self-adjoint) and $\Delta_k\Delta_j=0$ for $|j-k|\ge2$, and write
$\tilde\Delta_k:=\sum_{|i-k|\le1}\Delta_i$, so that $\tilde\Delta_k\Delta_k=\Delta_k$.

\emph{Preliminaries.} A test function may be normalized by $g(0)=0$ without changing
$\int g\,d\eta$, since $\eta(\R)=0$; then $|g(x)|\le|g|_{\Cdot\alpha}|x|^{\alpha}$, and
\eqref{eq:alpha-moment} bounds $\int_\R|x|^{\alpha}\,d|\eta|$ by the first moment,
so every pairing below is an absolutely convergent integral against a finite measure ---
no distributional bracket is involved. Each $\Delta_j\eta=\check\psi_j*\eta$ is a bounded
smooth \emph{function}. The right-hand side of \eqref{eq:norming} is finite for the same
two reasons: at high frequency $\|\Delta_j\eta\|_{\Lp1}\le\|\check\psi\|_{\Lp1}\|\eta\|_{\TV}$,
and at low frequency by centring on the zero mass --- subtracting
$\check\psi_j(x)\int d\eta=0$ gives
$\Delta_j\eta(x)=\int\bigl(\check\psi_j(x-y)-\check\psi_j(x)\bigr)d\eta(y)$, whence
\[
  \|\Delta_j\eta\|_{\Lp1}
  \;\le\;\int\|\check\psi_j(\cdot-y)-\check\psi_j\|_{\Lp1}\,d|\eta|(y)
  \;\le\;2^{j}\|\check\psi'\|_{\Lp1}\int|y|\,d|\eta|(y),
\]
using $\|\check\psi_j(\cdot-y)-\check\psi_j\|_{\Lp1}\le|y|\,\|\check\psi_j'\|_{\Lp1}$ and
$\|\check\psi_j'\|_{\Lp1}=2^{j}\|\check\psi'\|_{\Lp1}$. Both tails of
$\sum_j2^{-\alpha j}\|\Delta_j\eta\|_{\Lp1}$ therefore converge because $0<\alpha<1$.

\emph{Upper bound.} Write $S_m$ for the low-pass at scale $2^{-m}$, so that
$\sum_{|k|\le N}\Delta_kg=S_{N+1}g-S_{-N}g$. Two limits. First,
$\|S_{m}g-g\|_{\Lp\infty}\le\int|\check\varphi_{m}(y)|\,|y|^{\alpha}dy\lesssim2^{-m\alpha}\to0$
as $m\to+\infty$, using $|g(x-y)-g(x)|\le|y|^{\alpha}$; since $\eta$ is finite,
$\int S_{m}g\,d\eta\to\int g\,d\eta$. Second, using $\eta(\R)=0$ once more,
\[
\begin{aligned}
  \Bigl|\int S_{-N}g\,d\eta\Bigr|
  &=\Bigl|\int\bigl(S_{-N}g(x)-S_{-N}g(0)\bigr)d\eta(x)\Bigr|\\
  &\le\|(S_{-N}g)'\|_{\Lp\infty}\int|x|\,d|\eta|
  \;\lesssim\;2^{-N(1-\alpha)}\int|x|\,d|\eta|\;\to\;0,
\end{aligned}
\]
which is the step that uses the first moment, and where $\alpha<1$ enters.
Therefore $\int g\,d\eta=\sum_{k\in\Z}\int\Delta_kg\,d\eta$. By self-adjointness,
$\bigl|\int\Delta_kg\,d\eta\bigr|=\bigl|\int(\Delta_kg)(\tilde\Delta_k\eta)\,dx\bigr|
\le\|\Delta_kg\|_{\Lp\infty}\|\tilde\Delta_k\eta\|_{\Lp1}$, where both factors are now
functions. Since $\|\tilde\Delta_k\eta\|_{\Lp1}\le\sum_{|i-k|\le1}\|\Delta_i\eta\|_{\Lp1}$,
each block is counted at most three times when $k$ is summed, and
$2^{-\alpha k}\asymp_\alpha2^{-\alpha i}$ for $|i-k|\le1$; with
$\|\Delta_kg\|_{\Lp\infty}\lesssim2^{-\alpha k}|g|_{\Cdot\alpha}$ this gives
the upper bound.

\emph{Lower bound.} Put $\varepsilon_j:=\operatorname{sgn}(\Delta_j\eta)$, a measurable
function with $|\varepsilon_j|\le1$ (the letter $\sigma$ is reserved for the tent
sums of \S\ref{sec:sliced} and for the measure on the sphere), and for $N\in\N$ set
\[
  g_N\;:=\;\sum_{|j|\le N}2^{-\alpha j}\,\Delta_j\varepsilon_j ,
\]
a \emph{finite} sum of bounded smooth functions. By self-adjointness,
$\int g_N\,d\eta=\sum_{|j|\le N}2^{-\alpha j}\|\Delta_j\eta\|_{\Lp1}$ \emph{exactly}, while
\[
  2^{\alpha k}\|\Delta_kg_N\|_{\Lp\infty}
  \;\le\;\sum_{|j-k|\le1}2^{\alpha(k-j)}\|\Delta_k\|_{\Lp\infty\to\Lp\infty}
  \|\Delta_j\|_{\Lp\infty\to\Lp\infty}\;\le\;C
\]
with $C$ absolute --- the estimate is local in the frequency index and therefore
insensitive to the number of terms, which is what makes the truncation harmless. Hence
$g_N/C'$ lies in the unit ball of $\Cdot\alpha$ for some $C'=C'(\alpha)$, and the supremum
dominates $(C')^{-1}\sum_{|j|\le N}2^{-\alpha j}\|\Delta_j\eta\|_{\Lp1}$ for every~$N$;
letting $N\to\infty$ gives the lower bound. \emph{No limit of $g_N$ is required}, and that
is what makes the realization question irrelevant here rather than solved.
\end{proof}

\section*{Use of generative AI}
The metric and the questions studied here originated with the authors. Generative AI
assistants (primarily Claude, Anthropic; several model versions between April 2025 and
December 2026) were then used throughout the development and writing of this work: to
cross-check statements and proofs, to draft and revise text, and to write the code behind the
numerical examples. Nothing produced by large language models was taken on trust: every
statement was checked against the primary sources, which gave the authors a welcome reason to reopen their old
copies of Stein, Triebel and Villani. The authors take full responsibility for the content
and the numerical results.

\bibliographystyle{amsalpha}

\bibliography{refs}

\end{document}